\documentclass[reqno,12pt]{amsart}
\usepackage{amsmath,amssymb,amsfonts,mathrsfs,mathtools}
\usepackage{array,booktabs}
\usepackage[all]{xy}
\usepackage[linktocpage=true]{hyperref}
\usepackage{leftindex}
\usepackage{color}
\usepackage{colortbl}
\IfFileExists{mathabx.sty}{\usepackage{mathabx}}{}

\hypersetup{colorlinks=true,linkcolor=blue,citecolor=blue,urlcolor=cyan}
\usepackage[margin=1in]{geometry}

\allowdisplaybreaks
\newcommand{\U}{{\mathbf U}}
\newcommand{\tU}{\widetilde{\mathbf U}}
\newcommand{\hU}{\widehat{\mathbf U}}
\newcommand{\Ui}{{\mathbf U}^{\imath}}
\newcommand{\tUi}{\widetilde{\mathbf U}^{\imath}}
\newcommand{\hUi}{\widehat{\mathbf U}^{\imath}}
\newcommand{\tB}{\widetilde{\mathbf B}}

\newcommand{\ff}{\mathbf f}
\newcommand{\bfC}{\mathbf{C}}
\newcommand{\bfi}{\mathbf{i}}
\newcommand{\bfa}{\mathbf{a}}
\newcommand{\bfr}{\mathbf{r}}
\newcommand{\bfs}{\mathbf{s}}
\newcommand{\I}{\mathbb I}
\newcommand{\bI}{\I_\bullet}
\newcommand{\wI}{\I_\circ}
\newcommand{\Q}{\mathbb Q}
\newcommand{\Z}{\mathbb Z}
\newcommand{\N}{\mathbb N}

\newcommand{\wt}{\operatorname{wt}}
\newcommand{\swap}{\operatorname{swap}}
\newcommand{\id}{\operatorname{Id}}

\newcommand{\Hom}{\operatorname{Hom}}

\newcommand{\gr}{\operatorname{gr}}

\newcommand{\diag}{\operatorname{diag}}
\newcommand{\qbinom}[2]{\begin{bmatrix}#1\\#2\end{bmatrix}}
\newcommand{\ov}{\overline}
\newcommand{\iov}[1]{\overline{#1}^\imath}
\newcommand{\und}{\underline}
\newcommand{\wb}{w_\bullet}
\newcommand{\tP}{\widetilde P}
\newcommand{\tT}{\widetilde T}

\newcommand{\cop}{\mathrm{cop}}

\newcommand{\wht}{\mathrm{ht}_\circ}
\newcommand{\calB}{\mathcal B}
\newcommand{\calE}{\mathcal E}
\newcommand{\calF}{\mathcal F}
\newcommand{\calK}{\mathcal K}

\newcommand{\calX}{\mathcal X}
\newcommand{\cP}{\check{P}}
\newcommand{\calL}{\mathcal L}
\newcommand{\tL}{\widetilde {L}}

\newcommand{\calP}{\mathcal P}
\newcommand{\caltP}{\widetilde{\mathcal P}}
\newcommand{\calcP}{\check{\mathcal P}}
\newcommand{\calT}{\mathcal T}

\newcommand{\calA}{\mathcal A}

\newcommand{\calQ}{\mathcal Q}

\newcommand{\caltT}{\widetilde{\mathcal T}}

\newcommand{\calR}{\mathcal R}
\newcommand{\fh}{\mathfrak h}
\newcommand{\bbK}{\mathbb K}
\newcommand{\bbU}{\mathbb U}
\newcommand{\bbtU}{\widetilde{\mathbb U}}
\newcommand{\scrF}{\mathscr F}
\newcommand{\whF}{\widehat{ F}}
\newcommand{\scrT}{\mathscr T}
\newcommand{\scrS}{\mathscr S}

\newcommand{\Br}{\check{\mathbb{P}}_\bullet^-}
\newcommand{\Bi}{\mathbf{P}_\bullet^\imath}
\newcommand{\hBi}{\widehat{\mathbf{P}}_\bullet^\imath}
\newcommand{\eps}{\varepsilon}
\newcommand{\kap}{\kappa_\bullet}
\newcommand{\gam}{\Gamma_\bullet}
\newcommand{\delt}{\check{\delta}}
\newcommand{\od}{\,\raisebox{1.5pt}{\ensuremath{\scriptscriptstyle \odot}}\,}
\newcommand{\bDel}{\und{\Delta}}

\newcommand{\ltb}{\triangleright_\bullet}
\newcommand{\rtb}{\triangleleft_\bullet}
\newcommand{\EuFo}[1]{\left \langle #1 \right \rangle}
\newcommand{\intform}[1]{\leftindex_{\calA}{#1}}
\newcommand{\dbl}{\mathrm{dbl}}

\newcommand{\ABr}{\leftindex_{\calA}{\check{\mathbb{P}}}_\bullet^-}
\newcommand{\ABi}{\leftindex_{\calA}{\mathbf{P}}_\bullet^{\imath}}

\newcommand{\AhBi}{\leftindex_{\calA}{\widehat{\mathbf{P}}}_\bullet^{\imath}}
\newcommand{\tPhi}{\widetilde{\Phi}_\sharp}

\newtheorem{alphatheorem}{Theorem}

\newtheorem{theorem}{Theorem}[section]
\newtheorem{proposition}[theorem]{Proposition}
\newtheorem{lemma}[theorem]{Lemma}
\newtheorem{corollary}[theorem]{Corollary}
\newtheorem{definition}[theorem]{Definition}
\newtheorem{example}[theorem]{Example}
\theoremstyle{remark}
\newtheorem{remark}[theorem]{Remark}
\numberwithin{equation}{section}

\usepackage{tikz}
 \usetikzlibrary{
    cd,
	shapes,
	arrows,
	positioning,
	decorations.markings,
	decorations.pathmorphing,
	circuits.logic.US,
	circuits.logic.IEC,
	fit,
	calc,
	plotmarks,
	matrix
}

\title[Dual canonical bases for $\mathrm{i}$quantum groups]{Dual canonical bases for $\mathrm{i}$quantum groups}

\author[Ming Lu]{Ming Lu}
	\address{Department of Mathematics, Sichuan University, Chengdu 610064, P.R.China}
	\email{luming@scu.edu.cn, zhaozhuoyi@stu.scu.edu.cn}
    		
\author[Weiqiang Wang]{Weiqiang Wang}
	\address{Department of Mathematics, University of Virginia, Charlottesville, VA 22904, USA}
	\email{ww9c@virginia.edu}

\author[Zhuoyi Zhao]{Zhuoyi Zhao}

\date{}
\begin{document}

\begin{abstract}
We develop a new construction of universal iquantum groups associated with arbitrary Satake diagrams and apply it to construct dual canonical bases in finite type. Using a relative Hopf $2$-cocycle, we construct a deformation of a parabolic algebra with a black Levi subalgebra and equip it with a comodule algebra structure. We then construct a character whose evaluation on the coaction realizes the deformed algebra as the universal iquantum group. In finite type, we establish the required integrality properties and the triangularity of the ibar involution, yielding dual canonical bases for universal iquantum groups. 
\end{abstract}

\maketitle
\setcounter{tocdepth}{1}
\tableofcontents

%
\section{Introduction}

\subsection{Background and motivation}

A universal quantum symmetric pair $(\tU, \tUi)$ associated to Satake diagrams $(\I=\bI\sqcup \wI,\tau)$ consists of a Drinfeld double quantum group $\tU$ and its coideal subalgebra $\tUi$. The universal formulation originated in the iHall algebra construction in quasi-split type  (i.e., $\I_\bullet=\emptyset$) \cite{LW22} and was subsequently developed for general Satake diagrams \cite{WZ23}. They retain the central parameters, and they are well suited for constructions of ibraid group symmetries and applications to canonical bases and dual canonical bases. Letzter-Kolb's earlier version of quantum symmetric pairs and iquantum groups with parameters \cite{Let99, Ko14} can be recovered from the universal version via central reduction. Drinfeld-Jimbo quantum groups (or the Drinfeld doubles) appear as special cases of (universal) iquantum groups of diagonal type. 

The canonical bases of the halves of quantum groups were constructed in \cite{Lus90} in ADE type and then in \cite{Ka91, Lus91} for general types. Lusztig further constructed  canonical bases for modified quantum groups \cite{Lus93}. Generalizing Lusztig's approach, Bao and Wang constructed $\imath$canonical bases for modified
iquantum groups in finite type \cite{BW18} and subsequently in Kac-Moody type
\cite{BW21}. 

Dual canonical bases for the Drinfeld double $\tU$ were constructed geometrically by Qin in ADE type \cite{Qin16} and algebraically by Berenstein and Greenstein \cite{BG17} for all finite types, who called them double canonical bases; when restricting to halves of quantum groups these bases coincide (up to some rescaling) with the dual canonical bases from \cite{Ka91, Lus93}. For quasi-split $\tUi$ of ADE types, two of the authors developed a geometric construction of dual canonical bases using quiver varieties \cite{LW21}, and Lu and Pan provided an iHall algebra construction \cite{LP25}. An algebraic construction has subsequently been made in \cite{CLPRW26} for all finite quasi-split types. In diagonal type (which is automatically quasi-split) with the iquantum group reducing to the Drinfeld double $\tU$, this construction recovers the double canonical basis \cite{BG17} with additional insight and agrees with the geometric or iHall algebra constructions in ADE type.

The algebraic construction in \cite{CLPRW26} was essentially built on the iHopf approach introduced in \cite{CLPRW}. In this approach, starting from a quantum Borel algebra $\widetilde{\mathbf B}$ with its Hopf pairing and an involution $\tau$, one constructs a new algebra structure on $\widetilde{\mathbf B}$ (called an iHopf algebra) and realizes it as a quasi-split iquantum group. Moreover, the integral and $\imath$bar-involution triangular structures on the iHopf algebra were established, leading to a construction of its dual canonical basis. 

\subsection{The goal}

In the present paper we construct dual canonical bases for iquantum groups associated with arbitrary finite-type Satake diagrams. The presence of black nodes requires us to incorporate the black Levi algebra $L_\bullet$ and we are led to a new construction relative to $L_{\bullet}$. Our approach to realize the universal iquantum groups $\tUi$ of Kac-Moody type is not a straightforward generalization of \cite{CLPRW} as it uses a partial double, a relative Hopf $2$-cocycle, and a character $\gam$ on the resulting comodule algebra to obtain the coideal realization. Then we develop the integral structure and the triangular structure with respect to the $\imath$bar involution needed for the dual canonical basis construction. When $\bI=\varnothing$, it specializes to the quasi-split iHopf construction and recovers its dual canonical basis in finite type.

\subsection{An $L_\bullet$-relative construction}

Let $(\I=\bI\sqcup \wI,\tau)$ be an admissible Satake datum for a symmetrizable Cartan matrix, with $\bI$ of finite type. Write $\wb$ for the longest element of the Weyl group $W_{\bI}$. We work with the Drinfeld double $\tU$ in dual Chevalley generators over $\Q(v^{\frac{1}{2}})$. The universal iquantum group $\tUi$ \cite{WZ23} is generated by the black Levi $L_{\bullet}$,
the invertible toral elements $h_i=K_{\tau i}K_i'$ for $i\in \wI$,
and
\begin{equation}\label{intro:generators}
 B_i=F_i+\tT_{\wb}(E_{\tau i})K_i',
 \qquad i\in \wI,
\end{equation}
where $\tT$ denotes the normalized braid group action.

Let $P_{\bullet}^{-}$ be the subalgebra generated by $L_{\bullet}$
and the $F_i$ for $i\in \wI$. We equip
\[
 \Br=P_{\bullet}^{-}\otimes_{\Q(v^{\frac{1}{2}})}
 \Q(v^{\frac{1}{2}})[t_i^{\pm1}\mid i\in \wI]
\]
with a semi-direct product multiplication
determined by the Satake datum. To deform it, we construct a partial double $\bbtU_{\bullet}$ in \eqref{eq:doubles} using the Hopf pairing $\varphi_\bullet$ associated with the black Levi part. Its parabolic subalgebras admit projections onto a Levi algebra, with coinvariants forming braided Hopf algebras. These coinvariants supply an algebra embedding
	$\check{\jmath}:\Br\rightarrow \bbtU_\bullet$ in \eqref{eq:j} as well as a coaction $\delt:\Br\rightarrow
\Br\otimes\bbtU_{\bullet}$  in \eqref{eq:deltaexplicit}. 

The full quantum group $\tU$ is a 2-cocycle deformation of
$\bbtU_{\bullet}$ by a relative 2-cocycle
$\kap$ from \eqref{eq:doubles}. Denote the underlying coalgebra isomorphism by
$\jmath:\tU\longrightarrow\bbtU_{\bullet}$.
Writing $\delt(x)=\sum x_{\langle0\rangle}\otimes
x_{\langle1\rangle}$, we define a deformed product:
\begin{equation}\label{intro:star}
 x\star y=
 \sum\kap^{-1}
       (x_{\langle1\rangle},y_{\langle1\rangle})
       x_{\langle0\rangle}y_{\langle0\rangle}.
\end{equation}
A filtration by white height, which counts only simple roots in $\wI$, controls the deformation. Its leading multiplication is an explicit scalar twist of the original multiplication on $\Br$. 
Our first main result provides 
algebra and comodule structures on $\Bi:=(\Br,\star)$.

\begin{alphatheorem}[Theorem~\ref{thm:associative}]
The product \eqref{intro:star} makes $\Bi$ a unital associative
algebra, and the map
$\delta=(\id\otimes\jmath^{-1})\delt:
 \Bi\rightarrow\Bi\otimes\tU$ makes $\Bi$ a right $\tU$-comodule algebra. In particular,
$\delta$ is an algebra homomorphism such that
$(\delta\otimes\id)\delta=(\id\otimes\Delta)\delta,
 \ (\id\otimes\eps)\delta=\id.$
\end{alphatheorem}

Let $\eps$ denote the counit of $\tU$. Let $Q_{\circ}=\bigoplus_{i\in \wI}\Z\alpha_i$. For
$\lambda=\sum_{i\in \wI}m_i\alpha_i\in Q_{\circ}$, let
$t_{\lambda}=\prod_{i\in \wI}t_i^{m_i}$ denote the toral element in $\Br$, and set
\[
 d_{\tau}(\lambda)
 =v^{\frac12\left(\sum_{i\in \wI}
       m_i(\alpha_i,\tau\alpha_i)-(\lambda,\tau\lambda)\right)},
\]
where $(\ ,\ )$ is the standard symmetric bilinear form on the root lattice. 

\begin{alphatheorem}[Theorem~\ref{thm:Serrevanish}]
There exists a unique algebra character
$\gam:\Bi\longrightarrow\Q(v^{\frac{1}{2}})$ satisfying
\[
 \gam(lt_{\lambda})
       =\eps(l)d_{\tau}(\lambda),
 \qquad \gam(F_i)=0,
\]
for all $l\in L_{\bullet}$, $\lambda\in Q_{\circ}$, and
$i\in \wI$. In particular,
$\gam|_{L_{\bullet}}=\eps$ and
$\gam(t_i)=1$ for $i\in \wI$.
\end{alphatheorem}

The character is constructed first on a tensor algebra and then shown to factor through the Serre ideal. Evaluating this character on the coaction recovers the universal iquantum group. This is the content of our next theorem. 

\begin{alphatheorem}[Theorem~\ref{thm:embedding}]
The map
\[
 \xi_{\bullet}^{\imath}
   =(\gam\otimes\id)\delta:
   \Bi\longrightarrow\tU
\]
is a strictly filtered algebra embedding with image $\tUi$.
It restricts to the identity on $L_{\bullet}$ and sends
$F_i$ to $B_i$ and $t_i$ to $h_i$ for $i\in \wI$.
Consequently, it is an isomorphism of right $\tU$-comodule algebras
$\Bi\cong\tUi$.
\end{alphatheorem}

The injectivity of $\xi_{\bullet}^{\imath}$ follows from an explicit description of the associated
graded map. Thus the construction recovers the coideal algebra from
the relative cocycle, the coaction, and the character. We also identify
characters with the corresponding $(\bI,\tau)$-twisted
compatible maps, and such an identification in the quasi-split case (i.e., $\bI$ is empty) was independently obtained by Xiong
\cite{Xio26}. (We communicated with Xiong before he posted his paper to arXiv that we have constructed such a character in general.) The construction in this paper reduces to the Borel iHopf realization of the quasi-split iquantum groups \cite{CLPRW}, while the diagonal
case recovers the Drinfeld double. 

\subsection{Integral forms and dual canonical bases}

Recall that the iHopf approach of \cite{CLPRW26} provides an algebraic construction of dual canonical bases for $\tUi$ in all quasi-split finite types. In the quasi-split ADE cases, these bases coincide with those in earlier constructions \cite{LW21, LP25}. In the diagonal finite type, the dual canonical bases for $\tU$ in \cite{CLPRW26} match those of \cite{BG17}, and in the ADE types also match those in \cite{Qin16,LP25}.

The dual canonical bases which we shall construct in this paper lie in $\tUi$ of general Satake finite types, generalizing \cite{CLPRW26}. Note that $\tUi$ are different from modified iquantum groups \cite{BW21}, and relations with their canonical bases remain to be clarified. 

Assume now that the Cartan matrix is of finite type, and set
$\calA=\Z[v^{1/2},v^{-1/2}]$. Let $\bfC$ be the rescaled dual canonical
basis of the half quantum group, and let $\bfC_{\bullet}$ be its black
Levi counterpart. The integral form $\ABi$ is defined from
the parabolic part of the double canonical basis and the toral
lattice. A central step is to prove that the character $\gam$ is
$\calA$-valued on this integral form. Together with the integrality of
the cocycle and coaction, this yields
\begin{equation}\label{intro:integral-intersection}
 \xi_{\bullet}^{\imath}(\ABi)
   =\intform{\tU}\cap\tUi.
\end{equation}
The proof uses PBW root vectors adapted to the Satake datum and the relative Weyl group, together with an induction based on a filtered algebra structure.

For the basis construction, we begin with the subalgebra
$\hBi$ generated by the Chevalley generators in the parabolic
part and by $K_j,K_j'$ ($j\in \bI$) and $t_i$
($i\in \wI$); these toral generators have no inverses in $\hBi$. The standard integral basis of $\hBi$ is indexed by $\Lambda_{\bullet}^{+}\times\bfC_{\bullet} \times\bfC$; see \eqref{eq:Lambda_black} for notation $\Lambda_\bullet^+$. Its elements combine normalized toral monomials with the double canonical basis elements $C_{b_{\bullet},b}$.

The $\imath$bar involution on $\tUi$ transports through
$\xi_{\bullet}^{\imath}$ to an $\imath$bar involution $\iov{\phantom{x}}$ on $\Bi$. We show that it preserves the integral form and acts
triangularly on the standard basis with lower terms of smaller white height and the same degree for a finer lattice grading. Then we are in a suitable setting where Lusztig's lemma applies and gives the dual canonical bases.

\begin{alphatheorem}[Theorem~\ref{thm:iqgLusLem} and Corollary~\ref{coro:iqgDCB}]
There is a unique $\imath$bar-invariant basis $\{C^{\imath}_{\lambda,\lambda',b_{\bullet},b}\}$ of $\AhBi$, for 
$(\lambda,\lambda',b_{\bullet},b)\in
\Lambda_{\bullet}^{+}\times\bfC_{\bullet}\times\bfC$, whose transition matrix to the standard basis is unitriangular with off-diagonal coefficients in $v^{-1/2}\Z[v^{-1/2}]$. Inverting the toral generators gives an $\calA$-basis of $\ABi$, indexed by
$\Lambda_{\bullet}\times\bfC_{\bullet}\times\bfC$.
The isomorphism $\xi_{\bullet}^{\imath}$ transfers these bases to the corresponding integral forms of $\hUi$ and $\tUi$.
\end{alphatheorem}

In the purely black case this construction recovers the dual canonical basis for $\tU_{\I_\bullet}$. In the quasi-split case it recovers the dual canonical basis of $\tUi$ in \cite{CLPRW26}. Our $L_\bullet$-relative construction extends these two cases to arbitrary finite type Satake diagrams within a common algebraic framework.

It will be natural to extend the relation between dual canonical bases and ibraid group symmetries on $\tUi$ of quasi-split type \cite{CLPRW26} to all finite type. It will be very interesting to explore if this work provides a new insight on the longstanding open problem of extending the iHall algebra construction \cite{LW22} beyond quasi-split type.

\subsection{Organization}
In Section \ref{sec:prelim}, we set up notation of Drinfeld double quantum groups $\tU$ and universal iquantum groups $\tUi$ in dual Chevalley generators, and construct an $\imath$bar involution for $\tUi$. 
In Section \ref{sec:source}, we study parabolic coinvariants as Yetter-Drinfeld modules, formulate the algebra $\Br$, its deformed algebra $\Bi$ via a 2-cocycle twisting and a right $\tU$-comodule-algebra structure. 
A character of $\Bi$ is established in Section \ref{sec:character} and then used to realize the iquantum group $\tUi$ as $\Bi$ together with its coideal structure in Section \ref{sec:embedding}. 
In Section \ref{sec:DCB}, we formulate the integral form on $\Bi$ and show that it is compatible with the integral form on $\tU$ via the identification $\Bi\cong\tUi$. Then we construct the dual canonical basis on $\Bi$ and thus on $\tUi$.

	\vspace{2mm}
\noindent{\bf Fundings and Competing Interests.} 
ML is partially supported by the National Natural Science Foundation of China (No. 12671049, 12631002, W2612040). WW is partially supported by the NSF grant DMS-2401351.  

The authors have no competing interests to declare that are relevant to the content
of this article. The authors declare that the data supporting the findings of this study
are available within the paper.

\vspace{2mm}
\noindent{\bf Acknowledgment for AI Use.}
The authors used ChatGPT 6.0 for brainstorming that helped refine the formulation of the Levi-relative realization of $\tUi$, and for proofreading. The construction of the dual canonical bases was developed by the authors. The authors have verified all mathematical statements and take full responsibility for the correctness of the results.

%
\section{The preliminaries}
\label{sec:prelim}

In this section, we present quantum groups and formulate iquantum groups in terms of the dual Chevalley generators. We formulate an $\imath$bar involution (which is an anti-involution in our context). 

\subsection{Quantum groups}
\label{subsec:quantum}

Let $C=(c_{ij})_{i,j\in\I}$ be a symmetrizable
generalized Cartan matrix with corresponding Kac-Moody algebra denoted by $\mathfrak{g}$. We fix positive integers $\{d_i\mid i\in \I\}$ which are relatively prime (on each connected component) such that
$DC$ is symmetric, where $D=\diag(d_i\mid i\in\I)$. Let $\{\alpha_i\mid i\in\I\}$ be a set of simple roots of $\mathfrak{g}$, and denote
\[
Q=\bigoplus_{i\in\I}\Z\alpha_i,\qquad
Q^+=\bigoplus_{i\in\I}\N\alpha_i,
\]
where $\N$ denotes the set of nonnegative integers. 
We define a symmetric bilinear form $(\cdot,\cdot)$ on $Q$ by setting
$(\alpha_i,\alpha_j)=d_ic_{ij}$ for all $i,j\in\I$.
The simple reflection $s_i:Q \rightarrow Q$ is defined to be $s_i(\alpha_j)=\alpha_j-c_{ij}\alpha_i$, for $i,j\in \I$.
Denote the Weyl group by $W =\langle s_i\mid i\in \I\rangle$.

Let $v$ be an indeterminate.
Unless otherwise specified, all tensor products are taken over the base field $\Q(v^{1/2})$.
Set $v_i=v^{d_i}$ for $i\in\I$. For $r \in \N, n\in \Z$, denote
\[
[n]_{v_i}=\frac{v_i^n-v_i^{-n}}{v_i-v_i^{-1}},\quad
[r]_{v_i}^!=\prod_{j=1}^r [j]_{v_i},\quad
\qbinom{n}{r}_{v_i}=\frac{[n]_{v_i} [n-1]_{v_i} \cdots [n-r+1]_{v_i}}{[r]_{v_i}^!}.
\]
For elements $x,y$ of an algebra, we write $[x,y]=xy-yx$.
We use variants of quantum groups with dual Chevalley generators as in \cite[\S3.1]{CLPRW}. 

\begin{definition}
\label{def:quantum}
The (Drinfeld double) quantum group $\hU$ is a $\Q(v^{1/2})$-algebra with generators $E_i,F_i,K_i,K'_i$, for $i\in\I$, and relations
\begin{align}
 [E_i,F_j]=\delta_{ij}(v_i^{-1}-v_i)(K_i-K'_i),&  \quad 
 [K_i,K_j]=[K_i,K'_j]=[K'_i,K'_j]=0, \label{eq:qg1}\\
 K_iE_j=v_i^{c_{ij}}E_jK_i,
 & \quad K_iF_j=v_i^{-c_{ij}}F_jK_i, \label{eq:qg2}\\
 K'_iE_j=v_i^{-c_{ij}}E_jK'_i,
 & \quad K'_iF_j=v_i^{c_{ij}}F_jK'_i, \label{eq:qg3}
\end{align}
and for $i \neq j \in \I$,
\begin{align}
 \sum_{r=0}^{1-c_{ij}}(-1)^r\qbinom{1-c_{ij}}r_{v_i}
 E_i^rE_jE_i^{1-c_{ij}-r}&=0, \label{eq:qg4}\\
 \sum_{r=0}^{1-c_{ij}}(-1)^r\qbinom{1-c_{ij}}r_{v_i}
 F_i^rF_jF_i^{1-c_{ij}-r}&=0. \label{eq:qg5}
\end{align}
\end{definition}

The quantum group $\tU$ has the same presentation as $\hU$, with all $K_i,K'_i$
invertible. Note that $K_iK_i'$ ($i\in\I$) are central elements of $\hU$ and $\tU$. The Drinfeld--Jimbo quantum group is
\[
 \U=\hU/\langle K_iK'_i-1\mid i\in\I\rangle,
\]
which is also isomorphic to $\tU/\langle K_iK'_i-1\mid i\in\I\rangle$.

Denote by $\U^\pm$ the subalgebras of $\U$
generated by the $E_i$ and the $F_i$, respectively. Multiplication gives the isomorphism
\begin{equation}
 \tU\cong\U^+\otimes\tU^0\otimes\U^-,
 \qquad
 \tU^0= \Q(v^{\frac{1}{2}}) [K_i^{\pm1},(K'_i)^{\pm1}\mid i\in\I].
 \label{eq:triangular}
\end{equation}
For $\lambda=\sum_i n_i\alpha_i \in Q$, we put
$K_\lambda=\prod_iK_i^{n_i}$ and $K'_\lambda=\prod_i(K'_i)^{n_i}$.
It is known that $\tU$ is
$Q$-graded by setting $\wt(E_i)=\alpha_i$, $\wt(F_i)=-\alpha_i$, and
$\wt(K_i)=\wt(K'_i)=0$. Let $\tU_\mu$ be the homogeneous subspace of $\tU$ of grade $\mu$. Then $\tU=\oplus_{\mu\in Q}\tU_\mu$. 

We endow $\tU$ with a Hopf algebra structure whose comultiplication, counit and antipode are given by
\begin{align}
 \Delta(E_i)=E_i\otimes1+K_i\otimes E_i, 
 & \quad \Delta(F_i)=1\otimes F_i+F_i\otimes K'_i, \label{eq:qgdelta}\\
 \Delta(K_i)=K_i\otimes K_i,
 & \quad \Delta(K'_i)=K'_i\otimes K'_i, \notag\\
 \eps(E_i)=\eps(F_i)=0,
 & \quad \eps(K_i)=\eps(K'_i)=1, \notag\\
 S(E_i)=-K_i^{-1}E_i,
 & \quad S(F_i)=-F_i(K'_i)^{-1},
 \label{eq:qgS}
\end{align}
and $S$ inverts $K_i, K'_i$. Then $\U$ is a
Hopf quotient of $\tU$. The formulas for $\Delta$ and $\eps$ also make $\hU$ a bialgebra (though $\hU$ is not a Hopf algebra). The following symmetries on $\hU$ are well known; cf. e.g. \cite{BG17}. 

\begin{lemma}
    \label{lem:QG bar-involution def}
    (1) There exists an anti-involution (called the bar-involution) $u\mapsto \ov{u}$ on $\hU$ (and also $\tU$, $\U$) given by $\ov{v^{1/2}}=v^{-1/2}$, $\ov{E_i}=E_i$, $\ov{F_i}=F_i$, and $\ov{K_i}=K_i$, $\ov{K_i'}=K_i'$, for $i\in\I$.

    (2) There exists an anti-involution $\sigma$ on $\hU$ (and also $\tU$, $\U$) given by $\sigma(E_i)=E_i,\sigma(F_i)=F_i,$ and $ \sigma(K_i)=K_i', \sigma(K'_i)=K_i$, for $i \in \I$.

    (3) There exists an involution $\omega$ (called Chevalley involution) on $\hU$ (and also $\tU$, $\U$) given by $\omega(E_i)=F_i,\omega(F_i)=E_i, $ and $ \omega(K_i)=K_i', \omega(K'_i)=K_i$, for $i \in \I$.
\end{lemma}

The braid group actions of quantum groups were introduced by Lusztig; see \cite[\S37.1]{Lus93}. In this paper, following \cite{BG17} (see also \cite[Proposition 3.5]{CLPRW}) we use variants of braid group actions
$\tT_i=\tT''_{i,+1}$ ($i\in\I$) normalized as follows:
\begin{align}
	&\tT_i(E_i)=v_i^{-1}F_i(K'_i)^{-1}, \quad
	\tT_i(F_i)=v_iK_i^{-1}E_i, \label{eq:braids}\\
	& \tT_i(K_\lambda)=K_{s_i\lambda}, \quad
	\tT_i(K'_\lambda)=K'_{s_i\lambda}, \\
	& \tT_i(E_j)=v_i^{-\frac{c_{ij}}{2}} (v_i-v_i^{-1})^{c_{ij}}
	\sum_{r+s=-c_{ij}}(-1)^r v_i^{-r}E_i^{(s)}E_jE_i^{(r)},
	\quad \forall j\neq i,  \label{eq:braidpositive}\\
	& \tT_i(F_j)=v_i^{-\frac{c_{ij}}{2}} (v_i-v_i^{-1})^{c_{ij}}
	\sum_{r+s=-c_{ij}}(-1)^r v_i^{-r}F_i^{(s)}F_jF_i^{(r)},
	\quad \forall j\neq i. \label{eq:braidnegative}
\end{align}
Here $E_i^{(r)}=E_i^r/[r]_{v_i}^!, F_i^{(r)}=F_i^r/[r]_{v_i}^!$. The $\widetilde{T}_i$'s satisfy braid relations of $W$ and so $\tT_w=:\tT_{i_1} \cdots \tT_{i_r}$ is well defined for any reduced expression of $w=s_{i_1} \cdots s_{i_r} \in W$. These normalized operators $\tT_i$ satisfy that  
$$\tT_i(\ov{x})=\ov{\tT_i(x)},\quad \forall x\in \tU.$$
The braid group symmetries $\tT_i$ can be descended to $\U$ naturally, which are denoted by $T_i$.

\subsection{Universal iquantum groups}
\label{subsec:satake}

Let $(\I=\wI\cup\bI,\tau)$ be a Satake datum (see \cite[Definition 2.3]{Ko14}); that is, $\bI$ is of finite type, $\tau$ is a diagram involution of $\I$ preserving $\bI$ such that 
\begin{equation}
	\tau|_{Q_\bullet}=-\wb|_{Q_\bullet},\quad
	\alpha_i(\rho_\bullet^\vee)\in\Z,
	\quad \forall i\in\wI \text{ with } \tau i=i,
	\label{eq:admissible}
\end{equation}
where $Q_\bullet=\Z\bI$, $\wb$ is the longest element of the Weyl group $W_\bullet$ for ${\bf U}_{\I_\bullet}$, and $\rho_\bullet^\vee$ is half the sum of the positive black coroots. Also set $Q_\circ=\Z\wI$ and define $Q_\bullet^+$ and $Q^+_\circ$ similar to $Q^+$. We always assume that $d_{\tau i}=d_i$ for $i\in\I$. We form the projections $p_\bullet:Q\to Q_\bullet$ and $p_\circ:Q\to Q_\circ$ along the decomposition $Q=Q_\bullet \oplus Q_\circ$. These are not orthogonal projections. Denote 
\begin{align} \label{Xihi}
X_i=\tT_{\wb}(E_{\tau i}), 
\qquad
h_i=K_{\tau i}K'_i \qquad (i \in \I_\circ), 
\end{align}
and
\begin{align}
    \label{eq:severalLevi}
    \begin{split}
        L_\bullet &=\langle E_b,F_b,K_b^{\pm1},(K'_b)^{\pm1}\mid b\in\bI\rangle, 
    \\
    \widetilde{L}_\bullet
    &=\langle L_\bullet, K_i^{\pm 1}, (K_i')^{\pm 1} \mid i \in \I_\circ \rangle, 
    \qquad \check{L}_\bullet=\langle L_\bullet, h_i^{\pm 1} \mid i \in \I_\circ \rangle.
    \end{split}
\end{align}

Using the identities in \cite[Lemmas 3.4--3.5]{Ko14} and \eqref{eq:braids}--\eqref{eq:braidnegative}, we have
\begin{equation}
	\tT_{\wb}(E_{\tau b})=v_b^{-1}F_b(K'_b)^{-1},\quad
	E_bX_i=v^{-(\alpha_b,\alpha_i)}X_iE_b
    \qquad (b\in \bI,\;i\in \wI). 
	\label{eq:extremal}
\end{equation}

By definition, the universal iquantum group $\tUi$ is the following subalgebra of $\tU$
	\begin{equation}
		\tUi=\left\langle
		L_\bullet,\ h_i^{\pm1},\
		B_i=F_i+\tT_{\wb}(E_{\tau i})K'_i\ \middle|\ i\in\wI
		\right\rangle\subseteq\tU.
		\label{eq:universal}
	\end{equation}
This definition was introduced in \cite{LW22} for quasi-split type, i.e., $\I_\bullet=\varnothing$, and then in \cite[\S2.4]{WZ23} for general Satake diagrams.  
Note that the generators $\widetilde k_i$ therein are denoted by $h_{\tau i}$ here. 

For $\tUi$, it follows by definition that 
\begin{align}
	& [E_b,B_i]=0, \quad
	K_bB_iK_b^{-1}=v^{-(\alpha_b,\alpha_i)}B_i, \quad 
	K'_bB_i(K'_b)^{-1}=v^{(\alpha_b,\alpha_i)}B_i, \quad \forall b \in \I_\bullet, \label{eq:blackrelations}\\
	&h_\lambda B_ih_\lambda^{-1}
	=v^{(\lambda-\tau\lambda,\alpha_i)}B_i, \quad
	\forall \lambda\in Q_\circ, \label{eq:hitwist}
\end{align}
where $h_\lambda=K_{\tau\lambda}K'_\lambda$. The elements $K_bK'_b$, $h_i$ for $\tau i=i$, and $h_ih_{\tau i}$ for $\tau i\ne i$ are central. 

\begin{example}
    \label{exam: quasi-split and split type}
	If $\wI=\varnothing$, then $\tUi=\tU$. For quasi-split type (i.e., when $\bI=\varnothing$), we have $X_i=E_{\tau i}$ and
	$B_i=F_i+E_{\tau i}K'_i$ for all $i\in\I$. If in addition $\tau=\id$, the iquantum group $\tUi $is called split.
\end{example}

For any $i \in \I$, denote
\begin{align}
    \varsigma_{i,\diamond}=\begin{cases}
    1, & i \in \bI,\\
    v^{-\frac{1}{2}(\alpha_i,w_\bullet \tau \alpha_i)}, & i \in \wI.
\end{cases}
\label{eq:parameter c}
\end{align}

\begin{lemma}
    \label{lem:bar-involution on iqg}
    (1) There exists an anti-involution $\iov{\phantom{x}}$ (called the $\imath$bar involution) on $\tUi$ such that for any $i \in \wI$ and $x \in L_\bullet$,
    \[ \iov{v^{1/2}}=v^{-1/2}, \quad \iov{B_i}=B_i, \quad \iov{x}=\ov{x}, \quad \iov{h_i}=\varsigma_{i,\diamond}^{-2} h_i. \]

    (2) There exists an anti-involution $\sigma^\imath$ on $\tUi$ such that for any $i \in \wI$ and $x \in \check{L}_\bullet$,
    \[ \sigma^\imath(B_i)=B_i, \quad \sigma^\imath(x)=\sigma(x). \]
\end{lemma}

\begin{proof}
    (1) Let $\Psi_{\varsigma_\diamond}$ be the algebra automorphism of $\tU$ defined by
    \[ 
    \Psi_{\varsigma_\diamond}(K_i)=\varsigma_{i,\diamond}^{-1} K_i, \quad \Psi_{\varsigma_\diamond}(K'_i)=\varsigma_{i,\diamond}^{-1} K'_i, \quad \Psi_{\varsigma_\diamond}(E_i)=\varsigma_{i,\diamond}^{-1} E_i, \quad \Psi_{\varsigma_\diamond}(F_i)=F_i, \quad \forall i \in \I. 
    \]
    Then $\Psi_{\varsigma_\diamond} \circ \ov{\phantom{x}}$ is an anti-involution on $\tU$. An easy computation shows that
    \[ \Psi_{\varsigma_\diamond}(\ov{B_i})=B_i, \quad \Psi_{\varsigma_\diamond}(\ov{x})=\ov{x}, \quad \Psi_{\varsigma_\diamond}(\ov{h_i})=\varsigma_{i,\diamond}^{-2} h_i. \]
    Therefore the restriction $(\Psi_{\varsigma_\diamond} \circ \ov{\phantom{x}}) \mid_{\tUi}$ is exactly what we want.

    (2) follows from \cite[Proposition 3.12]{WZ23}.
\end{proof}
%
\section{A Levi-relative construction}
\label{sec:source}
In this section, starting with an algebra $\Br$ equipped with multiplication \eqref{eq:rawsource}, we deform it to a new algebra $(\Br,\star)$ using Hopf 2-cocycle twists and braided Hopf structure of parabolic coinvariants.

\subsection{Hopf 2-cocycle twists}
\label{subsec:doubles}

For a Hopf algebra $R$, we write the convolution of linear functions on $R$ as $*$. More explicitly, for any $f,g:R\rightarrow \Q(v^{\frac12})$, the function 
$f*g:R\rightarrow \Q(v^{\frac12})$ is defined by
$$(f*g)(x)=\sum f(x_{(1)})g(x_{(2)}),\quad \text{ for any }x\in R.$$
Here we use the Sweedler notation for the coproduct $\Delta_R$: $\Delta_R(x)=\sum x_{(1)}\otimes x_{(2)}$. A normalized Hopf $2$-cocycle on $R$ is a map
$\kappa:R\otimes R\to\Q(v^{\frac{1}{2}})$ such that for any $x,y,z \in R$
\begin{gather}
	\sum\kappa (x_{(1)},y_{(1)})
	\kappa(x_{(2)}y_{(2)},z)
	=\sum\kappa(y_{(1)},z_{(1)})
	\kappa(x,y_{(2)}z_{(2)}), \label{eq:cocycle}\\
	\kappa(1,x)=\kappa(x,1)=\eps_R(x), \label{eq:normalized}\\
    \kappa * \kappa'=\kappa' * \kappa=\varepsilon_R \otimes \varepsilon_R \text{ for some } \kappa': R \otimes R \rightarrow \Q(v^{\frac{1}{2}}). \label{eq:convolution invertible}
\end{gather}
The Hopf $2$-cocycle $\kappa$ (as normalized by \eqref{eq:normalized}) is a convolution-invertible map with $\kappa'$ as its inverse by \eqref{eq:convolution invertible}; $\kappa'$ will be denoted by $\kappa^{-1}$ below. Following \cite{Doi93, DT94}, we define a new algebra $R_\kappa$ with a new multiplication $\cdot_\kappa$ via the Hopf $2$-cocycle $\kappa$ on the same underlying vector space $R$: 
\begin{equation}
	x\cdot_\kappa y
	=\sum\kappa(x_{(1)},y_{(1)})x_{(2)}y_{(2)}
	\kappa^{-1}(x_{(3)},y_{(3)}),
    \qquad \text{ for }x,y\in R.
	\label{eq:twist}
\end{equation}
The algebra $R_\kappa$ is a Hopf algebra, with the same coalgebra structure $\Delta$ as for $R$ and a new antipode $S_\kappa$ given by
\[ 
S_\kappa(a)=\sum \kappa(a_{(1)},S_R(a_{(2)})) S_R(a_{(3)}) \kappa^{-1}(S_R(a_{(4)}),a_{(5)}). 
\]
If $\kappa,\kappa_1$ are normalized Hopf 2-cocycles on $R$, then
$\kappa_1*\kappa^{-1}$ is a normalized Hopf 2-cocycle on $R_{\kappa}$ and
\begin{equation}
	(R_{\kappa})_{\kappa_1*\kappa^{-1}}=R_{\kappa_1}.
	\label{eq:composition}
\end{equation}
In particular, $(R_{\kappa})_{\kappa^{-1}}=R$. 

A Hopf pairing $\psi$ on $R$ is, by definition, a bilinear form on $R$ such that 
\begin{align}\label{eq:pairaxioms}
\begin{split}\psi(ab,c)=\sum\psi(a,c_{(1)})\psi(b,c_{(2)}),& \quad
\psi(a,bc)=\sum\psi(a_{(1)},b)\psi(a_{(2)},c), \\
		\psi(1,a)=\varepsilon_R(a)=\psi(a,1),& \quad
        \psi(a,S_R(b))=\psi(S_R(a),b),
        \end{split}
\end{align}
for any $a,b,c\in R$.

Recall \cite{Lus93} that $\ff$ is the $\Q(v^{\frac{1}{2}})$-algebra generated by $\vartheta_i$ $(i\in\I)$ subject to the Serre relations
\[ \sum_{r=0}^{1-c_{ij}} (-1)^r \qbinom{1-c_{ij}}{r}_{v_i} \vartheta_i^{r} \vartheta_j \vartheta_i^{1-c_{ij}-r}=0, \quad \forall i \neq j \in \I. \]
This algebra $\ff$ is $Q$-graded by setting $\wt(\vartheta_i)=\alpha_i$. The Borel algebra $\tB$ is generated by $\ff$ and $t_\lambda$, for $\lambda\in Q$, with 
$t_\lambda t_\mu=t_{\lambda+\mu},\  t_0=1,\ 
	t_\lambda\vartheta_i t_{-\lambda}
	=v^{(\lambda,\alpha_i)}\vartheta_i,$ for all $i\in\I,\; \lambda\in Q.$ We further denote $t_i=t_{\alpha_i}$. The Borel algebra $\tB$ is a Hopf algebra, with the coproduct $\Delta_B$, counit $\varepsilon_B$, antipode $S_B$ given by   
\begin{gather*}
    \Delta_B(\vartheta_i)=\vartheta_i\otimes1+t_i\otimes\vartheta_i,\quad
	\Delta_B(t_\lambda)=t_\lambda\otimes t_\lambda,\\
    \varepsilon_B(\vartheta_i)=0, \quad \varepsilon_B(t_i)=1, \\
	S_B(\vartheta_i)=-t_i^{-1}\vartheta_i, \quad S_B(t_i)=t_i^{-1}.
\end{gather*}
Then multiplication provides an isomorphism of vector spaces:
$\tB  \cong \Q(v^{\frac{1}{2}})[t_i^{\pm 1} \mid i \in \I] \otimes  \ff.$ In the rest of the paper we use Sweedler notation $\Delta_B(a)=\sum a_{(1)} \otimes a_{(2)}$.

There exist algebra embeddings $(\cdot)^\pm:\tB \rightarrow \tU$ \cite{Lus93} given by
\begin{align}
    \vartheta_i^+=E_i, \quad t_i^+=K_i, \quad \vartheta_i^-=F_i, \quad t_i^-=K'_i, \quad \forall i \in \I. \label{eq:Borelembedding}
\end{align}
Note that $(\cdot)^+$ is comultiplicative but $(\cdot)^-$ is anti-comultiplicative, i.e., for any $a \in \tB$ we have
\begin{gather*}
    \Delta(a^+)=\sum (a_{(1)})^+ \otimes (a_{(2)})^+, \qquad \Delta(a^-)=\sum (a_{(2)})^- \otimes (a_{(1)})^-.
\end{gather*}
There exists a bar-involution $\ov{\phantom{x}}$ on $\ff$ such that $\ov{v^{1/2}}=v^{-1/2}, \ov{\vartheta_i}=\vartheta_i $.

There exists a symmetric Hopf pairing $\varphi_B$ on $\tB$ determined by
\begin{equation}
	\varphi_B(\vartheta_i,\vartheta_j) =\delta_{ij}(v_i-v_i^{-1}),\quad
	\varphi_B(t_\lambda,t_\mu)=v^{(\lambda,\mu)},\quad
	\varphi_B(\vartheta_i,t_\lambda)
	=\varphi_B(t_\lambda,\vartheta_i)=0.
	\label{eq:fullpair}
\end{equation}
Moreover, $\varphi_B$ is symmetric and nondegenerate on the subspace $\ff$; cf. \cite[\S 1.2.12]{Lus93}; we follow the  normalization given in \cite[\S4.1]{CLPRW}. 

Recalling the projection $p_\circ: Q \rightarrow Q_\circ$, we define the symmetric bilinear pairing
\begin{align}
\begin{split}
c_\bullet:Q\times Q &\longrightarrow \Z,
\\
c_\bullet(\lambda,\mu)&=(\lambda,\mu)-(p_\circ\lambda,p_\circ\mu).
\end{split}
	\label{eq:cform}
\end{align}

\begin{lemma}
	\label{lem:prepair}
	There exists a symmetric Hopf pairing $\varphi_\bullet:\tB \otimes \tB \rightarrow \Q(v^{\frac{1}{2}})$ such that for any $i,j \in \I, \lambda,\mu \in Q$,
	\begin{equation}
\varphi_\bullet(t_\lambda,t_\mu) =v^{c_\bullet(\lambda,\mu)}, \quad
		\varphi_\bullet(\vartheta_i,t_\lambda)=0,\quad
		\varphi_\bullet(\vartheta_i,\vartheta_j)=
		\begin{cases}\delta_{ij}(v_i-v_i^{-1}),&i\in\bI,\\0,&i\in\wI.\end{cases}
		\label{eq:prepair}
	\end{equation}
	In particular, $\varphi_\bullet$ coincides with the counit pairing $\varepsilon_B \otimes \varepsilon_B$ when $\bI=\varnothing$ and coincides with $\varphi_B$ when $\wI=\varnothing$.
\end{lemma}

\begin{proof}
	Let 
    \[
    \ff_\bullet=\EuFo{\vartheta_b \mid b \in \bI},
    \qquad
    \tB_\bullet^\flat=\langle \ff_\bullet, t_\lambda \mid \lambda \in Q \rangle
    \]
    be the subalgebra and the Hopf subalgebra of $\tB$ respectively. Then there exists a Hopf projection 
    \begin{align} \label{proj:flat}
    p_\bullet^\flat:\tB\longrightarrow \tB_\bullet^\flat, 
    \end{align}
    which fixes elements in $\tB_\bullet^\flat$ and kills all $\vartheta_i$ ($i \in \wI$). It is clear that $p_\bullet^\flat$ is a split Hopf map. 
	
	We define a bilinear form $\varphi_\bullet$ on $\tB$ such that, for any $x,y \in \mathbf{f}$ and $\lambda,\mu \in Q$, 
    \begin{align}
        \varphi_\bullet(xt_\lambda,yt_\mu)
	=v^{-(p_\circ\lambda,p_\circ\mu)}	\varphi_B\big(p_\bullet^\flat(xt_\lambda),p_\bullet^\flat(yt_\mu)\big). 
    \end{align}
	One checks that $\varphi_\bullet$ defines a symmetric Hopf pairing on $\tB$ and satisfies \eqref{eq:prepair}. 
\end{proof}

Let $\tB^{\cop}$ be the co-opposite Hopf algebra of $\tB$; it has the same underlying algebra and counit as $\tB$ but the opposite coproduct and the inverse antipode. The tensor product algebra 
\[
\mathscr D=\tB\otimes\tB^{\cop}
\]
is a Hopf algebra with coproduct given by
\[
\Delta_{\mathscr D}(a\otimes b)
=\sum (a_{(1)}\otimes b_{(2)})
\otimes(a_{(2)}\otimes b_{(1)}),
\quad \forall\,a,b\in\tB.
\]
For $\psi=\varphi_\bullet$ or $\varphi_B$, we define
\begin{align}
	\kappa_\psi(a\otimes b,c\otimes d)
	=\eps_B(a)\psi(c,S_B^{-1}(b))\eps_B(d). \label{eq:paircocycle}
\end{align}
It is straightforward to verify that both $\kappa_{\varphi_\bullet}$ and $\kappa_{\varphi_B}$ are normalized Hopf 2-cocycles on $\mathscr D$, and their inverses under convolution are
\begin{align}
	\kappa_\psi^{-1}(a\otimes b,c\otimes d)
	=\eps_B(a)\psi(c,b)\eps_B(d), \quad \psi=\varphi_\bullet \text{ or } \varphi_B. \label{eq:pairinverse}
\end{align}
These are examples of paired-double cocycles of \cite{DT94}. Following \cite{Dr87,Jo95}, we have a Hopf algebra isomorphism $\tU \cong \mathscr D_{\kappa_{\varphi_B}}$, such that
\[ E_i \leftrightarrow \vartheta_i\otimes1 ,\quad
F_i \leftrightarrow 1\otimes\vartheta_i  ,\quad
 K_i \leftrightarrow t_i\otimes1,\quad
 K_i' \leftrightarrow  1\otimes t_i. \]
We always identify $\mathscr D_{\kappa_{\varphi_B}}\equiv \tU$ by this isomorphism.

We set
\begin{equation}
\begin{split}
	\bbtU_\bullet &=\mathscr D_{\kappa_{\varphi_\bullet}},
    \\
\kap &=\kappa_{\varphi_B}*\kappa_{\varphi_\bullet}^{-1}.
    \end{split}
	\label{eq:doubles}
\end{equation}
Then $\kappa_\bullet$ is a normalized Hopf 2-cocycle on $\bbtU_\bullet$ such that  $(\bbtU_\bullet)_{\kap}=\tU$. The multiplication, unit, comultiplication, counit and antipode on $\bbtU_\bullet$ are denoted by $m_\bullet, 1_\bullet, \Delta_\bullet, \varepsilon_\bullet $ and $ S_\bullet$ respectively. 

In $\bbtU_\bullet$ we denote
\begin{equation}
	\calE_i=\vartheta_i\otimes1,\quad
	\calF_i=1\otimes\vartheta_i,\quad
	\calK_i=t_i\otimes1,\quad
	\calK'_i=1\otimes t_i.
	\label{eq:calgenerators}
\end{equation}
Their counterparts in $\tU$ are $E_i,F_i,K_i,K'_i$.
We write
\begin{equation}
	\jmath:\tU \longrightarrow \bbtU_\bullet
	\label{eq:carrier}
\end{equation}
for the identity on the ordered tensor coalgebra, that is, $\jmath$ is induced by the identity of vector space $\tB \otimes \tB^{\mathrm{cop}}$ by identifying $\mathscr D_{\kappa_{\varphi_B}}$ with $\tU$. This is a coalgebra isomorphism but is generally not an algebra map. We omit the $\cdot_\bullet$ whenever the ambient algebra $\bbtU_\bullet$ is clear from the context. 

\begin{lemma}
	\label{lem:D_bulletrelations} The $\bbtU_\bullet$ is a $\Q(v^{\frac{1}{2}})$-algebra generated by $\calE_i,\calF_i,\calK_i,\calK_i' \; (i \in \I)$, with $\calK_i,\calK_i'$ invertible, subject to the  following relations:
	\begin{align}
		\begin{split}
			& [\calK_i,\calK_j]=[\calK_i',\calK_j']=[\calK_i,\calK_j']=0,\\
			&\calK_i\calE_j\calK_i^{-1}
			=v^{(\alpha_i,\alpha_j)}\calE_j, \quad
			\calK'_i \calF_j(\calK'_{i})^{-1}
			=v^{(\alpha_i,\alpha_j)}\calF_j, \\
			&\calK_i\calF_j\calK_i^{-1}
			=v^{-c_\bullet(\alpha_i,\alpha_j)}\calF_j, \quad
			\calK'_i \calE_j (\calK'_i)^{-1}
			=v^{-c_\bullet(\alpha_i,\alpha_j)}\calE_j,\\
			&[\calE_i,\calF_j]=
			\begin{cases}
				\delta_{ij}(v_i-v_i^{-1})(\calK'_i-\calK_i),&i\in\bI,\\
				0,&i\in\wI,
			\end{cases}\\
			&\sum_{r=0}^{1-c_{ij}}(-1)^r\qbinom{1-c_{ij}}r_{v_i}
				\calE_i^r \calE_j \calE_i^{1-c_{ij}-r}=0, \quad \forall i \neq j \in \I, \\
			&\sum_{r=0}^{1-c_{ij}}(-1)^r\qbinom{1-c_{ij}}r_{v_i}
				\calF_i^r \calF_j \calF_i^{1-c_{ij}-r}=0, \quad \forall i \neq j \in \I.
		\end{split}\label{eq:rawrelations}
	\end{align}
	The comultiplication $\Delta_\bullet$ of $\bbtU_\bullet$ is formally given by the same formula \eqref{eq:qgdelta}. 
\end{lemma}

\begin{proof}
The formulas in \eqref{eq:rawrelations} follow by substituting \eqref{eq:paircocycle} in
	\eqref{eq:twist}. Let $\mathbb U$ be the algebra generated by $e_i,f_i,k_i^{\pm 1},k_i'^{\pm 1}$ $(i \in \I)$ with $k_i,k'_i$ invertible, subject to the relations in \eqref{eq:rawrelations} with $\calE_i,\calF_i,\calK_i,\calK_i'$ replaced by $e_i,f_i,k_i,k_i'$, respectively. Then there is a surjective algebra map $\Psi: \mathbb U \rightarrow \bbtU_\bullet$, such that
    $\Psi(e_i)=\calE_i, \  \Psi(f_i)=\calF_i, \  \Psi(k_i)=\calK_i, \  \Psi(k'_i)=\calK_i'.$ 
    It remains to show that $\Psi$ is injective. Let $\mathbb U^{\ge 0}=\EuFo{e_i,k_i^{\pm 1} \mid i \in \I}$ and $\mathbb U^{\le 0}=\EuFo{f_i,(k_i')^{\pm 1} \mid i \in \I}$. It is direct to verify that the restriction of $\Psi$ gives algebra isomorphisms 
    \begin{align*}
        \Psi_{\ge 0}: \mathbb U^{\ge 0} \longrightarrow \tB \otimes 1 =\tB, 
        \qquad \Psi_{\le 0}: \mathbb U^{\le 0} \longrightarrow 1 \otimes \tB^{\mathrm{cop}}=\tB.
    \end{align*}
    We denote their inverses by $\Phi_{\ge 0}$ and $\Phi_{\le 0}$, respectively. 
    For any $a,b \in \tB$, let $\Phi(a \otimes b)=\Phi_{\ge 0}(a) \Phi_{\le 0}(b)$. By the defining relations of $\mathbb U$, every element of $\mathbb U$ is a linear combination of products $xy$ with $x\in\mathbb U^{\geq 0}$ and $y\in\mathbb U^{\leq 0}$. Then we have $\Phi \Psi=\id_{\mathbb U}$ and thus $\Psi$ is injective.
\end{proof}

Similar to \eqref{eq:triangular}, the multiplication provides us a triangular decomposition
    \begin{align}
        \label{eq:D_bullet triangular}
        \bbtU_\bullet \cong \bbU_\bullet^+ \otimes \bbtU_\bullet^{0} \otimes \bbU_\bullet^-,
    \end{align}
where $\bbU_\bullet^{\pm}=\jmath(\U^{\pm})$ and $\bbtU_\bullet^{0}=\jmath(\tU^{0})$.
For any $\mu \in Q$, denote
\begin{align} \label{eq:calKh}
(\bbtU_\bullet)_\mu=\jmath(\tU_\mu), \quad \calK_\mu=\jmath(K_\mu), \quad \calK'_\mu=\jmath(K'_\mu), \quad \mathfrak{h}_\mu=\calK_{\tau\mu}\calK'_\mu.
\end{align}
Write $\fh_i=\fh_{\alpha_i}$ for short. Let
\begin{align*}
	\calL_\bullet &=\langle\calE_b,\calF_b,\calK_b^{\pm1},
	(\calK'_b)^{\pm1}\mid b\in\bI\rangle,
    \\
	\widetilde{\calL}_\bullet
	&=\langle\calL_\bullet,\calK_i^{\pm1},(\calK'_i)^{\pm1}\mid i\in\I\rangle,
    \qquad	\check{\calL}_\bullet=\langle\calL_\bullet,\mathfrak{h}_i^{\pm1}\mid i\in\wI\rangle.
\end{align*}
denote Hopf subalgebras of $\bbtU_\bullet$. Then \eqref{eq:D_bullet triangular} restricts to isomorphisms $\calL_\bullet \cong \calL_\bullet^+ \otimes \calL_\bullet^0 \otimes \calL_\bullet^-$, $\widetilde{\calL}_\bullet \cong \calL_\bullet^+ \otimes \widetilde{\calL}_\bullet^0 \otimes \calL_\bullet^-$ and $\check{\calL}_\bullet \cong \calL_\bullet^+ \otimes \check{\calL}_\bullet^0 \otimes \calL_\bullet^-$, where $\calL_\bullet^\pm:=\bbU_\bullet^{\pm}\cap \calL_\bullet$, $\calL_\bullet^0:=\bbtU_\bullet^0\cap \calL_\bullet$, and the remaining notation is defined analogously. We also denote
\begin{align}
\begin{split}
    \calP_\bullet^+=\langle\calL_\bullet,\calE_i\mid i\in\wI\rangle,&
\quad
\calP_\bullet^{-}
=\langle\calL_\bullet,\calF_i\mid i\in\wI\rangle,\\
P_\bullet^+=\langle L_\bullet,E_i\mid i\in\wI\rangle,& \quad P_\bullet^-=\langle L_\bullet,F_i\mid i\in\wI\rangle.
\end{split}
    \label{eq:parabolics}
\end{align}
These are subalgebras of $\bbtU_\bullet$ and $\tU$, respectively. Recall subalgebras $L_\bullet,\tL_\bullet$ and $\check{L}_\bullet$ given by \eqref{eq:severalLevi}. Thanks to Lemma \ref{lem:D_bulletrelations} the restriction of $\jmath$ gives Hopf algebra isomorphisms
\[ 
\jmath_{L_\bullet}: L_\bullet \longrightarrow \calL_\bullet, 
\qquad 
\jmath_{\widetilde{L}_\bullet}: \widetilde{L}_\bullet \longrightarrow \widetilde{\calL}_\bullet, 
\qquad 
\jmath_{\check{L}_\bullet}:\check{L}_\bullet \longrightarrow \check{\calL}_\bullet, 
\]
and algebra isomorphisms
\[ 
\jmath_{P^{\pm}_\bullet}:P^\pm_\bullet \longrightarrow \calP^\pm_\bullet. 
\]

\subsection{Parabolic coinvariants}
\label{subsec:coinvariants}

We review some results in \cite{Rad85} and follow the modern account in \cite[Chapter 3]{HS20}.

Clearly, $\bbtU_\bullet$ is a left (resp. right) $\widetilde{\calL}_\bullet$-module under the left (resp. right) adjoint action $\ltb$ (resp. $\rtb$) of $\widetilde{\calL}_\bullet$ by
\[ 
h \ltb a:=\sum h_{(1)} a S_\bullet(h_{(2)}), \quad a \rtb h:= \sum S_\bullet(h_{(1)}) a h_{(2)}, \quad \forall h \in \widetilde{L}_\bullet, a \in \bbtU_\bullet.  
\]

We define the parabolic subalgebras of $\bbtU_\bullet$:  
\[
\caltP_\bullet^+
=\langle\widetilde{\calL}_\bullet,\calE_i\mid i\in\wI\rangle,
\qquad
\caltP_\bullet^-
=\langle\widetilde{\calL}_\bullet,\calF_i\mid i\in\wI\rangle.
\]
Then we define the split Hopf projections 
\[
\pi_\bullet^\pm:\caltP_\bullet^\pm\longrightarrow\widetilde{\calL}_\bullet,
\]
where $\pi_\bullet^+$ (and resp. $\pi_\bullet^-$) fixes $\widetilde{\calL}_\bullet$ and annihilates $\calE_i$ (and resp. $\calF_i$) for any $i \in \I_\circ$. Denote
\[ 
\Delta_\bullet^+=(\pi_\bullet^+ \otimes \id) \Delta_\bullet: \caltP^+_\bullet \rightarrow \widetilde{\calL}_\bullet \otimes \caltP^+_\bullet, \qquad
\Delta_\bullet^-=(\id \otimes \pi_\bullet^-) \Delta_\bullet: \caltP^-_\bullet \rightarrow \caltP^-_\bullet \otimes \widetilde{\calL}_\bullet.  \]
Then $(\caltP_\bullet^+,\Delta_\bullet^+)$ becomes a left $\widetilde{\calL}_\bullet$-comodule and $(\caltP^-_\bullet,\Delta_\bullet^-)$ becomes a right $\widetilde{\calL}_\bullet$-comodule. Let 
\begin{align}
	\calR_\bullet^-&=\{a\in\caltP_\bullet^-\mid
	(\pi_\bullet^-\otimes\id)\Delta_\bullet(a)=1\otimes a\},  \label{eq:negative radical}\\
    \calR_\bullet^+&=\{p\in\caltP_\bullet^+\mid
	(\id\otimes\pi_\bullet^+)\Delta_\bullet(p)=p\otimes1\}. \label{eq:positive radical}
\end{align}
One can verify that $(\calR_\bullet^-,\rtb)$ is a right $\widetilde{\calL}_\bullet$-module and $(\calR_\bullet^-,\rho_{\calR_\bullet^-}:=\Delta_\bullet^-|_{\calR_\bullet^-})$ is a right $\widetilde{\calL}_\bullet$-comodule. Now we give the bialgebra structure of $\calR_\bullet^-$. It is clear that $\calR_\bullet^-$ is a subalgebra of $\bbtU_\bullet$. Let
\begin{align}
    \bDel_{\calR_\bullet^-}(a)=\sum a^{(1)}\otimes a^{(2)}=\sum a_{(1)} \otimes S_\bullet(\pi_\bullet^-(a_{(2)}))a_{(3)}, \quad \forall a \in \calR_\bullet^-. \label{eq:braidcoproduct of A_bullet}
\end{align}
Recall the right-right Yetter-Drinfeld category $\mathcal{YD}^{\widetilde{\calL}_\bullet}_{\widetilde{\calL}_\bullet}$ and its braiding on $\calR_\bullet^- \otimes \calR_\bullet^-$ defined by
\begin{align}
    c_{\calR_\bullet^-,\calR_\bullet^-}(a \otimes b)=\sum b_{[0]} \otimes (a \rtb b_{[1]}), \quad \forall a,b \in \calR_\bullet^-. \label{eq:braiding}
\end{align}
For more details on the Yetter-Drinfeld category, see \cite{Mon93,HS20}.
\begin{lemma}
    \label{lem:bialg R in rr-YD cat}
    (1) $(\calR_\bullet^-,\rtb,\rho_{\calR_\bullet^-})$ is a right-right Yetter-Drinfeld $\widetilde{\calL}_\bullet$-module, i.e., for any $h \in \widetilde{\calL}_\bullet$ and $a \in \calR_\bullet^-$,
    \begin{align}
        \rho_{\calR_\bullet^-}(a \rtb h)=\sum (a_{[0]} \rtb h_{(2)}) \otimes S_\bullet(h_{(1)}) a_{[1]} h_{(3)},
        \label{eq:YDaxiom}
    \end{align}
    where $\rho_{\calR_\bullet^-}(a)=\sum a_{[0]} \otimes a_{[1]}$.

    (2) $(\calR_\bullet^-,\bDel_{\calR_\bullet^-},\varepsilon_\bullet)$ is a coalgebra, where $\varepsilon_\bullet$ is the counit of $\bbtU_\bullet$.

    (3) $(\calR_\bullet^-,\rtb,\rho_{\calR_\bullet^-},m_\bullet,1_\bullet, \bDel_{\calR_\bullet^-}, \varepsilon_\bullet)$ is a bialgebra in $\mathcal{YD}^{\widetilde{\calL}_\bullet}_{\widetilde{\calL}_\bullet}$, where $m_\bullet$ and $ 1_\bullet$ are the multiplication and the unit of $\bbtU_\bullet$ respectively. More explicitly, $m_\bullet, 1_\bullet,\bDel_{\calR_\bullet^-}, \varepsilon_\bullet$ are both $\widetilde{\calL}_\bullet$-module maps and $\widetilde{\calL}_\bullet$-comodule maps, and $\bDel_{\calR_\bullet^-}, \varepsilon_\bullet$ are algebra morphisms in $\mathcal{YD}^{\widetilde{\calL}_\bullet}_{\widetilde{\calL}_\bullet}$.
\end{lemma}

\begin{proof}
    Let $a , b \in \calR_\bullet^-$ and $h \in \widetilde{\calL}_\bullet$.
    
    (1) A straightforward computation gives \eqref{eq:YDaxiom}:
    \begin{align*}
        \rho_{\calR_\bullet^-} ( a \rtb h)
        =& \sum \rho_{\calR_\bullet^-} (S_\bullet(h_{(1)}) a h_{(2)})\\
        =& \sum S_\bullet(h_{(2)}) a_{(1)} h_{(3)} \otimes \pi_\bullet^-(S_\bullet(h_{(1)}) a_{(2)} h_{(4)} ) \\
        =& \sum (a_{[0]} \rtb h_{(2)}) \otimes S_\bullet(h_{(1)}) a_{[1]} h_{(3)}.
    \end{align*}

    (2) We shall check that 
    \begin{align}
    \bDel_{\calR_\bullet^-}(\calR_\bullet^-) &\subseteq \calR_\bullet^- \otimes \calR_\bullet^-
    \label{eq:coproductR}
    \\
        (\bDel_{\calR_\bullet^-} \otimes \id_{\calR_\bullet^-})\bDel_{\calR_\bullet^-}(a)&= (\id_{\calR_\bullet^-} \otimes \bDel_{\calR_\bullet^-}) \bDel_{\calR_\bullet^-}(a), \label{eq:radcoass}\\
        (\varepsilon_\bullet \otimes \id_{\calR_\bullet^-}) \bDel_{\calR_\bullet^-} (a)&= a=(\id_{\calR_\bullet^-} \otimes \varepsilon_\bullet) \bDel_{\calR_\bullet^-}(a). \label{eq:radcounit}
    \end{align}
    
    For any $x \in \caltP_\bullet^-$, let
    \begin{align}
        \label{eq:negaradPi}
        \Pi_{\calR_\bullet^-}(x):=\sum S_\bullet(\pi_\bullet^-(x_{(1)})) x_{(2)}.
    \end{align}
    Then $\bDel_{\calR_\bullet^-}=(\id \otimes \Pi_{\calR_\bullet^-}) \Delta_\bullet$, and
    \begin{align*}
         (\pi_\bullet^- \otimes \id) \Delta_\bullet \Pi_{\calR_\bullet^-}(x)
         =& \sum \pi_\bullet^- ( S_\bullet \pi_\bullet^-(x_{(2)}) x_{(3)}) \otimes S_\bullet \pi_\bullet^-(x_{(1)}) x_{(4)} \\
         =& \sum \pi_\bullet^-(S_\bullet(x_{(2)}) x_{(3)})\otimes S_\bullet \pi_\bullet^-(x_{(1)}) x_{(4)} \\
         =& 1 \otimes \Pi_{\calR_\bullet^-}(x).
    \end{align*}
    Hence $\Pi_{\calR_\bullet^-}(\caltP_\bullet^-) \subseteq \calR_\bullet^-$. By \eqref{eq:negative radical}, we have
    \begin{align}
        \sum \pi_\bullet^-(a_{(1)}) \otimes a_{(2)} \otimes a_{(3)}=(\pi_\bullet^- \otimes \Delta_\bullet) \Delta_\bullet(a)
        = \sum 1 \otimes a_{(1)} \otimes a_{(2)}, \quad \forall a \in \calR_\bullet^-.
        \label{eq:piandbdel}
    \end{align}
    Applying $(m_\bullet \otimes \id) (S_\bullet \otimes \id \otimes \id)$ on \eqref{eq:piandbdel}, one obtains
    \begin{align*}
        (\Pi_{\calR_\bullet^-} \otimes \id) \Delta_\bullet(a)=\Delta_\bullet(a), \quad \forall a \in \calR_\bullet^-.
    \end{align*}
    Therefore
    \[ \bDel_{\calR_\bullet^-}(\calR_\bullet^-)=(\id \otimes \Pi_{\calR_\bullet^-}) \Delta_\bullet(\calR_\bullet^-)=(\Pi_{\calR_\bullet^-} \otimes \Pi_{\calR_\bullet^-}) \Delta_\bullet(\calR_\bullet^-) \subseteq \calR_\bullet^- \otimes \calR_\bullet^-, \]
    that is, \eqref{eq:coproductR} holds.
    
    For \eqref{eq:radcoass}, we have
    \begin{align*}
        (\bDel_{\calR_\bullet^-} \otimes \id_{\calR_\bullet^-})\bDel_{\calR_\bullet^-}(a)
        =& \sum a_{(1)} \otimes S_\bullet\pi_\bullet^-(a_{(2)}) a_{(3)} \otimes S_\bullet \pi_\bullet^-(a_{(4)}) a_{(5)} \\
        =& \sum a_{(1)} \otimes S_\bullet \pi_\bullet^-(a_{(4)}) a_{(5)} \otimes S_\bullet \pi_\bullet^-(a_{(6)}) S_\bullet (\pi_\bullet^-(a_{(2)}) \pi_\bullet^-S_\bullet (a_{(3)})) a_{(7)} \\
        =& \sum a_{(1)} \otimes S_\bullet \pi_\bullet^-(a_{(4)}) a_{(5)} \otimes S_\bullet \pi_\bullet^- ( S_\bullet \pi_\bullet^-(a_{(3)}) a_{(6)} ) S_\bullet \pi_\bullet^-(a_{(2)}) a_{(7)} \\
        =& (\id_{\calR_\bullet^-} \otimes \bDel_{\calR_\bullet^-}) \bDel_{\calR_\bullet^-}(a).
    \end{align*}
    The second equality of \eqref{eq:radcounit} is clear. For the first equality of \eqref{eq:radcounit}, we have
    \[ (\varepsilon_\bullet \otimes \id_{\calR_\bullet^-}) \bDel_{\calR_\bullet^-} (a)=\sum \varepsilon_\bullet(a_{(1)}) S_\bullet \pi_\bullet^-(a_{(2)}) a_{(3)}=\sum S_\bullet \pi_\bullet^-(a_{(1)}) a_{(2)}=a, \]
    where the last equality above follows from \eqref{eq:negative radical}.
    
    (3) We need to check the following identities:
    \begin{align}
    (ab) \rtb h &= \sum (a \rtb h_{(1)}) (b \rtb h_{(2)}), \label{eq:multmod}\\
    \rho_{\calR_\bullet^-}(ab)&= \sum a_{[0]} b_{[0]} \otimes a_{[1]} b_{[1]}, \label{eq:multcomod} \\
    1_{\calR_\bullet^-} \rtb h &= \varepsilon_\bullet(h) 1_{\calR_\bullet^-}, \label{eq:unitmod}\\
    \rho_{\calR_\bullet^-}(1_{\calR_\bullet^-}) &= 1_{\calR_\bullet^-} \otimes 1_{\widetilde{\calL}_\bullet}, \label{eq:unitcomod}\\
    \bDel_{\calR_\bullet^-}(a \rtb h) &= \bDel_{\calR_\bullet^-}(a)\rtb h, \label{eq:comultmod}\\
   (\bDel_{\calR_\bullet^-} \otimes \id_{\widetilde{\calL}_\bullet}) \rho_{\calR_\bullet^-} (a) &=\rho_{\calR_\bullet^- \otimes \calR_\bullet^-} \bDel_{\calR_\bullet^-}(a), \label{eq:comultcomod} \\
    \varepsilon_\bullet( a \rtb h ) &=\varepsilon_\bullet(a) \varepsilon_\bullet(h), \label{eq:counitmod} \\
    (\varepsilon_\bullet \otimes \id_{\widetilde{\calL}_\bullet}) \rho_{\calR_\bullet^-}(a) &= \varepsilon_\bullet(a) 1_{\widetilde{\calL}_\bullet}, \label{eq:counitcomod}\\
    \bDel_{\calR_\bullet^-}(ab) &= (m_\bullet \otimes m_\bullet) (\id_{\calR_\bullet^-} \otimes c_{\calR_\bullet^-,\calR_\bullet^-} \otimes \id_{\calR_\bullet^-}) (\bDel_{\calR_\bullet^-} \otimes \bDel_{\calR_\bullet^-}) (a \otimes b),
	\label{eq:braidedcomult} \\
    \varepsilon_\bullet(ab) &=\varepsilon_\bullet(a) \varepsilon_\bullet(b). \label{eq:braidedcounit}
\end{align}
The formulas \eqref{eq:unitmod}, \eqref{eq:unitcomod}, \eqref{eq:counitmod} and \eqref{eq:braidedcounit} are clear. For \eqref{eq:counitcomod}, we have
\[ (\varepsilon_\bullet \otimes \id_{\widetilde{\calL}_\bullet}) \rho_{\calR_\bullet^-}(a)=\sum \varepsilon_\bullet(a_{(1)}) \pi_\bullet^-(a_{(2)}) =\pi_\bullet^-(a)=\sum \pi_\bullet^-(a_{(1)}) \varepsilon_\bullet(a_{(2)})=\varepsilon_\bullet(a) 1_{\widetilde{\calL}_\bullet},  \]
where the last equality follows from \eqref{eq:negative radical}. Therefore both the unit and the counit of $\calR_\bullet^-$ are $\widetilde{\calL}_\bullet$-module maps and $\widetilde{\calL}_\bullet$-comodule maps, and the counit of $\calR_\bullet^-$ is an algebra morphism in $\mathcal{YD}^{\widetilde{\calL}_\bullet}_{\widetilde{\calL}_\bullet}$.

For \eqref{eq:multmod}, we have
\[ (ab) \rtb h=\sum S_\bullet(h_{(1)}) ab h_{(2)} =\sum S_\bullet(h_{(1)}) a h_{(2)} S_{\bullet}(h_{(3)}) b h_{(4)}=\sum (a \rtb h_{(1)}) (b \rtb h_{(2)}). \]

For \eqref{eq:multcomod}, we have
\[ \rho_{\calR_\bullet^-}(ab)=\sum (ab)_{(1)} \otimes \pi_\bullet^-((ab)_{(2)}) = \sum a_{(1)} b_{(1)} \otimes \pi_\bullet^-(a_{(2)}) \pi_\bullet^-(b_{(2)})=\sum a_{[0]} b_{[0]} \otimes a_{[1]} b_{[1]}.\]

For \eqref{eq:comultmod}, we have
\begin{align*}
    \bDel_{\calR_\bullet^-}(a \rtb h)=& \sum (a \rtb h)_{(1)} \otimes S_\bullet(\pi_\bullet^-((a \rtb h)_{(2)})) (a \rtb h)_{(3)} \\
    =& \sum (S_\bullet(h_{(3)}) a_{(1)} h_{(4)}) \otimes S_\bullet(\pi_\bullet^-(S_\bullet(h_{(2)}) a_{(2)} h_{(5)})) (S_\bullet(h_{(1)}) a_{(3)} h_{(6)})\\
    =& \sum S_\bullet(h_{(3)}) a_{(1)} h_{(4)} \otimes S_\bullet(h_{(5)}) \pi_\bullet^- S_\bullet(a_{(2)}) S^2_\bullet(h_{(2)}) S_\bullet(h_{(1)}) a_{(3)} h_{(6)}\\
    =& \sum S_\bullet(h_{(1)}) a_{(1)} h_{(2)} \otimes S_\bullet(h_{(3)})  S_\bullet \pi_\bullet^-(a_{(2)}) a_{(3)} h_{(4)}\\
    =& \sum (a^{(1)} \rtb h_{(1)}) \otimes ( a^{(2)} \rtb h_{(2)})\\
    =&\ \bDel_{\calR_\bullet^-}(a) \rtb h.
\end{align*}

For \eqref{eq:comultcomod}, we have
\begin{align*}
    (\bDel_{\calR_\bullet^-} \otimes \id_{\widetilde{\calL}_\bullet}) \rho_{\calR_\bullet^-}(a)
    =& \sum (a_{[0]})^{(1)} \otimes (a_{[0]})^{(2)} \otimes a_{[1]}\\
    =& \sum a_{(1)} \otimes S_\bullet(\pi_\bullet^-(a_{(2)}))a_{(3)} \otimes \pi_\bullet^-(a_{(4)}) \\
    =& \sum a_{(1)} \otimes S_\bullet(\pi_\bullet^-(a_{(4)}))a_{(5)} \otimes \pi_\bullet^-(a_{(2)} S_\bullet(a_{(3)})a_{(6)}) \\
    =& \sum a_{(1)} \otimes S_\bullet(\pi_\bullet^-(a_{(4)}))a_{(5)} \otimes \pi_\bullet^-(a_{(2)}) \pi_\bullet^-(S_\bullet(\pi_\bullet^-(a_{(3)}))a_{(6)}) \\
    =& \rho_{\calR_\bullet^- \otimes \calR_\bullet^-}( \sum a_{(1)} \otimes S_\bullet(\pi_\bullet^-(a_{(2)}))a_{(3)} )\\
    =& \rho_{\calR_\bullet^- \otimes \calR_\bullet^-} \bDel_{\calR_\bullet^-} (a).
\end{align*}
Therefore both multiplication and comultiplication of $\calR_\bullet^-$ are $\widetilde{\calL}_\bullet$-module maps and $\widetilde{\calL}_\bullet$-comodule maps.

For \eqref{eq:braidedcomult}, we have
\begin{align*}
    \bDel_{\calR_\bullet^-}(ab)=& \sum a_{(1)} b_{(1)} \otimes S_\bullet(\pi_\bullet^-(b_{(2)})) S_\bullet(\pi_\bullet^-(a_{(2)})) a_{(3)} b_{(3)} \\
    =& \sum a_{(1)} b_{(1)} \otimes (S_\bullet(\pi_\bullet^-(b_{(2)})) S_\bullet(\pi_\bullet^-(a_{(2)}))a_{(3)} \pi_\bullet^-(b_{(3)})) S_\bullet(\pi_\bullet^-(b_{(4)}))b_{(5)} \\
    =& \sum a_{(1)} b_{(1)} \otimes ( (S_\bullet(\pi_\bullet^-(a_{(2)}))a_{(3)}) \rtb \pi_\bullet^-(b_{(2)}) ) S_\bullet(\pi_\bullet^-(b_{(3)}))b_{(4)} \\
    =& \sum a^{(1)} (b^{(1)})_{[0]} \otimes ( a^{(2)} \rtb (b^{(1)})_{[1]} ) b^{(2)} \\
    =& (m_\bullet \otimes m_\bullet) (\id_{\calR_\bullet^-} \otimes c_{\calR_\bullet^-,\calR_\bullet^-} \otimes \id_{\calR_\bullet^-}) (\bDel_{\calR_\bullet^-} \otimes \bDel_{\calR_\bullet^-}) (a \otimes b).
\end{align*}
Therefore $\bDel_{\calR_\bullet^-}$ is an algebra morphism in $\mathcal{YD}^{\widetilde{\calL}_\bullet}_{\widetilde{\calL}_\bullet}$. The lemma is proved. 
\end{proof}

Now we can define Radford's bialgebra $\widetilde{\calL}_\bullet \# \calR_\bullet^-$ following \cite{Rad85} or \cite[\S 3.8]{HS20}. The underlying vector space of $\widetilde{\calL}_\bullet \# \calR_\bullet^-$ is $\widetilde{\calL}_\bullet \otimes \calR_\bullet^-$ and we write $h \# a:=h \otimes a$. The bialgebra structure of $\widetilde{\calL}_\bullet \# \calR_\bullet^-$ is defined by
\begin{align} \label{eq:Radfordbiprod}
\begin{split}
    (h\# a)(k \# b):=& \sum hk_{(1)} \# (a \rtb k_{(2)})b, \\
    \Delta_{\widetilde{\calL}_\bullet \# \calR_\bullet^-}(h \# a):=& \sum (h_{(1)} \# (a^{(1)})_{[0]}) \otimes (h_{(2)} (a^{(1)})_{[1]} \# a^{(2)} ),\\
    1_{\widetilde{\calL}_\bullet \# \calR_\bullet^-}:=& \ 1_{\widetilde{\calL}_\bullet} \# 1_{\calR_\bullet^-},\\
    \varepsilon_{\widetilde{\calL}_\bullet \# \calR_\bullet^-}(h \# a):=& \ \varepsilon_\bullet(h) \varepsilon_\bullet(a).
    \end{split}
\end{align}
Then the multiplication of $\caltP_\bullet^-$ gives a bialgebra isomorphism (see \cite[Theorem 3]{Rad85})
\begin{equation}
    \caltP_\bullet^- \cong \widetilde{\calL}_\bullet \# \calR_\bullet^-.
    \label{eq:P=LR}
\end{equation}

In a similar way,  $(\calR_\bullet^+,\ltb,\Delta_\bullet^+)$ with some suitable algebra and coalgebra structure becomes a bialgebra in the left-left Yetter-Drinfeld category $\leftindex_{\widetilde{\calL}_\bullet}^{\widetilde{\calL}_\bullet}{\mathcal{YD}}$, and the multiplication of $\caltP_\bullet^+$ gives a bialgebra isomorphism 
\begin{equation}
    \caltP_\bullet^+ \cong \calR_\bullet^+ \# \widetilde{\calL}_\bullet.
    \label{eq:P+=RL}
\end{equation}

The above procedure also works for $\tU$. Then we can define the parabolic subalgebras $\tP_\bullet^\pm$ of $\tU$, the split Hopf projections $\pi^\pm: \tP_\bullet^\pm \rightarrow \widetilde{L}_\bullet$, and the coactions $\Delta^\pm$ on $\tP_\bullet^\pm$ of $\widetilde{L}_\bullet$. Denote
\begin{align}
	R_{\bullet}^{-}&=\{a\in \tP_\bullet^-\mid
	(\pi^-\otimes\id)\Delta(a)=1\otimes a\},  \label{eq:QGnegarad}\\
    R_\bullet^+&=\{p\in \tP_\bullet^+\mid
	(\id \otimes \pi^+)\Delta(p)=p\otimes1\}. \label{eq:QGposirad}
\end{align}
(Note that the counterparts of $R_\bullet^-, R_\bullet^+$ were denoted by  $\calR_{\I_\bullet}^{-,r},\calR_{\I_\bullet}^{+,l}$ in \cite[\S 2.2]{KY26} who work in Letzter's setting of $\Ui$, and various statements therein can be transferred with mild modifications to our setting of $\tUi$.) Since $\jmath: \tU \rightarrow \bbtU_\bullet$ is a coalgebra isomorphism, we have $\jmath(R_\bullet^-)=\calR_\bullet^-$ and $\jmath(R_\bullet^+)=\calR_\bullet^+$.

\begin{lemma}
    \label{lem:radgenerators}
$\calR_\bullet^-$ is a right coideal subalgebra of $ \bbtU_\bullet^0 \bbU_\bullet^-$ generated by the union of subspaces $\bigcup_{i \in \I_\circ} \calF_i \triangleleft_\bullet \widetilde{\calL}_\bullet $, and $\calR_\bullet^+$ is a left coideal subalgebra of $\bbU_\bullet^+ \bbtU_\bullet^0$ generated by the union of subspaces $\bigcup_{i \in \I_\circ} \widetilde{\calL}_\bullet \triangleright_\bullet \calE_i$.
\end{lemma}
\begin{proof}
We only prove for $\calR_\bullet^-$ as the case for $\calR_\bullet^+$ is similar.
    By \cite[Corollary 2.3]{KY26}, $R_\bullet^- \subseteq \U^-$ is a right coideal subalgebra of $\tU^0\U^-$ generated by the union of subspaces $\bigcup_{i \in \I_\circ} F_i \triangleleft \widetilde{L}_\bullet $. Therefore $\calR_\bullet^- =\jmath(R_\bullet^-) \subseteq \jmath(\U^-) =\bbU_\bullet^-$ is a right coideal of $\bbtU_\bullet^0 \bbU_\bullet^-$. Since $ P^-_\bullet \cong \calP^-_\bullet$ as algebras, $F_i \triangleleft K_j$ is a scalar multiple of $F_i$ and $\calF_i \rtb \calK_j$ is a scalar multiple of $\calF_i$, and thus the desired result for $\calR_\bullet^-$ follows. 
\end{proof}

\begin{lemma} 
	\label{lem:factorization}
	We have an isomorphism of vector spaces induced by multiplication:
	\begin{equation}
		\calR_\bullet^+ \otimes \widetilde{\calL}_\bullet \otimes \calR_\bullet^- \cong \bbtU_\bullet.
		\label{eq:parabolicfactor}
	\end{equation}
	Moreover, in $\bbtU_\bullet$ we have
	\begin{equation}
		ap=pa, \quad \forall a\in\calR_\bullet^-,\ p\in\calR_\bullet^+.
		\label{eq:radicalcommute}
	\end{equation}
\end{lemma}

\begin{proof}
    Recall the triangular decomposition $\widetilde{\calL}_\bullet \cong \calL_\bullet^+ \otimes \widetilde{\calL}_\bullet^0 \otimes \calL_\bullet^-$ from the restriction of \eqref{eq:D_bullet triangular}. By \eqref{eq:P=LR} we have isomorphisms of vector spaces $\caltP_\bullet^- \cong \widetilde{\calL}_\bullet \otimes \calR_\bullet^- \cong \calL_\bullet^+ \otimes \widetilde{\calL}_\bullet^0 \otimes \calL_\bullet^- \otimes \calR_\bullet^-$. By restriction we obtain the isomorphisms $\bbU_\bullet^- \cong  \calL_\bullet^- \otimes \calR_\bullet^-$. We also have $\bbU_\bullet^+ \cong \calR_\bullet^+ \otimes \calL_\bullet^+$ in a similar way.
    Then
    \[ \bbtU_\bullet \cong \bbU_\bullet^+ \otimes \bbtU_\bullet^0 \otimes \bbU_\bullet^- 
    \cong 
    \calR_\bullet^+ \otimes \calL_\bullet^+ \otimes \widetilde{\calL}^0_\bullet \otimes \calL_\bullet^- \otimes \calR_\bullet^- \cong \calR_\bullet^+\otimes\widetilde{\calL}_\bullet \otimes\calR_\bullet^-. \]

For any $i \in \wI$ and $j \in \bI$, we see that
\begin{align*}
     &\calF_i \rtb \calE_j=-\calK_j^{-1}[\calE_j,\calF_i]=0, \quad \calF_i \rtb \calK_j=v^{(\alpha_i,\alpha_j)} \calF_i, \quad  \calF_i \rtb \calK'_j=v^{-(\alpha_i,\alpha_j)} \calF_i, \\
     &\calF_j \ltb \calE_i=-[\calE_i,\calF_j](\calK'_j)^{-1}=0, \quad  \calK_j \ltb \calE_i =v^{(\alpha_i,\alpha_j)} \calE_i, \quad \calK'_j \ltb \calE_i =v^{-(\alpha_i,\alpha_j)} \calE_i.
\end{align*}
To prove the second statement \eqref{eq:radicalcommute}, by Lemma \ref{lem:radgenerators} it suffices to show that 
    $\calF_i \rtb h^-$ commutes with $h^+ \ltb \calE_j$ for any $i,j \in \I_\circ, h^+ \in \calL_\bullet^+$ and $h^- \in \calL_\bullet^-$. 
    
    To that end, by a direct computation we have 
    \begin{align*}
        \Delta_\bullet^{(2)}(\calF_i \rtb h^-)=&\ 1 \otimes 1 \otimes (\calF_i \rtb h^-) + \sum 1 \otimes (\calF_i \rtb h^-_{(2)} ) \otimes S_\bullet(h^-_{(1)}) \calK'_i h^-_{(3)} \\
        & +\sum (\calF_i \rtb h^-_{(3)} ) \otimes S_\bullet(h^-_{(2)}) \calK'_i h^-_{(4)} \otimes  S(h^-_{(1)}) \calK'_i h^-_{(5)},\\
        \Delta_\bullet^{(2)}(h^+ \ltb \calE_j)=&\  (h^+ \ltb \calE_j) \otimes 1 \otimes 1+ \sum h^+_{(1)} \calK_j S_\bullet(h^+_{(3)}) \otimes (h^+_{(2)} \ltb \calE_j) \otimes 1 \\
        & +\sum h^+_{(1)} \calK_j S(h^+_{(5)}) \otimes h^+_{(2)} \calK_j S_\bullet(h^+_{(4)}) \otimes (h^+_{(3)} \ltb \calE_j),
    \end{align*}
    where $\Delta_\bullet^{(2)}=(\Delta_\bullet \otimes \id_{\bbtU_\bullet}) \Delta_\bullet = (\id_{\bbtU_\bullet} \otimes \Delta_\bullet) \Delta_\bullet$. Recall that $\bbtU_\bullet=\mathscr D_{\kappa_{\varphi_\bullet}}$. For any $h \in \widetilde{\calL}_\bullet$ and $x \in \mathscr D$, by Lemma \ref{lem:prepair} we have 
    \[ 
    \kappa^{\pm 1}_{\varphi_\bullet}(h \ltb \calE_j,x)=\kappa^{\pm 1}_{\varphi_\bullet}(x,h \ltb \calE_j)=\kappa^{\pm 1}_{\varphi_\bullet}(x,\calF_i \rtb h)=\kappa^{\pm 1}_{\varphi_\bullet}(\calF_i \rtb h,x)=0.  
    \]
Then
    \begin{align*}
        & (h^+ \ltb \calE_j) \cdot_\bullet (\calF_i \rtb h^-) \\
        =& \sum \kappa_{\varphi_\bullet}(h^+_{(1)}\calK_jS_\bullet(h^+_{(3)}), 1) (h^+_{(2)} \ltb \calE_j) \cdot_{\mathscr D} (\calF_i \rtb h^-_{(2)}) \kappa_{\varphi_\bullet}^{-1} (1,S(h^-_{(1)})\calK'_ih^-_{(3)}) \\
        =& (h^+ \ltb \calE_j) \cdot_{\mathscr D} (\calF_i \rtb h^-), \\
        & (\calF_i \rtb h^-) \cdot_\bullet (h^+ \ltb \calE_j)  \\
        =& \sum \kappa_{\varphi_\bullet}(1,h^+_{(1)}\calK_jS_\bullet(h^+_{(3)})) (\calF_i \rtb h^-_{(2)}) \cdot_{\mathscr D} (h^+_{(2)} \ltb \calE_j) \kappa_{\varphi_\bullet}^{-1} (S(h^-_{(1)})\calK'_ih^-_{(3)},1) \\
        =& (\calF_i \rtb h^-) \cdot_{\mathscr D} (h^+ \ltb \calE_j),
    \end{align*}
    where $\cdot_{\mathscr D}$ is the tensor product multiplication of $\mathscr D=\tB \otimes \tB^{\mathrm{cop}}$. Since $ \calF_i \rtb h^-$ lies in $\bbU_\bullet^- \subseteq 1 \otimes \tB^{\mathrm{cop}}$ and $h^+ \ltb \calE_j$ lies in $\bbU_\bullet^+ \subseteq \tB \otimes 1$, the proof is completed.
\end{proof}

\subsection{The algebra $\Br$ and a homomorphism $\eta$}
\label{subsec:rawsource}

Define a bilinear pairing
\begin{align}
\begin{split}
\omega_\bullet^\tau: Q_\circ \times Q & \longrightarrow \Z, 
\\
\omega_\bullet^\tau(\lambda,\nu)
	&=(\lambda,\nu)-(\tau\lambda,p_\bullet\nu).
    \end{split}
	\label{eq:rawweight}
\end{align}
Recall the subalgebra $P_\bullet^-$ given by \eqref{eq:parabolics}. We define an algebra $\Br$ on the  underlying space  $P_\bullet^{-}\otimes\Q(v^{\frac{1}{2}})[t_i^{\pm 1} \mid i \in \I_\circ]$ with multiplication given by
\begin{equation}
	(x \otimes t_\lambda) (y \otimes t_\mu)= v^{\omega_\bullet^\tau(\lambda,\nu)} xy \otimes t_{\lambda+\mu}, \quad \forall x,y \in P_\bullet^-, \lambda,\mu \in Q_\circ \text{ with } y \in \tU_{-\nu}.
	\label{eq:rawsource}
\end{equation}
The associativity of $\Br$ follows from the bilinearity of $\omega_\bullet^\tau$. We will abbreviate $x \otimes t_\lambda$ as $xt_\lambda$. Recall $\fh_\mu$ from \eqref{eq:calKh}.

\begin{lemma}
	\label{lem:negativeinclusion}
	There is an injective algebra homomorphism
	\[
	\check{\iota}:\Br\longrightarrow \bbtU_\bullet,\quad
	ut_\mu\longmapsto\jmath_{P_\bullet^-}(u)\fh_\mu, \quad \forall u \in P_\bullet^-, \mu \in Q_\circ.
	\]
	Its image is denoted by
	$\calcP_\bullet^-
	=\langle \check{\calL}_\bullet,\calF_i\mid i\in\wI\rangle$. 
\end{lemma}

\begin{proof}
	For any $u \in P_\bullet^- \cap \tU_{-\nu}$ and $\mu \in Q_\circ$, by \eqref{eq:rawrelations} we have 
    \begin{align*}
        \fh_\mu \jmath_{P_\bullet^-}(u)=&\  \calK_{\tau \mu} \calK'_{\mu} \jmath_{P_\bullet^-}(u) \\
        =&\ v^{(\mu-\tau \mu, p_\bullet(\nu))-c_\bullet(\tau \mu,p_\circ(\nu))+(\mu, p_\circ(\nu))} \jmath_{P_\bullet^-}(u) \fh_\mu\\
        =&\ v^{\omega_\bullet^\tau(\mu,\nu)} \jmath_{P_\bullet^-}(u) \fh_\mu.
    \end{align*}
The lemma is proved.
\end{proof}

Recalling $c_\bullet$ from \eqref{eq:cform}, we define a new bilinear pairing 
\begin{align*}
b_\bullet:Q\times Q \longrightarrow \Z,
\qquad
b_\bullet(\lambda,\mu)=c_\bullet(\lambda,w_\bullet \tau \mu).
\end{align*}
Since $p_\circ w_\bullet \tau= \tau p_\circ$ and $c_\bullet$ is symmetric, $b_\bullet$ is also symmetric. We define
\begin{equation}
g_\bullet: Q \longrightarrow v^{\frac12 \Z},
\qquad
	g_\bullet(\nu)=v^{\frac12\left(\sum_i n_i b_\bullet(\alpha_i,\alpha_i)
		-b_\bullet(\nu,\nu)\right)}	\prod_{b\in\bI}v_b^{n_b} \quad (\nu=\sum_i n_i\alpha_i).
	\label{eq:gexplicit}
\end{equation}
It satisfies that 
\begin{equation}
	g_\bullet(\nu+\mu)=g_\bullet(\nu)g_\bullet(\mu)
	v^{-b_\bullet(\nu,\mu)},\qquad
	g_\bullet(\alpha_i)=
	\begin{cases}1,&i\in\wI,\\v_i,&i\in\bI.\end{cases}
	\label{eq:gidentity}
\end{equation}

Recall the algebra isomorphisms $\jmath_{\U^-}: \U^- \rightarrow \bbU_\bullet^-$ and $\jmath_{P_\bullet^+}: P_\bullet^+ \rightarrow \calP_\bullet^+$. Noting that the image of $\tT_{\wb}\tau\omega(\U^-)$ lies in $P_\bullet^+$, we define the algebra homomorphism
\begin{equation}
	\Theta_\bullet
	=\jmath_{P_\bullet^+} \circ \tT_{\wb} \circ \tau \circ \omega
	\circ \jmath_{\tU^-}^{-1} :\bbU_\bullet^- \longrightarrow \calP_\bullet^+.
	\label{eq:Theta}
\end{equation}
Recalling $X_i$ from \eqref{Xihi}, we denote 
\begin{align}
\calX_i=\Theta_\bullet(\calF_i),\quad \forall i\in\I.
\end{align}
Then by \eqref{eq:extremal} we have $\calX_b=v_b^{-1}\calF_b(\calK'_b)^{-1}$ if $b \in \I_\bullet$ and $\calX_i=\jmath_{P_\bullet^+}(X_i)$ if $i \in \wI$.

The multiplication provides us an isomorphism of vector spaces
\begin{equation} \label{LU:P}
\check{\calL}_\bullet^{\ge 0} \otimes \bbU_\bullet^-
\cong \calcP_\bullet^-,
\end{equation}
where $\check{\calL}_\bullet^{\ge 0}=\calL_\bullet^+ \check{\calL}^0_\bullet$. We now define a linear map based on the factorization \eqref{LU:P} by
\begin{align}
\begin{split}
	\eta:\calcP_\bullet^- & \longrightarrow \caltP_\bullet^+,
    \\
	\eta(hx)& =g_\bullet(\nu) h \Theta_\bullet(x)\calK'_\nu,
	\qquad \forall h \in \check{\calL}_\bullet^{\ge 0}, x\in (\bbU_\bullet^-)_{-\nu}.
\end{split}
	\label{eq:etadef}
\end{align}
Every product on the right is in $\bbtU_\bullet$.

\begin{proposition} 
	\label{prop:eta}
	The map $\eta:\calcP_\bullet^- \longrightarrow \caltP_\bullet^+$ in \eqref{eq:etadef} is an algebra homomorphism. Moreover, it satisfies
	\begin{equation}		\eta|_{\check{\calL}_\bullet}=\id_{\check{\calL}_\bullet},\qquad
	\eta(\calF_i)=\calX_i\calK'_i, \quad \forall  i\in\wI.
		\label{eq:etagen}
	\end{equation}
    In particular, for any $a \in \calR_\bullet^-$ and $h \in \check{\calL}_\bullet$, we have
	\begin{equation}
		\eta(a\rtb h)
		=\sum S_\bullet(h_{(1)})\eta(a)h_{(2)}=\eta(a) \rtb h.
		\label{eq:etaequiv}
	\end{equation}
\end{proposition}

\begin{proof}
	For $x\in(\bbU_\bullet^-)_{-\nu}$ and $y\in(\bbU_\bullet^-)_{-\mu}$, the degree of $\Theta_\bullet(y)$ is $\wb \tau \mu$. By \eqref{eq:rawrelations} we have
	\[ \calK'_\nu\Theta_\bullet(y) = v^{-b_\bullet(\nu,\mu)} \Theta_\bullet(y)\calK'_\nu. \]
	So using \eqref{eq:gidentity} we have 
	\begin{align*}
		\eta(x)\eta(y)
		=g_\bullet(\nu)g_\bullet(\mu)v^{-b_\bullet(\nu,\mu)}
		\Theta_\bullet(x)\Theta_\bullet(y)\calK'_{\nu+\mu}
		=g_\bullet(\nu+\mu)\Theta_\bullet(xy)\calK'_{\nu+\mu}
		=\eta(xy).
	\end{align*}
	
    Fix $i \in \wI$ and $b \in \bI$. We have that $\eta(\calF_b)=\calF_b$ and $\eta(\calF_i)=\calX_i\calK_i'$, hence $\eta|_{\check{\calL}_\bullet}=\id_{\check{\calL}_\bullet}$. Thanks to Lemma \ref{lem:D_bulletrelations}, it suffices to show that
    \begin{align*}
        \eta(\calK_b \calF_i \calK_b^{-1})=\eta(\calK_b )\eta( \calF_i )\eta( \calK_b^{-1}),& \quad \eta(\calK_b' \calF_i (\calK_b')^{-1})=\eta(\calK_b' )\eta( \calF_i )\eta( (\calK_b')^{-1}),\\
        \eta(\fh_j \calF_i \fh_j^{-1})=\eta(\fh_j)\eta(\calF_i)\eta(\fh_j^{-1}),& \quad [\eta(\calE_b), \eta(\calF_i)]=0.
    \end{align*}
    We only prove the last equation, as the other identities follow by straightforward computations. Recall that $\jmath_{P_\bullet^+}^{-1}(\calX_i)=X_i$. Then applying \eqref{eq:extremal} we have
    \begin{align*}
        [\eta(\calE_b), \eta(\calF_i)]
        =& [\calE_b, \calX_i\calK_i'] \\
        =& (\calE_b\calX_i-v^{-c_\bullet(\alpha_i,\alpha_b)} \calX_i \calE_b) \calK_i' \\
        =& \jmath_{P_\bullet^+}(E_b \tT_{\wb}(E_{\tau i})-v^{-(  \alpha_i, \alpha_b)} \tT_{\wb}(E_{\tau i}) E_b) \calK_i'  
        = 0.
    \end{align*}
    Hence $\eta$ is a homomorphism. The last statement follows by a direct computation.
\end{proof}

\begin{remark}
\label{rem:etaredef}
    $\eta$ admits an alternative definition with no use of the decomposition \eqref{LU:P}. Recall that $\calcP_\bullet^- \subseteq \caltP_\bullet^- \cong \widetilde{\calL}_\bullet \# \calR_\bullet^-$. Recall the map $\Pi_{\calR_\bullet^-}$ from \eqref{eq:negaradPi} sends $\caltP_\bullet^-$ to $\calR_\bullet^-$. Note that $\Delta_\bullet(\calcP_\bullet^-) \subseteq \calcP_\bullet^- \otimes \caltP_\bullet^-$, and hence $\pi_\bullet^-(x_{(1)}) \in \check{\calL}_\bullet$ for $x \in \calcP_\bullet^-$. Therefore,
    \begin{align}
        \label{eq:etaredef}
        \eta(x)=\sum \eta(\pi_\bullet^-(x_{(1)}) \Pi_{\calR_\bullet^-}(x_{(2)}) )=\sum_{\nu \in Q^+} g_\bullet(\nu) \pi_\bullet^-(x_{(1)}) \Theta_\bullet(p_\nu(\Pi_{\calR_\bullet^-}(x_{(2)}))) \calK_\nu', 
    \end{align}
    where $p_\nu: \bbU_\bullet^- \rightarrow (\bbU_\bullet^-)_{-\nu}$ is the projection.
\end{remark}

\begin{lemma} 
	\label{lem:mixed}
	For any $x,y\in\calR_\bullet^-$, we have
	\begin{equation}
		x\eta(y)=\sum\eta(y_{[0]})(x\rtb y_{[1]}).
		\label{eq:mixed}
	\end{equation}
\end{lemma}
\begin{proof}
	Let $T(x,y)=x\eta(y)-\sum\eta(y_{[0]})(x \rtb y_{[1]})$ for any $x,y\in\calR_\bullet^-$. It is equivalent to proving that $T(x,y)=0$. 
    
	First consider $y=\calF_i$. Note that 
	$\rho_{\calR_\bullet^-}(\calF_i)=\calF_i\otimes\calK'_i$ and the desired identity \eqref{eq:mixed} becomes $x \calX_i\calK'_i=\calX_i\calK'_i(x\triangleleft\calK'_i)$. This identity follows from \eqref{eq:radicalcommute} since $\calX_i \in \calR_\bullet^+$.
    
	 Since $\eta$ and $c_{\calR_\bullet^-,\calR_\bullet^-}$ are right $\check{\calL}_\bullet$-linear, so is $T:\calR_\bullet^- \otimes \calR_\bullet^- \rightarrow \bbtU_\bullet$. Hence for any $h \in \check{\calL}_\bullet$,
	\begin{align*}
		\sum T(x \rtb S_\bullet(h_{(1)}),y) \rtb h_{(2)}
		=\sum T(x \rtb S_\bullet(h_{(1)})h_{(2)},y \rtb h_{(3)})
        =T(x,y \rtb h). 
	\end{align*}
    Therefore $T(x, \calF_i \rtb h)=0$ for any $i \in \wI, x \in \calR_\bullet^-$ and $h \in \check{\calL}_\bullet$. 
    
    By Lemma \ref{lem:radgenerators}, the algebra $\calR_\bullet^-$ is generated by $\bigcup_{i \in \wI} \calF_i \rtb \widetilde{\calL}_\bullet=\bigcup_{i \in \wI} \calF_i \rtb \check{\calL}_\bullet$. Thus it remains to verify that if $T(x,y)=T(x,z)=0$, then $T(x,yz)=0$. Indeed, since $\calR_\bullet^-$ is a right $\widetilde{\calL}_\bullet$-comodule algebra, we have
	\begin{align*}
		x\eta(yz)
        = x \eta(y) \eta(z) 
		=&\ \sum\eta(y_{[0]})(x \rtb y_{[1]})\eta(z)\\
		=&\ \sum\eta(y_{[0]})\eta(z_{[0]}) ( x \rtb y_{[1]}z_{[1]})\\
        =&\ \sum \eta((yz)_{[0]}) (x \rtb (yz)_{[1]}). \qedhere
	\end{align*}
\end{proof}

\subsection{A coideal and its coaction}
\label{subsec:jdelta}

There is a surjective Hopf algebra homorphism 
\[
\tilde{r}: \bbtU_\bullet \longrightarrow \caltP_\bullet^-, 
\]
which fixes elements of $\caltP_\bullet^-$ and annihilates $\calE_i$ for any $i \in \wI$. Under the decomposition \eqref{eq:parabolicfactor}, we have $\tilde{r}(pha)=\varepsilon_\bullet(p)ha$ for any $p \in \calR_\bullet^+, h \in \widetilde{\calL}_\bullet$ and $a \in \calR_\bullet^-$. Recall that the multiplication gives the decomposition $\calcP_\bullet^- \cong \check{\calL}_\bullet^{\ge 0} \otimes \bbU_\bullet^- \cong \check{\calL}_\bullet^{\ge 0} \otimes \widetilde{\calL}_\bullet^- \otimes \calR_\bullet^- \cong \check{\calL}_\bullet \otimes \calR_\bullet^-$.
Recall the algebra isomorphism $\check{\iota}: \Br \rightarrow \calcP_\bullet^-$ from Lemma \ref{lem:negativeinclusion}.

\begin{proposition}%
	\label{prop:j}
	There exists an algebra embedding
	\begin{equation}
		\check{\jmath}:\Br\longrightarrow \bbtU_\bullet,\quad
		\check{\jmath}(\check{\iota}^{-1}(ha))
		=h\sum\eta(a^{(1)})a^{(2)},
		\quad \forall h\in \check{\calL}_\bullet, a\in\calR_\bullet^-.
		\label{eq:j}
	\end{equation}
	The image of $\check{\jmath}$ is a right coideal of $\bbtU_\bullet$.
\end{proposition}

\begin{proof}
	Since $\check{\iota}(\Br)=\calcP_\bullet^-$, $\check{\jmath}$ is well defined. For any $h,k \in \check{\calL}_\bullet$ and $a,b \in \calR_\bullet^-$, by \eqref{eq:braidedcomult} and \eqref{eq:mixed} we have that
	\begin{align*}
         \check{\jmath}(\check{\iota}^{-1}(hakb)) 
        =& \sum \check{\jmath}(\check{\iota}^{-1}(hk_{(1)}(a \rtb k_{(2)})b)) \\
        =& \sum hk_{(1)} \eta(((a \rtb k_{(2)})b)^{(1)}) ((a \rtb k_{(2)})b)^{(2)}\\
		=& \sum hk_{(1)} \eta((a \rtb k_{(2)})^{(1)}) \eta((b^{(1)})_{[0]}) ((a \rtb k_{(2)})^{(2)} \rtb (b^{(1)})_{[1]}) b^{(2)} \\
		=& \sum hk_{(1)} \eta((a \rtb k_{(2)})^{(1)}) (a \rtb k_{(2)})^{(2)} \eta(b^{(1)}) b^{(2)} \\
		=& \sum hk_{(1)} \eta(a^{(1)} \rtb k_{(2)}) (a^{(2)} \rtb k_{(3)}) \eta(b^{(1)}) b^{(2)} \\
        =& \sum hk_{(1)} (\eta(a^{(1)} )\rtb k_{(2)}) (a^{(2)} \rtb k_{(3)}) \eta(b^{(1)}) b^{(2)} \\
        =& \sum hk_{(1)} S_\bullet(k_{(2)}) \eta(a^{(1)} ) k_{(3)} S_\bullet(k_{(4)}) a^{(2)} k_{(5)} \eta(b^{(1)}) b^{(2)} \\
        =& \sum h\eta(a^{(1)} ) a^{(2)} k \eta(b^{(1)}) b^{(2)} \\
        =& \check{\jmath}(\check{\iota}^{-1}(ha))\check{\jmath}(\check{\iota}^{-1}(kb)).
	\end{align*}
	Therefore, $\check{\jmath}$ is a  homomorphism. The action of $\check{\jmath}$ on generators of $\Br$ is given by
    \begin{equation}
        \check{\jmath}(F_i) = \mathcal{F}_i + \mathcal{X}_i \mathcal{K}'_i, 
        \quad
        \check{\jmath}(t_\lambda) = \mathfrak{h}_\lambda,
        \quad
        \check{\jmath}(l) = \jmath_{\widetilde{L}_\bullet}(l),
        \quad (i \in \wI, \lambda \in Q_\circ, l \in L_\bullet).
    \end{equation}
Then $\tilde{r} \check{\jmath}=\check{\iota}$ since they coincide on generators of $\Br$, and $\check{\jmath}$ is injective. 

It remains to prove the coideal property. Write (cf.~\cite[Proposition 5.2]{Ko14})
\begin{align} \label{eq:coproduct}
\Delta(\widetilde{T}_{w_\bullet}(E_{\tau i})) =\widetilde{T}_{w_\bullet}(E_{\tau i})\otimes1+
\sum_r\ell_{ir}K_{\tau i}\otimes p_{ir},
\qquad \ell_{ir}\in L_\bullet.
\end{align}
Setting $\mathfrak p_{ir}=\jmath(p_{ir})$, the coproduct formula leads to 
\begin{align*}
\Delta_\bullet(\check{\jmath}(F_i))
=
\check{\jmath}(F_i)\otimes\calK'_i
+1\otimes\calF_i
+\sum_r\check{\jmath}(\ell_{ir}t_i)
 \otimes\mathfrak p_{ir}\calK'_i.
\end{align*}
Thus the coproduct lies in $\check{\jmath}(\Br)\otimes\bbtU_\bullet$. The same inclusion holds for $\check{\jmath}(l)$ and $\check{\jmath}(t_\lambda)$, since $\calL_\bullet=\jmath(L_\bullet)$ is a Hopf subalgebra and $\check{\jmath}(t_\lambda)=\fh_\lambda$ is group-like. Since these elements generate $\check{\jmath}(\Br)$, this proves its coideal property.
\end{proof}

\begin{proposition}
    The map
	\begin{equation}
		\delt=(\check{\jmath}^{-1} \mid_{\check{\jmath}(\Br)} \otimes \id) \Delta_\bullet \check{\jmath}:\Br \longrightarrow \Br\otimes \bbtU_\bullet,
		\label{eq:deltaexplicit}
	\end{equation}
	provides a right $\bbtU_\bullet$-comodule algebra structure on $\Br$. On generators of $\Br$ we have, for $l \in L_\bullet, \lambda \in Q_\circ, i \in \wI,$
    \begin{align}
    \begin{split}
            \delt(l) &=\sum l_{(1)}\otimes\jmath_{\widetilde{L}_\bullet}(l_{(2)}), \\
            \delt(t_\lambda) &=t_\lambda \otimes \fh_\lambda, \\
		\delt(F_i) &=F_i\otimes\calK'_i+1\otimes\calF_i
		    +\sum_r\ell_{ir}t_i \otimes \mathfrak{p}_{ir} \calK'_i.
            \end{split}
      \label{eq:deltagen}
    \end{align}
\end{proposition}

\begin{proof}
	This follows from Proposition \ref{prop:j} and its proof, and the formulas can be checked directly by definition and \eqref{eq:coproduct}.
\end{proof}

\subsection{The deformed algebra $\Bi$}
\label{subsec:star}
 
For $x \in \Br$, we denote $\delt(x)=\sum x_{\langle0\rangle} \otimes x_{\langle1\rangle}$ with  $x_{\langle0\rangle}\in\Br$ and $x_{\langle1\rangle}\in\bbtU_\bullet$. Recalling the Hopf 2-cocycle $\kap$ from \eqref{eq:doubles}, we define a new product $\star$ on $\Br$ by 
\begin{equation}
	x\star y
	=\sum 
	\kap^{-1}(x_{\langle1\rangle},y_{\langle1\rangle}) x_{\langle0\rangle}y_{\langle0\rangle},
	\quad \forall x,y \in \Br,
	\label{eq:star}
\end{equation}
where $x_{\langle0\rangle}y_{\langle0\rangle}$ is the ordinary product in
$\Br$. We denote $\Bi=(\Br,\star)$.

\begin{theorem}
	\label{thm:associative}
	$\Bi=(\Br,\star)$ with multiplication \eqref{eq:star} is a unital associative algebra. Moreover, the map
	\begin{equation}
		\delta=(\id\otimes\jmath^{-1})\delt:
		\Bi\longrightarrow\Bi\otimes \tU
		\label{eq:deformedcoaction}
	\end{equation}
	defines a right comodule-algebra coaction.
\end{theorem}

\begin{proof}
	Recall that the multiplication of $\bbtU_\bullet$ is denoted by $\cdot_\bullet$ or $m_\bullet$. Convolution inversion of \eqref{eq:cocycle} gives us 
	\begin{equation}
		\sum\kap^{-1}(u_{(1)} \cdot_\bullet v_{(1)},w)\kap^{-1}(u_{(2)},v_{(2)})
		=\sum\kap^{-1}(u,v_{(1)} \cdot_\bullet w_{(1)})\kap^{-1}(v_{(2)},w_{(2)}).
		\label{eq:inversecocycle}
	\end{equation}
	Since $(\Br,\check{\delta})$ is a right $\bbtU_\bullet$-comodule algebra, for any $x,y,z \in \Br$ we have
    \begin{align*}
         (x \star y) \star z
        =& \sum \kappa_\bullet^{-1}(x_{\EuFo{1}},y_{\EuFo{1}}) (x_{\EuFo{0}} y_{\EuFo{0}}) \star z  \\
        =& \sum \kappa_\bullet^{-1}(x_{\EuFo{2}},y_{\EuFo{2}}) \kappa_\bullet^{-1}(x_{\EuFo{1}} \cdot_\bullet y_{\EuFo{1}},z_{\EuFo{1}}) x_{\EuFo{0}} y_{\EuFo{0}} z_{\EuFo{0}} \\
        =& \sum \kappa_\bullet^{-1}(x_{\EuFo{1}},y_{\EuFo{1}} \cdot_\bullet z_{\EuFo{1}}) \kappa_\bullet^{-1}(y_{\EuFo{2}}, z_{\EuFo{2}}) x_{\EuFo{0}} y_{\EuFo{0}} z_{\EuFo{0}} \\
        =&\ x \star (y \star z).
    \end{align*}
    Normalization of $\kappa^{-1}_\bullet$ gives $1\star x=x=x\star1$. Therefore $\Bi$ is a unital associative algebra.
	
	Now we show that $\delta$ is a right-comodule algebra coaction. Since $\jmath: \tU \rightarrow \bbtU_\bullet$ is a coalgebra isomorphism, $\delta$ defines a right $\tU$-comodule structure on $\Bi$. Recall that $\tU=(\bbtU_\bullet)_{\kappa_\bullet}$, i.e., the  multiplication of $\tU$ is $m=\kap*m_\bullet*\kap^{-1}$. Hence in $\Bi \otimes \tU$ we have 
    \begin{align*}
         \delta(x ) \delta(y) 
        =& \sum x_{\EuFo{0}} \star y_{\EuFo{0}} \otimes m(x_{\EuFo{1}} \otimes y_{\EuFo{1}}) \\
        =& \sum \kappa_\bullet^{-1}(x_{\EuFo{1}}, y_{\EuFo{1}}) \kappa_\bullet(x_{\EuFo{2}}, y_{\EuFo{2}}) \kappa_\bullet^{-1}(x_{\EuFo{4}}, y_{\EuFo{4}})  x_{\EuFo{0}} y_{\EuFo{0}} \otimes x_{\EuFo{3}} \cdot_\bullet y_{\EuFo{3}} \\
        =& \sum \kappa_\bullet^{-1}(x_{\EuFo{2}}, y_{\EuFo{2}})  x_{\EuFo{0}} y_{\EuFo{0}} \otimes x_{\EuFo{1}} \cdot_\bullet y_{\EuFo{1}} \\
        =&\ \delta(x \star y),
    \end{align*}
	where we have omitted $\jmath$ and $\jmath^{-1}$ and used the cancellation $\kap^{-1}*\kap=\eps_\bullet \otimes \eps_\bullet$. Clearly $\delta(1)=1 \otimes 1$, and we are done.
\end{proof}
%
\section{Construction of a character}
\label{sec:character}
In this section, we construct a character $\Gamma_\bullet$ on $\Bi $, which will play a crucial role in Section \ref{sec:embedding}.

\subsection{A filtration on $\Bi$ and its associated graded}
\label{subsec:gr(Bi)}

Recall from \S \ref{subsec:rawsource} the algebra $\Br=P_\bullet^- \otimes \Q(v^{\frac{1}{2}})[t_i^{\pm 1} \mid i \in \I_\circ]$ via a twist $\omega_\bullet^\tau$ given in \eqref{eq:rawweight}. Denote $|\lambda|=\sum_{i \in \I} n_i$ for $\lambda=\sum_{i \in \I} n_i \alpha_i \in Q^+$. For any $xt_\lambda \in \Br$ with $\wt(x)=-\nu$, $p_\circ(\nu)$ lies in $Q^+_\circ$. Then $(\Br,\deg_\circ)$ becomes an $\N$-graded algebra by setting  
\[
\Br=\oplus_{n \in \N} \check{\mathbb P}^-_{\bullet,n},
\qquad \deg_\circ(xt_\lambda)=|p_\circ \nu|. 
\]
The degree-zero component $T_\bullet:= L_\bullet \otimes \Q(v^{\frac{1}{2}})[t_i^{\pm 1} \mid i \in \I_\circ]$ is a subalgebra of $\Br$.

Let us define a new associative algebra structure $\od$ on $\Br$. 
There is a $Q_\circ \oplus Q_\circ$-grading $\wt_\circ''$ on $\Br$ defined by
\begin{align} \label{wt2}
\wt_\circ''(xt_\lambda)=(\lambda,p_\circ \nu), \quad \forall \lambda \in Q_\circ, \; x \in P_\bullet^- \cap \tU_{-\nu}. 
\end{align}
For any $(\lambda,\nu), (\mu,\gamma) \in Q_\circ\oplus Q_\circ$, let
\[ \phi((\lambda,\nu),(\mu,\gamma)) = v^{(\lambda+\nu,\tau\mu)}.\]
$\phi$ is bimultiplicative, that is, 
\[ \phi(\beta_1+\beta_2,\beta_3)=\phi(\beta_1,\beta_3)\phi(\beta_2,\beta_3),\quad \phi(\beta_1,\beta_2+\beta_3)=\phi(\beta_1,\beta_2) \phi(\beta_1,\beta_3) \]
holds for arbitrary $\beta_1,\beta_2,\beta_3 \in Q_\circ \oplus Q_\circ.$ 
We define a new multiplication $\od$ on $\Br$: for $\lambda,\mu \in Q_\circ$ and homogeneous elements $x,y\in P_\bullet^{-}$ with weights $-\nu,-\gamma$, respectively, let
\begin{align}
 (xt_\lambda)\od(yt_\mu)
 =&\ \phi\big(\wt_\circ''(xt_\lambda),\wt_\circ''(yt_\mu) \big) xt_\lambda\,yt_\mu \notag\\
=&\ v^{(\lambda+p_\circ \nu, \tau \mu)+\omega_\bullet^\tau(\lambda,\gamma)}  xyt_{\lambda+\mu}.
 \label{eq:topproduct}
\end{align}
The juxtaposition in both lines is the usual product in $\Br$.
The product $\od$ is associative thanks to the bimultiplicative property of $\phi$. Recall the algebra $\Bi=(\Br,\star)$ from \eqref{eq:star}. 

\begin{proposition}
\label{prop:filtered}
    $\Bi$ is an $\N$-filtered algebra with filtration 
    \begin{align} \label{eq:filterF}
F_n \Bi=\bigoplus_{m \le n} \check{\mathbb P}^-_{\bullet,m}, \quad \forall n \in \N. 
\end{align}
Moreover, the associated graded algebra $\gr \Bi$ is isomorphic to $(\Br,\od)$.
\end{proposition}

We first do some preparation for the proof of Proposition \ref{prop:filtered}. Let $\caltT_\circ$ be the Hopf subalgebra of $\bbtU_\bullet$ generated by $\calK_i, \calK_i'$ for all $i \in \wI$. Then there is a Hopf projection 
\begin{align*}
\pi_\circ &:\bbtU_\bullet \longrightarrow \caltT_\circ
\\
&\calE_i \mapsto 0, \quad \calF_i \mapsto 0, \quad \calK_\lambda \mapsto \calK_{p_\circ \lambda}, \quad \calK'_\lambda \mapsto \calK'_{p_\circ \lambda}
\quad (i \in \I,\;\lambda \in Q).
\end{align*}
We define a bicharacter $\beta$ on $\caltT_\circ$ by letting 
\[
\beta(\calK_\lambda \calK_\mu', \calK_{\lambda'}\calK'_{\mu'})=v^{(\mu,\lambda')}.
\]
Recall $\kap=\kappa_{\varphi_B}*\kappa_{\varphi_\bullet}^{-1}$ from \eqref{eq:doubles}.

\begin{lemma}
    \label{lem:caltLinvkappa}
    $\kappa^{-1}_{\bullet}(x,y)=\beta(\pi_\circ(x), \pi_\circ(y))$ holds for any $x,y \in \widetilde{\calL}_\bullet$.
\end{lemma}

\begin{proof}
    Recalling the subalgebras $\ff_\bullet$ and $\tB_\bullet^\flat$ of $\tB$ defined in the proof of Lemma \ref{lem:prepair}, we have $\widetilde{\calL}_\bullet=\tB_\bullet^\flat \otimes \tB_\bullet^\flat$. Taking any $a,d \in \tB$ and $b=x t_\lambda, c=y t_\mu \in \tB^\flat$ with $x,y \in \ff_\bullet, \lambda,\mu \in Q$, using $\varphi_\bullet$ from \eqref{eq:prepair} we have  
    \begin{align*}
         \kappa_\bullet^{-1}&(a \otimes b,c \otimes d) \\
        =&\ \varepsilon_B(a) \varepsilon_B(d) \sum \varphi_\bullet(c_{(1)},S_B^{-1}(b_{(2)})) \varphi_B(c_{(2)},b_{(1)}) \\
        =&\ \varepsilon_B(a) \varepsilon_B(d) \sum \varphi_\bullet(y_{(1)}t_\mu,t_{-\lambda}S_B^{-1}(x_{(2)})) \varphi_B(y_{(2)} t_{\mu},x_{(1)} t_\lambda) \\
        =&\ \varepsilon_B(a) \varepsilon_B(d) \sum v^{-(p_\circ \mu,-p_\circ \lambda)} \varphi_B(y_{(1)}t_\mu,t_{-\lambda}S_B^{-1}(x_{(2)})) \varphi_B(y_{(2)} t_{\mu},x_{(1)} t_\lambda) \\
        =&\ v^{(p_\circ \mu,p_\circ \lambda)} \varepsilon_B(a) \varepsilon_B(d)\sum \varphi_B(c,S_B^{-1}(b_{(2)})b_{(1)}) \\
        =&\ v^{(p_\circ \mu,p_\circ \lambda)} \varepsilon_B(a) \varepsilon_B(b) \varepsilon_B(c)\varepsilon_B(d).
    \end{align*}
 By definition, we have $\beta(\pi_\circ(a \otimes b), \pi_\circ(c \otimes d))=v^{(p_\circ \mu,p_\circ \lambda)} \varepsilon_B(a) \varepsilon_B(b) \varepsilon_B(c)\varepsilon_B(d)$, which completes the proof. 
\end{proof}

\begin{proof}[Proof of Proposition \ref{prop:filtered}]
Recall that $\bbtU_\bullet=\tB \otimes \tB$ as vector spaces. By the presentation of $\bbtU_\bullet$ in Lemma \ref{lem:D_bulletrelations} $\bbtU_\bullet$ is an $\N \oplus \N$-graded algebra:
\begin{align}
    \bbtU_\bullet=\bigoplus_{m,n \in \N} (\bbtU_\bullet)_{m,n},
    \qquad
(\bbtU_\bullet)_{m,n}:=\bigoplus_{\substack{\lambda,\mu \in Q^+ \\ |p_\circ \lambda|=m, |p_\circ \mu|=n}} \tB_\lambda \otimes \tB_\mu.
    \label{eq:caltUNNgrading}
\end{align}
In particular, we have $(\bbtU_\bullet)_{0,0}=\widetilde{\calL}_\bullet$ and Hopf projection $\pi_{\bullet}: \bbtU_\bullet \rightarrow \widetilde{\calL}_\bullet$, whose restrictions on $\caltP^\pm_\bullet$ are $\pi_\bullet^{\pm}$, respectively. Since $\delt$ preserves multiplication, by \eqref{eq:deltagen} we have
\begin{align}
\label{eq:deltagraded}
    \delt(\check{\mathbb P}^-_{\bullet,n}) \subseteq \bigoplus_{r+s+t=n} \check{\mathbb P}^-_{\bullet,r} \otimes (\bbtU_\bullet)_{s,t}.
\end{align}

Now we analyze $\kappa_\bullet^{-1}=\kappa_{\varphi_\bullet} * \kappa_{\varphi_B}^{-1}$. Take any homogeneous elements $a,b,c,d \in \tB$, we have
\begin{align}
    \kappa_\bullet(a \otimes b,c \otimes d)
    =& \varepsilon_B(a) \varepsilon_B(d) \sum \varphi_B(c_{(1)},S_B^{-1}(b_{(2)})) \varphi_\bullet(c_{(2)},b_{(1)}), \label{eq:kappaexplicit} \\
    \kappa_\bullet^{-1}(a \otimes b,c \otimes d)
    =& \varepsilon_B(a) \varepsilon_B(d) \sum \varphi_\bullet(c_{(1)},S_B^{-1}(b_{(2)})) \varphi_B(c_{(2)},b_{(1)}).
    \label{eq:invkappaexplicit}
\end{align}
Hence $\kappa_\bullet^{-1}(a \otimes b,c \otimes d) \neq 0$ only if $a \otimes b \in (\bbtU_\bullet)_{0,n}, c \otimes d \in (\bbtU_\bullet)_{n,0}$ for some $n \in \N$. Therefore, by definition and \eqref{eq:deltagraded}, we have
\[ x \star y \in \bigoplus_{0 \le n \le \min\{ r,s \}} \check{\mathbb P}^-_{\bullet,r+s-2n}, \quad \forall x \in \check{\mathbb P}^-_{\bullet,r}, y \in \check{\mathbb P}^-_{\bullet,s}. \]
This shows that $\Bi$ is an $\N$-filtered algebra with filtration \eqref{eq:filterF}.

For the second statement, it remains to show that
\begin{align}
 \label{eq:support}
 x\star y-x\od y\in\bigoplus_{1\leq t\leq\min(r,s)}\check{\mathbb P}^-_{\bullet,r+s-2t}, \quad \forall x\in \check{\mathbb P}^-_{\bullet,r},y\in \check{\mathbb P}^-_{\bullet,s}.
\end{align}
Let $\Xi(x,y)$ be the top-degree component of $x \star y$. Without loss of generality, suppose $x=x't_\lambda, y=y't_\mu$ with $x' \in P_\bullet^- \cap \tU_{-\nu}, y' \in P_\bullet^- \cap \tU_{-\gamma}, \lambda, \mu \in Q_\circ$. Recall the Hopf projection $\pi_\bullet: \bbtU_\bullet \rightarrow \widetilde{\calL}_\bullet$. Then the component of $\delt(x)$ lying in $\check{\mathbb P}^-_{\bullet,r} \otimes (\bbtU_\bullet)_{0,0}=\check{\mathbb P}^-_{\bullet,r} \otimes \widetilde{\calL}_\bullet$ is exactly $(\check{\iota}^{-1} \otimes \id) \Delta_\bullet^- \check{\iota}(x)$, thanks to \eqref{eq:deltagen} and $\calcP_\bullet^- \subseteq \caltP^-_\bullet$. One shows that
 \[ (\check{\iota}^{-1} \otimes \pi_\circ) \Delta_\bullet^- \check{\iota}(x)=x't_\lambda \otimes \calK'_{p_\circ \nu}\calK_{\tau \lambda} \calK'_{\lambda}. \]
and then using Lemma \ref{lem:caltLinvkappa} that
\begin{align*}
    \Xi(x,y)
    = (x't_\lambda) (y't_\mu) \beta(\calK'_{p_\circ \nu}\calK_{\tau \lambda} \calK'_{\lambda}, \calK'_{p_\circ \gamma}\calK_{\tau \mu} \calK'_{\mu}) 
    = v^{(\lambda+p_\circ \nu, \tau \mu)} (x't_\lambda) (y't_\mu) 
    = x \od y.
\end{align*}
The proof is completed.
\end{proof}

\subsection{Character on a free tensor algebra}
\label{subsec:free}

In this subsection we establish a character $\widehat{\Gamma}_\bullet$ on a free tensor algebra. It is clear that $W=\check{\mathbb P}^-_{\bullet,1}$ is a $T_\bullet=\check{\mathbb P}^-_{\bullet,0}$-bimodule under the multiplication of $\Br$. Denoting $W^{\otimes_{T_\bullet} n}=W \otimes_{T_\bullet} \cdots \otimes_{T_\bullet} W$ ($n$ factors) with $W^{\otimes_{T_\bullet} 0}=T_\bullet$, we define the free tensor $T_\bullet$-algebra of $W$ to be the $\N$-graded algebra 
\begin{align*}
    \mathscr F=T_{T_\bullet}(W)
    :=& \bigoplus_{n \ge 0} \scrF_n,
    \qquad \scrF_n:=W^{\otimes_{T_\bullet} n}. 
\end{align*}
All elements in $T_\bullet \oplus W \subseteq \scrF$ will be equipped with $\widehat{\;}$ to be distinguished from elements in $\Br$. By the universal property of $\scrF$ we have a unique graded algebra quotient morphism 
\[
q_\bullet:\scrF \longrightarrow \Br, 
\]
whose restriction on $T_\bullet \oplus W$ is the identity. By the defining relations of $\tU$ the ideal $J_\bullet:=\ker q_\bullet$ of the algebra $\scrF$ is generated by
\[ 
\widehat{S}_{ij}:=\sum_{r=0}^{1-c_{ij}} (-1)^r \qbinom{1-c_{ij}}{r}_{v_i} \whF_i^r \whF_j \whF_i^{1-c_{ij}-r}, \quad \forall i \in \wI, j \in \I, i\neq j. 
\]
Note that $J_\bullet \cap (T_\bullet \oplus W)=0$.

There is also a $Q_\circ \oplus Q_\circ$-grading $\wt_\circ''$ on $\scrF$ specified by its value on  $T_\bullet \oplus W$ from \eqref{wt2}. Therefore, we can equip $\scrF$ with a new associative multiplication $\od$ in a way similar to \eqref{eq:topproduct}; that is, for any $\wt_\circ''$-homogeneous elements $x,y \in \scrF$, let
\[ x \od y=\phi \left(\wt_\circ''(x),\wt_\circ''(y) \right) xy. \]
Write $\scrF^{\od}=(\scrF,\od)$. Both $\N$-grading and $Q_\circ \oplus Q_\circ$-grading of $\scrF$ are also gradings on $\scrF^{\od}$. Denote $T^{\od}=(\scrF)_0=(T_\bullet, \od)$ and $W^{\od}=(\scrF)_1=W$. 

\begin{lemma}
\label{lem:balancedtensor}
As $\N$-graded $\Q(v^{\frac{1}{2}})$-algebras, $\scrF^{\od}$ is isomorphic to the free tensor $T^{\od}$-algebra of $W^{\od}$. Moreover, there exists a character $\Gamma_0:\mathscr F^{\od} \rightarrow \Q(v^{\frac{1}{2}})$ such that
\begin{equation}
 \Gamma_0((\mathscr F^{\od})_{>0})=0; \quad \Gamma_0(lt_\lambda)=\eps(l)d_\tau(\lambda), \quad \forall l \in L_\bullet, \lambda \in Q_\circ,
 \label{eq:gamma0}
\end{equation}
where
\begin{align} \label{d:lambda}
d_\tau(\lambda)=v^{\frac12\left(\sum_{i\in\wI}m_i(\alpha_i,\tau\alpha_i)-(\lambda,\tau\lambda)\right)}, 
\quad
\text{ for }\lambda=\sum_{i\in\wI}m_i\alpha_i.
\end{align}
\end{lemma}

\begin{proof}
 We construct an algebra isomorphism $\Psi: T_{T^{\od}}(W^{\od}) \rightarrow \scrF^{\od}$ as follows: the restriction of $\Psi$ on $T^{\od}$ is the identity; for any $n \ge 1$ and $\wt_\circ''$-homogeneous elements $w_1,\dots,w_n \in W$, let
 \begin{equation}
\Psi(w_1\otimes_{T^{\od}}\cdots\otimes_{T^{\od}}w_n)
=\Big(\prod_{r<s}\phi\big(\wt_\circ''(w_r),\wt_\circ''(w_s)\big)\Big) w_1\otimes_{T_\bullet}\cdots\otimes_{T_\bullet}w_n.
 \label{eq:balancedmap}
\end{equation}
Then $\Psi$ is a well-defined algebra map because $\phi$ is bimultiplicative, and it is invertible.

Now $\scrF^{\od}$ is free, hence $\Gamma_0$ is completely determined by \eqref{eq:gamma0}. It suffices to show that $\Gamma_0 \mid_{T^{\od}}$ is a character. Take any $\lambda, \mu \in Q_\circ$ and $\wt$-homogeneous elements $h,h' \in L_\bullet$. We have by \eqref{d:lambda}
\begin{equation}
 d_\tau(\lambda+\mu)=d_\tau(\lambda)d_\tau(\mu)v^{-(\lambda,\tau\mu)}.
 \label{eq:didentity}
\end{equation}
Since $\wt_\circ''(L_\bullet)=(0,0)$, we have
\begin{align*}
     \Gamma_0((ht_\lambda) \od (h't_\mu)) 
    =&\ \phi((\lambda,0),(\mu,0)) \Gamma_0(ht_\lambda h't_\mu) \\
    =&\ v^{(\lambda,\tau \mu)-\omega_\bullet^\tau(\lambda, \wt(h'))} \Gamma_0(hh't_{\lambda+\mu}) \\
    =&\ v^{(\lambda,\tau \mu)-\omega_\bullet^\tau(\lambda, \wt(h'))} \varepsilon(hh') d_\tau(\lambda+\mu) \\
    =&\ v^{-\omega_\bullet^\tau(\lambda, \wt(h'))} \Gamma_0(ht_\lambda) \Gamma_0(h't_\mu).
\end{align*}
If $\varepsilon(h')=0$, then $\Gamma_0(ht_\lambda \od h't_\mu)=0=\Gamma_0(ht_\lambda)\Gamma_0(h't_\mu)$. If $\varepsilon(h')\neq 0$, then $\wt(h')=0$ and $\omega_\bullet^\tau(\lambda, \wt(h'))=0$. This proves that $\Gamma_0 \mid_{T^{\od}}$ is a character.
\end{proof}

Recall the coaction map $\check{\delta}$ from \eqref{eq:deltaexplicit}. Since $\delt(T_\bullet) \subseteq T_\bullet\otimes \bbtU_\bullet$ and
$\delt(W) \subseteq (T_\bullet\oplus W) \otimes\bbtU_\bullet$, we can lift $\delt: \Br \rightarrow \Br\otimes \bbtU_\bullet$ to an algebra map $\widehat\delt: \scrF \rightarrow \scrF \otimes \bbtU_\bullet$ by the universal property of $\scrF$. Clearly $(\scrF,\widehat\delt)$ is a right $\bbtU_\bullet$-comodule algebra. Moreover, we have
\begin{align}
    (q_\bullet \otimes \id) \widehat\delt=\delt q_\bullet,
    \label{eq:qcommudelta}
\end{align}
since they agree on generators of $\scrF$. Therefore
\begin{equation}
 \widehat\delt(J_\bullet) \subseteq J_\bullet \otimes \bbtU_\bullet.
 \label{eq:freecoaction}
\end{equation}
Similar to \eqref{eq:star}, we define a new multiplication $\star$ on $\scrF$, and denote the resulting algebra by $\scrF^\imath$. It follows from \eqref{eq:qcommudelta} that $q_\bullet:\scrF^\imath \rightarrow \Bi$ is an algebra homomorphism and thus $J_\bullet$ is also an ideal of $\scrF^\imath$.  The proof of Proposition \ref{prop:filtered}, applied to $\widehat\delt$,  shows that $\scrF^\imath$ is an $\N$-filtered algebra with filtration $F_n \scrF^\imath=\oplus_{m \le n} \scrF_m$. Moreover, the graded algebra of $\scrF^\imath$ is exactly $\scrF^{\od}$, and
\begin{align}
    x \star y-x \od y \in \bigoplus_{1 \le t \le \min\{r,s\}} \scrF_{r+s-2t}, \qquad (x \in \scrF_r, y \in \scrF_s).
    \label{eq:Fstarfilt}
\end{align}
In particular, $x \star y=x \od y$ if one of $x,y$ lies in $T^{\od}$. Since the algebra isomorphism $\Psi$ defined in the proof of Lemma \ref{lem:balancedtensor} restricted to $T^{\od} \oplus W^{\od}$ is the identity, by the universal property of $T_{T^{\od}} (W^{\od})$ we have an algebra map
\[ \mathcal{Q}_\bullet: \scrF^{\od} \longrightarrow \scrF^\imath, \quad \mathcal{Q}_\bullet \mid_{T^{\od} \oplus W^{\od}}=\id. \]
An induction using \eqref{eq:Fstarfilt} shows that $(\calQ_\bullet-\id)(\scrF_n) \subseteq \bigoplus_{r \ge 1} \scrF_{n-2r}.$ Therefore $\calQ_\bullet$ is an isomorphism, with inverse
$\sum_{r \ge 0} (\id-\calQ_\bullet)^r.$

\begin{proposition}
    \label{prop:free character}
    There exists a unique character $\widehat{\Gamma}_\bullet: \scrF^\imath \rightarrow \Q(v^{\frac{1}{2}})$, such that
    \[ \widehat{\Gamma}_\bullet(l t_\lambda)=\varepsilon(l) d_\tau(\lambda), \qquad 
    \widehat{\Gamma}_\bullet(\whF_i)=0, \quad \forall l \in L_\bullet, \lambda \in Q_\circ, i \in \wI. \]
\end{proposition}

\begin{proof}
    $\widehat{\Gamma}_\bullet:=\Gamma_0 \calQ_\bullet^{-1} $ is exactly the desired character. The uniqueness follows from the isomorphisms
    $\scrF^\imath \cong \scrF^{\od} \cong T_{T^{\od}}(W^{\od}).$ 
\end{proof}

\subsection{The character $\Gamma_\bullet$ on $\Bi$}
\label{subsec:descent}

\begin{lemma}
\label{lem:starideal}
The ideal $J_\bullet$  of $\scrF^\imath$ is generated by $\{ \widehat{S}_{ij} \mid i \neq j, i \in \wI,j \in \I \}$.
\end{lemma}
\begin{proof}
Recall that $J_\bullet$ is an ideal of $\scrF$ generated by $\{ \widehat{S}_{ij} \mid i \neq j, i \in \wI,j \in \I \}$. Since the multiplication $\od$ is twisted from the multiplication of $\scrF$ by a scalar, $J_\bullet$ is also an ideal of $\scrF^{\od}$ generated by $\{ \widehat{S}_{ij} \mid i \neq j, i \in \wI,j \in \I \}$.

Let $J_\star$ be the ideal of $\scrF^\imath$ generated by $\{ \widehat{S}_{ij} \mid i \neq j, i \in \wI,j \in \I \}$. Since $q_\bullet:\scrF^\imath \rightarrow \Bi$ is an algebra map, we have $J_\star \subseteq J_\bullet$. Denoting $J_{\bullet,n}=J_\bullet \cap \scrF_n$, we have  $J_\bullet=\oplus_{n \in \N} J_{\bullet,n}$. Take any $z \in J_{\bullet,n}$. Without loss of generality, suppose $z= u \od \widehat{S}_{i j} \od w$ for some $i \in \wI,j \in \I$ and homogeneous elements $u,w$. Then \eqref{eq:Fstarfilt} implies that
\[ 
z-u \star \widehat{S}_{i j} \star w \in J_\bullet \cap \bigoplus_{r<n} \scrF_r= \bigoplus_{r<n} J_{\bullet,r}. 
\]
It follows by induction on $n$ that $J_{\bullet,n} \subseteq J_\star$. Hence $J_\bullet=J_\star$, as desired.
\end{proof}

We show that the character $\widehat{\Gamma}_\bullet$ on $\scrF^\imath$ in Proposition \ref{prop:free character} descends to a character $\Gamma_\bullet$ on $\Bi$; compare \cite[Lemma 4.2]{CLPRW} for a similar construction. 
\begin{theorem}
    \label{thm:Serrevanish}
    There exists a unique character $\Gamma_\bullet:\Bi \rightarrow \Q(v^{\frac{1}{2}})$ such that $\Gamma_\bullet q_\bullet=\widehat{\Gamma}_\bullet$; that is, $\widehat{\Gamma}_\bullet(J_\bullet)=0$. In particular,
    \[ 
    \Gamma_\bullet(l t_\lambda)=\varepsilon(l) d_\tau(\lambda), \quad \Gamma_\bullet(F_i)=0, \quad \forall l \in L_\bullet, \lambda \in Q_\circ, i \in \wI. 
    \]
\end{theorem}

\begin{proof}
The explicit formulas follow by Proposition \ref{prop:free character}. 

Suppose $\widehat{\Gamma}_\bullet(J_\bullet) \neq 0$. Then by Lemma \ref{lem:starideal} $\widehat{\Gamma}_\bullet(\widehat{S}_{ij}) \neq 0$, for some $i \in \wI$ and $j \neq i \in \I$. Denote $\alpha_{ij}=(1-c_{ij})\alpha_i+\alpha_j$. By \eqref{eq:Fstarfilt} we have, for any $b \in \bI$ and $\lambda \in Q_\circ$,
    \begin{align}
	    \widehat{K}_b\star \widehat{S}_{ij} 
	    =v^{-(\alpha_b,\alpha_{ij})}\widehat{S}_{ij} \star \widehat{K}_b, \quad 
	    \widehat{t}_\lambda\star \widehat{S}_{ij} 
	    =v^{(\lambda-\tau\lambda,\alpha_{ij})}\widehat{S}_{ij}\star \widehat{t}_\lambda . \label{eq:weighttest}
    \end{align}
    Applying $\widehat{\Gamma}_\bullet$ to \eqref{eq:weighttest}, we have
    \begin{align}
        (\alpha_{b}, \alpha_{ij})=0, \quad (\alpha_l-\alpha_{\tau l}, \alpha_{ij})=0, \quad \forall b \in \bI, l \in \wI. \label{eq:weightsupport}
    \end{align}
    Hence $c_{bi}=c_{bj}=0$ for any $b \neq j \in \bI$. The argument is separated into two cases.

    (i) \underline{$j \in \bI$.} Then $j$ is isolated in $\bI$ and $\tau j=j$. Since $(\alpha_j,\alpha_{ij})=d_j((1-c_{ij})c_{ji}+2)$, we have $c_{ij}=c_{ji}=-1$. If $i \neq \tau i$, then
    \[ (\alpha_i-\alpha_{\tau i}, \alpha_{ij})=d_i(4-2c_{i,\tau i})>0. \]
    This contradicts \eqref{eq:weightsupport}. So $i=\tau i$. But in this case $\alpha_i(\rho_\bullet^\vee)=-1/2$, which contradicts \eqref{eq:admissible}.

    (ii) \underline{$j \in \wI$.} Then $i,j$ are not adjacent to any vertex in $\bI$. Let $\I'$ be the union of $\tau$-orbits of $i$ and $j$, $Q'=\oplus_{l \in \I'} \Z \alpha_l$, $Q'^+= Q' \cap Q^+$, and $\scrF'$ be the subalgebra of $\scrF$ generated by $\{ \whF_l, \widehat{t}_l \mid l \in \I' \}$. Note that $\scrF'$ is a $Q'^+$-graded algebra by setting $\wt'(\whF_l)=\alpha_l, \wt'(\widehat{t}_l)=0$.  Denote
    \[ G=Q' / \EuFo{\alpha_l +\alpha_{\tau l} \mid l \in \I'}. \]
    For any $\nu \in Q'$, denote by $[\nu]$ the coset of $\nu$. Then there is a $G$-grading $\wt'_G$ on $\scrF'$ as follows:
    \[ \wt'_G(\whF_l)=[\alpha_l], \quad \wt'_G(\widehat{t}_l)=0, \quad \forall l \in \I'. \]
    For any $l \in \I'$, we have
    \[ 
    \widehat\delt(\whF_l)=\whF_l \otimes \calK_l'+1 \otimes \calF_l+\widehat{t}_l \otimes \calE_{\tau l} \calK'_l. 
    \]
    Thus $\scrF'$ is also a subalgebra of $\scrF^\imath$, which will be denoted by $\scrF^{\imath '}$. We claim that $\wt'_G$ is also a $G$-grading on $\scrF^{\imath '}$. By Lemma \ref{lem:D_bulletrelations}, we can refine the $\N \oplus \N$-grading on $\bbtU_\bullet$ defined by \eqref{eq:caltUNNgrading} to a $Q^+_\circ \oplus Q^+_\circ$-grading as follows:
    \begin{align}
        \bbtU_\bullet=\bigoplus_{\lambda,\mu \in Q^+_\circ} (\bbtU_\bullet)_{\lambda,\mu}, \quad (\bbtU_\bullet)_{\lambda,\mu}= \bigoplus_{\substack{\nu,\gamma \in Q^+ \\ p_\circ \nu=\lambda, p_\circ \gamma=\mu }} \tB_\nu \otimes \tB_\gamma.
        \label{eq:caltUwQwQgrading}
    \end{align}
    A more delicate argument similar to Subsection \ref{subsec:gr(Bi)} by using \eqref{eq:invkappaexplicit} implies that 
    \[\kappa_\bullet^{-1}\left( (\bbtU_\bullet)_{\lambda,\mu}, (\bbtU_\bullet)_{\lambda',\mu'} \right) \neq 0\]
    only if $\lambda=\mu'=0, \mu= \lambda'$. Since $\widehat\delt$ is multiplicative, for any $\nu \in Q'^+$ we have
    \[ \widehat\delt\left( \scrF'_\nu \right) \subseteq \bigoplus_{\substack{\alpha,\beta,\gamma \in Q'^+ \\ \alpha+\tau \beta +\gamma=\nu }} \scrF'_\alpha \otimes (\bbtU_\bullet)_{\beta,\gamma}. \]
    Therefore
    \[ \scrF'_\nu \star \scrF'_{\nu'} \subseteq \bigoplus_{\gamma \in Q'^+} \scrF'_{\nu+\nu'-\gamma-\tau \gamma}, \quad \forall \nu,\nu' \in Q'^+, \]
    which proves that $(\scrF^{\imath '}, \wt'_G)$ is a $G$-graded algebra.

    It is clear that $\scrF'^{\od}=(\scrF',\od)$ is a subalgebra of $\scrF^{\od}$ and $\wt'_G$ is a $G$-grading on $\scrF'^{\od}$. Then
    \[ 
    \calQ_\bullet \mid_{\scrF'^{\od}}: \scrF'^{\od} \longrightarrow \scrF^{\imath '} 
    \]
    becomes a $G$-graded isomorphism. Since $\widehat{\Gamma}_\bullet \calQ_\bullet= \Gamma_0$ and $\Gamma_0((\scrF'^{\od})_{[\nu]}) \neq 0$ only if $[\nu]=[0]$, we have $\wt'(\widehat{S}_{ij})=\alpha_{ij} \in \sum_{l \in \I'} \Z (\alpha_l+\alpha_{\tau l})$. This forces $j=\tau i$ and $c_{ij}=c_{ji}=0$. Thus
    \[ \whF_i \star \whF_j=\whF_i \whF_j+(v_i-v_i^{-1}) \widehat{t}_j, \quad \whF_j \star \whF_i=\whF_j  \whF_i+(v_i-v_i^{-1}) \widehat{t}_i, \]
    and
    \begin{align*}
        \widehat{\Gamma}_\bullet(\widehat{S}_{ij}) 
        = \widehat{\Gamma}_\bullet(\whF_i \whF_j-\whF_j \whF_i)
        = \widehat{\Gamma}_\bullet(\whF_i \star \whF_j-\whF_j \star \whF_i)+(v_i-v_i^{-1})\widehat{\Gamma}_\bullet(\widehat{t}_i-\widehat{t}_j)
        =0,
    \end{align*}
    a contradiction. The proof of the theorem is completed.
\end{proof}

\begin{corollary}
    \label{coro:Gammacompat}
    For any $x,y \in \Br$, we have
    \begin{align}
        \Gamma_\bullet(1)=1, \quad \Gamma_\bullet(xy)=\sum \Gamma_\bullet(x_{\EuFo{0}}) \Gamma_\bullet(y_{\EuFo{0}}) \kappa_\bullet(x_{\EuFo{1}},y_{\EuFo{1}}).
        \label{eq:Gammacompat}
    \end{align}
\end{corollary}

\begin{proof}
    We claim that any linear function $\Gamma: \Br \rightarrow \Q(v^{\frac{1}{2}})$ satisfies  \eqref{eq:Gammacompat} if and only if $\Gamma$ is a character on $\Bi$. Given any bilinear form $f:\bbtU_\bullet \otimes \bbtU_\bullet \rightarrow \Q(v^{\frac{1}{2}})$, we define
    \begin{align*}
        R_f: \Hom(\Br \otimes \Br, \Q(v^{\frac{1}{2}})) &\longrightarrow  \Hom(\Br \otimes \Br, \Q(v^{\frac{1}{2}})), \\
        (R_fF)(x,y)&=\sum F(x_{\EuFo{0}},y_{\EuFo{0}}) f(x_{\EuFo{1}},y_{\EuFo{1}}).
    \end{align*}
    Since $\delt$ is a right coaction, we have $R_g \circ R_f=R_{f *g}$. Letting $F(x,y)=\Gamma(xy)$, we have $\Gamma(x \star y)=R_{\kappa_\bullet^{-1}} F$. By using this relation between $\Gamma(xy)$ and $\Gamma(x \star y)$, an easy computation completes the proof.
\end{proof}
%
\section{A new realization of {$\mathrm i$}quantum groups}
\label{sec:embedding}

In this section we prove that $\Bi$ provides a realization of the iquantum group $\tU^\imath$ by showing that $\Bi \cong \tU^\imath$ with the help of the character $\Gamma_\bullet$. We then explain how to recover the constructions in \cite[\S 4]{CLPRW} for the quasi-split type and the diagonal type.

\subsection{The homorphism $\xi_\bullet^\imath$}
\label{subsec:evaluation}

Recall from \eqref{eq:deformedcoaction} the right $\tU$-comodule algebra structure $\delta$ on $\Bi$. We define
\begin{equation}
	\xi_\bullet^\imath \stackrel{\text{def}}{=}(\gam\otimes\id)\delta :\Bi\longrightarrow \tU.
	\label{eq:xi}
\end{equation}
Note that $(\gam\otimes\id)\delta
	=(\gam\otimes\jmath^{-1})\delt.$ Recall $B_i=F_i+\tT_{\wb}(E_{\tau i})K'_i$ from \eqref{eq:universal}. 

\begin{lemma}
	\label{lem:evaluation}
	The map $\xi_\bullet^\imath$ is a unital algebra homomorphism, and
	\begin{equation}
		\Delta\xi_\bullet^\imath=(\xi_\bullet^\imath\otimes\id)\delta,
		\quad \eps\xi_\bullet^\imath=\gam.
		\label{eq:xicomodule}
	\end{equation}
	Moreover, for any $l\in L_\bullet$, $i\in\wI$, and $\lambda\in Q_\circ$, we have 
	\begin{equation}
		\xi_\bullet^\imath(l)=l,\quad
		\xi_\bullet^\imath(F_i)=B_i,\quad
		\xi_\bullet^\imath(t_\lambda)=d_\tau(\lambda)h_\lambda .
		\label{eq:xigen}
	\end{equation}
\end{lemma}
\begin{proof}
	By Theorem \ref{thm:associative} and the character identity for $\Gamma_\bullet$ (Theorem \ref{thm:Serrevanish}) we have 
	\begin{align*}
		\xi_\bullet^\imath(x\star y)
		&=\sum\gam(x_{\langle0\rangle}\star y_{\langle0\rangle})
		\jmath^{-1}(x_{\langle1\rangle})\jmath^{-1}(y_{\langle1\rangle})\\
		&=\sum\gam(x_{\langle0\rangle})\gam(y_{\langle0\rangle})
		\jmath^{-1}(x_{\langle1\rangle})\jmath^{-1}(y_{\langle1\rangle})
		=\xi_\bullet^\imath(x)\xi_\bullet^\imath(y).
	\end{align*}
	Clearly $\xi_\bullet^\imath(1)=1$. Since $\delta$ is a coaction, we have \eqref{eq:xicomodule}. Finally, \eqref{eq:xigen} follows from \eqref{eq:deltagen} and Theorem \ref{thm:Serrevanish}.
\end{proof}

\subsection{The isomorphism $\xi_\bullet^\imath:\Bi \rightarrow \tUi$}
\label{subsec:filtered}

Recall the subalgebras $R_\bullet^-$ and $R_\bullet^+$ of $\tU$ given by \eqref{eq:QGnegarad} and \eqref{eq:QGposirad}. We have the algebra isomorphism $\jmath_{R_\bullet^-}=\jmath |_{R_\bullet^-}: R_\bullet^- \rightarrow \calR_\bullet^-$. Since $R_\bullet^-$ is generated by the union of subspaces $\cup_{i \in \wI} F_i \triangleleft \widetilde{L}_\bullet=\cup_{i \in \wI} F_i \triangleleft L^-_\bullet$, $R_\bullet^-$ is an $\N$-graded subalgebra of $\Br$. Setting $R_{\bullet,n}^-=R_\bullet^- \cap \check{\mathbb P}^-_{\bullet,n}$, we have $R_\bullet^-=\oplus_{n \ge 0} R_{\bullet,n}^-$.

We define Radford's bialgebras $R_\bullet^+ \# \widetilde{L}_\bullet$ and $\widetilde{L}_\bullet \# R_\bullet^-$ as in \eqref{eq:Radfordbiprod}. 
Arguments similar to those in Section \ref{subsec:coinvariants} (see \cite[Theorem 3]{Rad85}) give bialgebra isomorphisms completely analogous to the ones \eqref{eq:P=LR} and \eqref{eq:P+=RL} (see also \cite[Proposition 2.1]{KY26})
\[ 
\tP_\bullet^+ \cong R_\bullet^+ \# \widetilde{L}_\bullet, \qquad 
\tP_\bullet^- \cong \widetilde{L}_\bullet \# R_\bullet^-. 
\]
Moreover,  as in Lemma \ref{lem:factorization} we have an isomorphism of vector spaces:
$R_\bullet^+ \otimes \widetilde{L}_\bullet \otimes R_\bullet^- \xrightarrow{\cong} \tU.$
For any $n \ge 0$, denote
\begin{equation}
		F_n^- \tU=m \big( R_\bullet^+ \otimes \widetilde{L}_\bullet \otimes \bigoplus_{r \le n} R_{\bullet,r}^- \big).
		\label{eq:filteredPBW}
	\end{equation}
Then relations in Definition \ref{def:quantum} ensure that $\tU$ becomes an $\N$-filtered algebra. Moreover, since $\widetilde{L}_\bullet R_{\bullet,1}^-=R_{\bullet,1}^- \widetilde{L}_\bullet$,  we have an $\N$-graded algebra 
\[ 
\tP_\bullet^-=\bigoplus_{n \ge 0} \tP_{\bullet,n}^-,
\qquad
\tP_{\bullet,n}^-:= \widetilde{L}_\bullet R_{\bullet,n}^-. \]
Then  $\cP_\bullet^-=\langle P_\bullet^{-},h_i^{\pm1}\mid i\in\wI\rangle$ is an $\N$-graded subalgebra of $\tP_\bullet^-$:
\[
\cP_\bullet^-=\bigoplus_{n \ge 0} \cP_{\bullet,n}^-,
\qquad
\cP_{\bullet,n}^-:=\cP_\bullet^- \cap \tP_{\bullet,n}^-. 
\]
Note also that $\cP_\bullet^-$ is a subalgebra of the associated graded algebra of $\tU$ via the embedding
\begin{align} \label{iota:gr}
    \iota_{\mathrm{gr}}: \cP_\bullet^- \longrightarrow \gr \tU, \qquad 
    z \mapsto z+F_{n-1}^- \tU \quad (z \in \cP_{\bullet,n}^-).
\end{align}

Recall the algebra $(\Br,\od)$ given by \eqref{eq:topproduct}.
\begin{lemma}
	\label{lem:leadingiso}
	There exists an isomorphism of $\N$-graded algebras:
	\begin{equation}
		\aleph_\bullet:(\Br,\od)\longrightarrow \cP_\bullet^-,
		\quad
		ut_\lambda\longmapsto
		d_\tau(\lambda)v^{-(\tau\lambda,p_\circ\nu)}uh_\lambda,
		\quad \forall \lambda \in Q_\circ, u \in P_\bullet^- \cap \tU_{-\nu}.
		\label{eq:leadingiso}
	\end{equation}
\end{lemma}

\begin{proof}
	By the decomposition \eqref{eq:triangular}, $\aleph_\bullet$ is bijective. A routine verification shows that $\aleph_\bullet$ is a homomorphism.
\end{proof}

\begin{theorem}
	\label{thm:embedding}
    The homomorphism
	$\xi_\bullet^\imath:\Bi \rightarrow \tU$ is a strictly  filtered algebra embedding, that is, $\xi_\bullet^\imath(F_n \Bi)=\xi_\bullet^\imath(\Bi) \cap F_n^- \tU$ for $n \ge 0$. More precisely, for any $u\in F_n P_\bullet^{-} \cap \tU_{-\nu}$ and $\lambda \in Q_\circ$, we have
	\begin{equation}
		\xi_\bullet^\imath(ut_\lambda)
		\equiv d_\tau(\lambda)v^{-(\tau\lambda,p_\circ\nu)}
		uh_\lambda
		\pmod{F_{n-1}^-\tU}.
		\label{eq:principal}
	\end{equation}
This induces an algebra isomorphism $\xi_\bullet^\imath:\Bi \stackrel{\cong}{\rightarrow} \tUi$.
\end{theorem}

\begin{proof}
	It follows by \eqref{eq:xigen} that $\xi_\bullet^\imath$ is filtered: for any $l \in L_\bullet, \lambda \in Q_\circ, i \in \wI$, we have
    \[ 
    \gr \xi_\bullet^\imath(l)=l, \quad \gr \xi_\bullet^\imath(t_\lambda)=d_\tau(\lambda)h_\lambda, \quad \gr \xi_\bullet^\imath(F_i)=F_i+F_0^- \tU. 
    \]
    Recall that $\gr \Bi\cong (\Br,\od)$; see Proposition ~\ref{prop:filtered}. By Lemma \ref{lem:leadingiso} and \eqref{iota:gr} we have $\gr \xi_\bullet^\imath=\iota_{\gr} \circ\aleph_\bullet$. This proves \eqref{eq:principal} and the injectivity of $\gr \xi_\bullet^\imath$. Therefore $\xi_\bullet^\imath$ is strictly filtered and injective, since $F_n \Bi=\oplus_{m \le n} \check{\mathbb P}^-_{\bullet,m}$.

    It is clear that $\xi_\bullet^\imath(\Bi)=\tU^\imath$. Hence we have $\xi_\bullet^\imath:\Bi \stackrel{\cong}{\rightarrow} \tUi$.
\end{proof}

\subsection{The $(\bI,\tau)$-twisted compatible maps}
\label{subsec:twistcompatmap}

Recall that $\bbtU_\bullet=\tB \otimes \tB^{\mathrm{cop}}$ as coalgebras. Also recall the Hopf pairings $\varphi_B$ from \eqref{eq:fullpair} and $\varphi_\bullet$ from \eqref{eq:prepair}. For any $x \in \Br$, denote
\[ \delt(x)=\sum x_{\EuFo{0}} \otimes \big( x_{\EuFo{1}}^+ \otimes x_{\EuFo{1}}^- \big), \]
where $x_{\EuFo{1}}^\pm \in \tB$. A linear function $\chi: \Br \rightarrow \Q(v^{\frac{1}{2}})$ is called {\it $(\bI,\tau)$-twisted compatible} if
\begin{align}
    \label{eq:(bI,tau)twistcompat}
    \chi(xy)=\sum \chi(x_{\EuFo{0}}) \chi(y_{\EuFo{0}}) \varphi_B(x^+_{\EuFo{1}},y^-_{\EuFo{1}}) \varphi_\bullet(y^+_{\EuFo{1}},x^-_{\EuFo{1}}), \quad \forall x,y \in \Br.
\end{align}
In \S \ref{subsec:wI=I}, we will see that an $(\bI,\tau)$-twisted compatible map in the case $\bI=\varnothing$ reduces to a $\tau$-twisted compatible map defined in \cite[Definition 2.9]{CLPRW}. An $(\bI,\tau)$-twisted compatible map $\chi$ is called unital if $\chi(1)=1$. 

Let $\Phi$ be a linear function on $\bbtU_\bullet$ such that $\Phi(a\otimes b)=\varphi_B(a,b), \forall a,b \in \tB$. Then $\Phi$ is invertible under convolution, whose inverse is $\Phi^{-1}(a \otimes b)=\varphi_B(a,S_B^{-1}(b))$. Then, for any linear function $f \in \Hom(\Br,\Q(v^{\frac{1}{2}}))$, we define new linear functions
    \[ 
    \scrS f=(f \otimes \Phi^{-1}) \delt, \quad  \scrT f=(f \otimes \Phi) \delt.
    \]

\begin{proposition}
    \label{prop:1-1charandtwistcompat}
 $\scrT$ provides a one-to-one correspondence between characters on $\Bi$ and unital $(\bI,\tau)$-twisted compatible maps on $\Br$; its inverse is given by $\scrS$.
\end{proposition}

\begin{proof}
    Denote by $\text{Char}(\Bi)$ the set of characters on $\Bi$, and by $\Xi(\bI,\tau)$ the set of all unital $(\bI,\tau)$-twisted compatible maps.
     
     We first show that $ \scrT(\text{Char}(\Bi)) \subseteq \Xi(\bI,\tau)$. 
    Suppose $\Gamma$ is a character and write $\chi=\scrT \Gamma$. Note that $\chi(1)=1$. Denote the multiplication of $\bbtU_\bullet$ by $m_\bullet$ or $\cdot_\bullet$. We have that
    \begin{align*}
        \chi(xy)=& \sum \Gamma((xy)_{\EuFo{0}}) \Phi((xy)_{\EuFo{1}}) \\
        =& \sum \Gamma(x_{\EuFo{0}}) \Gamma(y_{\EuFo{0}}) \kappa_\bullet(x_{\EuFo{1}},y_{\EuFo{1}}) \Phi( x_{\EuFo{2}} \cdot_\bullet y_{\EuFo{2}} ) \\
        =& \sum (\scrS \chi)(x_{\EuFo{0}}) (\scrS \chi)(y_{\EuFo{0}}) \kappa_\bullet(x_{\EuFo{1}},y_{\EuFo{1}}) \Phi( x_{\EuFo{2}} \cdot_\bullet y_{\EuFo{2}} )\\
        =& \sum\chi(x_{\EuFo{0}}) \chi(y_{\EuFo{0}}) \Omega(x_{\EuFo{1}},y_{\EuFo{1}}),
    \end{align*}
    where
    \[ \Omega=(\Phi^{-1} \otimes \Phi^{-1}) * \kappa_\bullet * (\Phi \circ m_\bullet). \]
    It suffices to show that 
    \begin{align} \label{Oemga:abcd}
    \Omega(a \otimes b,c \otimes d)=\varphi_B(a,d) \varphi_\bullet(c,b), \quad \forall a,b,c,d \in \tB. 
    \end{align}
    Indeed, recall that $m_\bullet=\kappa_{\varphi_\bullet} * m_{\mathscr D} * \kappa_{\varphi_\bullet}^{-1}$, then $\Phi \circ m_\bullet=\kappa_{\varphi_\bullet} * ( \Phi \circ m_{\mathscr D}) * \kappa_{\varphi_\bullet}^{-1}$.
    Define $\beta(a \otimes b,c \otimes d)=\varphi_B(a,d) \varepsilon_B(b) \varepsilon_B(c)$ for any $a,b,c,d \in \tB$. One can verify that $\Phi \circ m_\mathscr D=\kappa_{\varphi_B}^{-1} * (\Phi \otimes \Phi) * \beta$.
    Therefore
    \begin{align*}
        \Omega=& (\Phi^{-1} \otimes \Phi^{-1}) * \kappa_{\varphi_B} *\kappa_{\varphi_\bullet}^{-1} * \kappa_{\varphi_\bullet} * ( \Phi \circ m_{\mathscr D}) * \kappa_{\varphi_\bullet}^{-1} \\
        =& (\Phi^{-1} \otimes \Phi^{-1}) * \kappa_{\varphi_B} * \kappa_{\varphi_B}^{-1} * (\Phi \otimes \Phi) * \beta * \kappa_{\varphi_\bullet}^{-1} \\
        =& \beta * \kappa_{\varphi_\bullet}^{-1},
    \end{align*}
    and
    \begin{align*}
        & \beta * \kappa_{\varphi_\bullet}^{-1}(a \otimes b,c \otimes d)\\
        =& \sum \beta(a_{(1)} \otimes b_{(2)}, c_{(1)} \otimes d_{(2)}) \kappa_{\varphi_\bullet}^{-1}(a_{(2)} \otimes b_{(1)}, c_{(2)} \otimes d_{(1)}) \\
        =& \sum \varphi_B(a_{(1)},d_{(2)}) \varepsilon_B(b_{(2)}) \varepsilon_B(c_{(1)}) \varepsilon_B(a_{(2)}) \varphi_\bullet(c_{(2)},b_{(1)}) \varepsilon_B(d_{(1)}) \\
        =& \varphi_B(a,d) \varphi_\bullet(c,b).
    \end{align*}
    Hence we have established \eqref{Oemga:abcd}, and thus, $\scrT(\text{Char}(\Bi)) \subseteq \Xi(\bI,\tau)$.

    By the proof of Corollary \ref{coro:Gammacompat}, any linear map $\Gamma:\Bi\rightarrow \Q(v^{\frac{1}{2}})$ is a character on $\Bi$ if and only if $\Gamma$ satisfies \eqref{eq:Gammacompat}. Conversely, take any $\chi \in \Xi(\bI,\tau)$ and denote $\Gamma=\scrS \chi$.  It is clear that $\Gamma(1)=1$. It remains to verify that $\Gamma$ satisfies \eqref{eq:Gammacompat}. Indeed,
    \begin{align*}
        \Gamma(xy)=& \sum \chi((xy)_{\EuFo{0}}) \Phi^{-1}((xy)_{\EuFo{1}}) \\
        =& \sum \chi(x_{\EuFo{0}}) \chi(y_{\EuFo{0}}) \Omega(x_{\EuFo{1}},y_{\EuFo{1}}) \Phi^{-1}((x_{\EuFo{2}} \cdot_\bullet y_{\EuFo{2}}) \\
        =& \sum \Gamma(x_{\EuFo{0}}) \Gamma(y_{\EuFo{0}}) ( (\Phi \otimes \Phi) * \Omega * (\Phi^{-1} \circ m_\bullet))(x_{\EuFo{1}},y_{\EuFo{1}}) \\
        =& \sum \Gamma(x_{\EuFo{0}}) \Gamma(y_{\EuFo{0}}) \kappa_\bullet(x_{\EuFo{1}}, y_{\EuFo{1}}).
    \end{align*}
    This completes the proof.
\end{proof}

\subsection{Example on the quasi-split type}
\label{subsec:wI=I}

In this case, we have $\bI = \varnothing, \varphi_\bullet=\varepsilon_{B} \otimes \varepsilon_{B}, \bbtU_\bullet=\mathscr D, \kappa_\bullet=\kappa_{\varphi_B}, \calL_\bullet=\Q(v^{\frac{1}{2}}), \widetilde{\calL}_\bullet=\bbtU_\bullet^0, \check{\calL}_\bullet=\EuFo{\fh_i^{\pm 1} \mid i \in \I}, \calR_\bullet^\pm=\bbU_\bullet^\pm,\Br= \tU^- \otimes \Q(v^{\frac{1}{2}})[t_i^{\pm 1} \mid i \in \I]$. Since $\omega^\tau_\bullet(\lambda,\nu)=(\lambda,\nu)$, we shall identify the algebras $\Br \cong \tB$ via $F_i \leftrightarrow \vartheta_i, \ t_i \leftrightarrow t_i, \ \forall i \in \I.$ 
Since 
\[ \check{\jmath}(\vartheta_i)=\calF_i+\calE_{\tau i} \calK_i'=1 \otimes \vartheta_i+\vartheta_{\tau i} \otimes t_i, \quad \check{\jmath}(t_i)=\fh_i=t_{\tau i} \otimes t_i, \]
for any $i \in \I$, we have $\check{\jmath}=(\tau \otimes \id) \Delta_{\tB}^{\mathrm{op}}$. Therefore
\begin{align*}
    \delt(a)=& \sum (\check{\jmath}^{-1} \otimes \id) \Delta_\bullet ( \tau(a_{(2)}) \otimes a_{(1)} ) \\
    =& \sum (\check{\jmath}^{-1} \otimes \id) ( (\tau(a_{(3)}) \otimes a_{(2)} ) \otimes ( \tau(a_{(4)}) \otimes a_{(1)} ) ) \\
    =& \sum a_{(2)} \otimes ( \tau(a_{(3)}) \otimes a_{(1)} ).
\end{align*}
A computation implies
\begin{align*}
    a \star b=&\sum a_{(2)} b_{(2)} \kappa_\bullet^{-1}(\tau(a_{(3)}) \otimes a_{(1)},\tau(b_{(3)}) \otimes b_{(1)}) \\
    =& \sum a_{(2)} b_{(2)} \varepsilon_B(\tau(a_{(3)}) \varepsilon_B(b_{(1)}) \varphi_B( \tau(b_{(3)}),a_{(1)})  \\
    =& \sum a_{(2)} b_{(1)} \varphi_B( \tau(b_{(2)}),a_{(1)}),
\end{align*}
which is exactly the $\imath$Hopf construction $\tB^\imath_\tau$ in \cite{CLPRW}. We identify $\Bi=(\Br,\star)$ with $\tB^\imath_\tau$.

Since $\varphi_\bullet=\varepsilon_B \otimes \varepsilon_B$, \eqref{eq:(bI,tau)twistcompat} turns into
\begin{align*}
    \chi(xy)=&\sum \chi(x_{(2)}) \chi(y_{(2)}) \varphi_B(\tau(x_{(3)}),y_{(1)}) \varepsilon_B(x_{(1)}) \varepsilon_B(\tau(y_{(3)}))\\
    =&\sum \chi(x_{(1)}) \chi(y_{(2)}) \varphi_B(\tau(x_{(2)}),y_{(1)}).
\end{align*}
Therefore the $(\varnothing,\tau)$-twisted compatibility is exactly $\tau$-twisted compatibility defined in \cite[Definition 2.9]{CLPRW}. Theorem \ref{thm:Serrevanish}, Theorem \ref{thm:embedding} and Proposition \ref{prop:1-1charandtwistcompat} together provide the following corollary. 
\begin{corollary} {\rm(cf. \cite[Lemma 4.2, Theorem 4.4]{CLPRW})}
    \label{coro:thm4.4 in CLPRW}
    Suppose $\wI=\I$. Then there exist a $\tau$-twisted compatible map $\chi: \tB \rightarrow \Q(v^{\frac{1}{2}})$ and an algebra isomorphism $\widetilde{\Phi}^\imath:\tB^\imath_\tau \rightarrow \tU^\imath$, such that for any $i \in \I$,
    \begin{gather*}
        \chi(1)=1, \quad \chi(t_i)=v^{(\alpha_i,\alpha_{\tau i})}, \quad \chi(\vartheta_i) =0; \\
        \widetilde{\Phi}^\imath(\vartheta_i)=B_i, \quad \widetilde{\Phi}^\imath(t_i)=h_i.
    \end{gather*}
\end{corollary}

\begin{proof}
    Recall the operator $\scrT$ given in Subsection \ref{subsec:twistcompatmap}. We only need to take $\chi=\scrT \Gamma_\bullet$.
\end{proof}

\begin{remark}
    Let $\wI=\varnothing$. Then we have $\varphi_\bullet=\varphi_B,  \calL_\bullet=\widetilde{\calL}_\bullet=\check{\calL}_\bullet=\bbtU_\bullet=\tU=\Br, \kap=\varepsilon_{\tU}\otimes\varepsilon_{\tU}, \calR_\bullet^\pm=\Q(v^{\frac{1}{2}}), \eta=\check{\jmath}=\id_{\tU}, \delt=\Delta$, and $x \star y=xy,$ for $x,y \in \Br.$
Hence $\Bi=\tU=\tU^\imath$.
\end{remark}

\subsection{Example on the diagonal type}
\label{subsec:diagonal type}

Let $\I^\diamond$ be a copy of $\I$, $\I^\Delta=\I \sqcup \I^\diamond$ and $\swap$ be an involution of $\I^\Delta$, such that
\[ \swap(i)=i^\diamond, \quad \swap(i^\diamond)=i. \]
Then $(\I^\Delta,\swap)$ is a special case of quasi-split type, called diagonal type. \cite[Example 3.11]{CLPRW} shows that the universal quantum group associated to the diagonal type is $\tU \otimes \tU$, and the iquantum group $(\tU \otimes \tU)^\imath$ is generated by
\[
\widetilde{\mathfrak h}_i^{\pm1},
\quad
(\widetilde{\mathfrak h}'_i)^{\pm1}, 
\quad \calB_i:=F_i+E_{i^\diamond}K'_i, \quad \calB_{i^\diamond}:=F_{i^\diamond}+E_iK'_{i^\diamond},
\]
where $\widetilde{\fh}_i:=K_{i^\diamond} K'_{i},\  \widetilde{\fh}_i':=K_{i} K'_{i^\diamond}$. Here and below we drop the tensor product notation. Moreover, there exists a $\Q(v^{\frac{1}{2}})$-algebra isomorphism $\widetilde{\phi}:\tU \rightarrow (\tU \otimes \tU)^\imath$ such that
\[ \widetilde{\phi}(E_i)=\calB_i, \quad \widetilde{\phi}(F_i)=\calB_{i^\diamond}, \quad \widetilde{\phi}(K_i)=\widetilde{\fh}_i, \quad \widetilde{\phi}(K'_i)=\widetilde{\fh}'_i. \]

The Borel Hopf algebra of diagonal type is $\tB^\Delta=\tB \otimes \tB$, and the Hopf pairing is
\[ \varphi_B^\Delta(a \otimes b,c \otimes d)=\varphi_B(a,c) \varphi_B(b,d), \quad \forall a,b,c,d \in \tB. \]
Then the twisted product on $\tB^\Delta$ is
\begin{align*}
    (a \otimes b) \star (c \otimes d)=& \sum (a_{(2)} \otimes b_{(2)}) (c_{(1)} \otimes d_{(1)}) \varphi_B^\Delta(\swap (c_{(2)} \otimes d_{(2)}), a_{(1)}\otimes b_{(1)} ) \\
    =& \sum  \varphi_B( d_{(2)}, a_{(1)}) \varphi_B(c_{(2)},b_{(1)} ) a_{(2)}c_{(1)} \otimes b_{(2)}d_{(1)},
\end{align*}
which coincides with the multiplication of $(\tB \otimes \tB)^\imath$ constructed in \cite{CLPRW}. We always identify the $\Q(v^{\frac{1}{2}})$-algebra $(\tB^\Delta,\star)$ with $(\tB \otimes \tB)^\imath$. In particular, for any $a,b \in \tB$ we have
\begin{align}
\label{eq:tensorbydiastar}
    a \otimes b= \sum \varphi_B(b_{(2)},S_B^{-1}(a_{(1)})) (a_{(2)} \otimes 1) \star (1 \otimes b_{(1)}).
\end{align}
Corollary \ref{coro:thm4.4 in CLPRW} gives an algebra isomorphism
\[ \widetilde{\Phi}_\Delta^\imath: (\tB \otimes \tB)^\imath \rightarrow (\tU \otimes \tU)^\imath. \]
Therefore we have an algebra isomorphism  
\begin{align}
\begin{split}
\tPhi \stackrel{\text{def}}{=}(\widetilde{\Phi}_\Delta^\imath)^{-1}\widetilde{\phi}& :\tU \longrightarrow (\tB \otimes \tB)^\imath,
\\
   & K_i  \mapsto t_i, \quad K_{i}' \mapsto t_{i}', \quad E_i \mapsto \vartheta_i, \quad F_i \mapsto \vartheta_{i^\diamond}.
\end{split}
    \label{eq:tUbydiaihopf}
\end{align}

Since $\tU$ is a Hopf algebra, $\tPhi$ induces a Hopf algebra structure on $(\tB \otimes \tB)^\imath$, which coincides with the construction in \cite[\S 2.2, 4.1]{CLPRW}. Recall the algebra embeddings $(\cdot)^\pm :\tB \rightarrow \tU$ given by \eqref{eq:Borelembedding}. It is clear that $\tB \otimes 1$ and $1 \otimes \tB$ are subalgebras of $(\tB \otimes \tB)^\imath$. Therefore
\[ \tPhi(a^+)=a \otimes 1, \quad \tPhi(a^-)=1 \otimes a, \quad \forall a \in \tB. \]
Thus one has that
\begin{align}
    \tPhi^{-1}(a \otimes b)=\sum \varphi_B(b_{(2)},S_B^{-1}(a_{(1)})) (a_{(2)})^+ (b_{(1)})^-, \quad \forall a ,b \in \tB.
    \label{eq:pminvtPhi}
\end{align}
Let $\Delta^\imath, \varepsilon^\imath$ and $S^\imath$ be the comultiplication, counit and antipode on $(\tB \otimes \tB)^\imath$ induced by $\tPhi$. Then by \eqref{eq:pminvtPhi} we have that
\begin{align*}
    \Delta^\imath(a \otimes b)
   =& \sum \varphi_B(b_{(2)},S_B^{-1}(a_{(1)})) (\tPhi \otimes \tPhi) \Delta_{\tU} ( (a_{(2)})^+ ( b_{(1)})^- ) \\
    =& \sum \varphi_B(b_{(3)},S_B^{-1}(a_{(1)})) (\tPhi \otimes \tPhi) ( (a_{(2)})^+ (b_{(2)})^- \otimes (a_{(3)})^+ ( b_{(1)})^-) \\
    =& \sum \varphi_B(b_{(3)},S_B^{-1}(a_{(1)})) ( (a_{(2)} \otimes 1) \star (1 \otimes b_{(2)})) \otimes ((a_{(3)} \otimes 1) \star (1 \otimes b_{(1)})) \\
    =& \sum \varphi_B(b_{(5)},S_B^{-1}(a_{(1)})) \varphi_B(b_{(4)},a_{(2)}) \varphi_B(b_{(2)},a_{(4)}) ( a_{(3)} \otimes b_{(3)}) \otimes (a_{(5)} \otimes b_{(1)})\\
    =& \sum \varphi_B(b_{(2)},a_{(2)}) ( a_{(1)} \otimes b_{(3)}) \otimes (a_{(3)} \otimes b_{(1)}).
\end{align*}
The $\varepsilon^\imath$ and $S^\imath$ can be computed in the same way, such that
\begin{align*}
    & \varepsilon^\imath(a \otimes b)=\varphi_B(a ,S_B^{-1}(b)), \quad S^\imath(a \otimes b)= S_B(a) \otimes S_B^{-1}(b).
\end{align*}
Hence $\tPhi$ induces the Hopf structure of $(\tB \otimes \tB)^\imath$ defined in \cite[Proposition 2.7]{CLPRW}.

Recall the embedding $\xi_\bullet^\imath: \tB^\imath_\tau \rightarrow \tU$ given by Lemma \ref{lem:evaluation}. This gives an algebra embedding $ \xi_\tau^\imath=: \tPhi \xi_\bullet^\imath: \tB^\imath_\tau \rightarrow (\tB \otimes \tB)^\imath$, such that
\begin{align*}
    \xi_\tau^\imath(a)
    =&\ \tPhi \xi_\bullet^\imath(a) \\
    =& \sum \Gamma_\bullet(a_{(2)}) \tPhi (\tau(a_{(3)})^+ (a_{(1)})^-)\\
    =& \sum \Gamma_\bullet(a_{(2)})  (\tau(a_{(3)}) \otimes 1 ) \star (1 \otimes a_{(1)}) \\
    =& \sum \Gamma_\bullet(a_{(3)}) \varphi_B(a_{(2)},\tau(a_{(4)})) \tau(a_{(5)}) \otimes a_{(1)} \\
    =& \sum \chi(a_{(4)}) \varphi_B(\tau(a_{(5)}),S_B^{-1}(a_{(3)})) \varphi_B(a_{(2)},\tau(a_{(6)})) \tau(a_{(7)}) \otimes a_{(1)} \\
    =& \sum \chi(a_{(2)}) \tau(a_{(3)}) \otimes a_{(1)},
\end{align*}
which is exactly the embedding given by \cite[Proposition 2.10, Lemma 4.3]{CLPRW}. Finally, a routine verification shows that $(\id \otimes \tPhi) \delta: \tB^\imath_\tau \rightarrow \tB^\imath_\tau \otimes (\tB \otimes \tB)^\imath$ is the right $(\tB \otimes \tB)^\imath$-coaction $\Psi$ occurring in \cite[Proposition 2.11]{CLPRW}.

%
\section{Dual canonical bases for $\mathrm i$quantum groups}
\label{sec:DCB}

Throughout this section, we assume that the quantum groups are of finite type. We shall construct the dual canonical basis for iquantum groups of arbitrary finite type.

\subsection{Integral forms on $\tU$ and $\bbtU_\bullet$}
\label{subsec:tUcaltUintform}

We first recall the dual canonical basis of the Drinfeld double $\tU$ of finite type constructed by \cite{CLPRW26}, which was identified with the double canonical basis constructed earlier in a different approach in \cite{BG17}. Recall the bar-involution $\ov{\phantom{x}}$ on $\tU$ from Lemma~ \ref{lem:QG bar-involution def} and $\vartheta_i=(v_i-v_i^{-1})\theta_i$. 

A canonical basis $\mathbf{C}^{\mathrm{can}}$ of $\ff$ was first constructed by Lusztig \cite{Lus90} in ADE type and then for all finite types \cite{Ka91,Lus93}. Let $\{ b^* \mid b \in \mathbf{C}^{\mathrm{can}} \}$ be the basis dual to $\mathbf{C}^{\mathrm{can}}$ with respect to the bilinear form $\varphi_B$ restricted to $\ff$, i.e. $\varphi_B(b^*,b')=\delta_{b,b'}$, for $b,b' \in \bfC^{\mathrm{can}}$. For any $\alpha=\sum_{i \in \I} n_i \alpha_i \in Q$, define
\[ 
\mathrm{N}(\alpha)=\frac{1}{2} (\alpha,\alpha)-\sum_{i \in \I} d_i n_i \in \Z. 
\]
Let
\[ 
\bfC:=\{ v^{\frac{1}{2}\mathrm{N}(\wt(b))} b^* \mid b \in \bfC^{\mathrm{can}} \}, \qquad \bfC_\bullet:=\bfC \cap \ff_\bullet, 
\]
where $\ff_\bullet=\EuFo{\vartheta_i \mid i \in \bI}$. Recall the embeddings $(\cdot)^\pm:\tB \rightarrow \tU$ from \eqref{eq:Borelembedding} and $\ff \subset \tB$. Then $\ov{b^\pm}=b^\pm$, for $b\in\bfC$. Let $\calA=\Z[v^{\frac{1}{2}},v^{-\frac{1}{2}}]$ and $\intform{\ff}={\rm Span}_{\calA}\bfC$. Then $\intform{\ff}$ is an $\calA$-algebra by \cite[Theorem 14.4.13]{Lus93}, and for any $b_1,b_2, c \in \bfC$,
\begin{align}
    b_1 b_2 =\sum_{ b \in \bfC} g_{b_1,b_2}^b b, \quad \Delta_{B}(c)=\sum_{c_1,c_2 \in \bfC} f^c_{c_1,c_2} c_1 t_{\wt(c_2)} \otimes c_2, \quad \varphi_B(b_1,b_2) \in \calA,
    \label{eq:intBroelDCB}\end{align}
where $g^b_{b_1,b_2}, f_{c_1,c_2}^c \in \calA$.

We recall the $\diamond$-action on $\tU$ of $\tU^0$ given by \cite[\S 5.1]{CLPRW26} as follows: for any $i \in \I$ and homogeneous elements $x \in \tU_{-\nu}$, let
\begin{align}
    K_i \diamond x :=v^{\frac{1}{2}(\alpha_i,\nu)} K_i x, \quad K_i' \diamond x := v^{-\frac{1}{2}(\alpha_i,\nu)} K_i' x . \label{eq:QGdiamond}
\end{align}
Recall the algebra isomorphism $\tPhi :\tU \rightarrow (\tB \otimes \tB)^\imath$ from \eqref{eq:tUbydiaihopf}.

\begin{proposition}{\cite[Theorem 4.7]{CLPRW26}}
    For any $b_1,b_2 \in \bfC$, there exists a unique bar-invariant element $C_{b_1,b_2} \in \tU$ such that
    \[ 
    C_{b_1,b_2} \in \tPhi^{-1} (b_1 \otimes b_2) +\sum_{\substack{\alpha,\beta\in Q^+,(\alpha,\beta)\neq (0,0) \\ \alpha+\beta+\wt(b_i')=\wt(b_i)}} v^{-1} \Z[v^{-1}] (K_{\alpha}K'_\beta) \diamond  \tPhi^{-1} (b_1' \otimes b_2'), 
    \]
    where $b_1',b_2' \in \bfC$. Moreover,
    \[ 
    \bfC^{\mathrm{dbl}}:= \{ (K_\alpha K_\beta') \diamond C_{b_1,b_2} \mid \alpha,\beta \in Q, b_1,b_2 \in \bfC \} 
    \]
    is a bar-invariant basis (called dual canonical basis) of $\tU$. In particular, $C_{b,1}=b^+$ and $C_{1,b}=b^-$ for any $b \in \bfC$.
    \label{prop:QGDCB}
\end{proposition}

Let $\intform{\tU}={\rm Span}_{\calA} \bfC^{\mathrm{dbl}}$ be the integral form of $\tU$. Denote $ \intform{\U}^\pm =\intform{\tU} \cap \U^\pm={\rm Span}_{\calA} \bfC^\pm$ and $ \intform{\tU}^0 =\intform{\tU} \cap \tU^0$. It follows from \cite[Lemma 4.2]{CLPRW26} that $\intform{\tU}, \intform{\U}^\pm$ and $\intform{\tU}^0$ are $\calA$-algebras, and as usual the multiplication provides a triangular decomposition
\begin{align}
    \intform{\tU} \cong \intform{\U}^+ \otimes \intform{\tU}^0 \otimes \intform{\U}^-.
    \label{eq:intQGtriangular}
\end{align}
Recall $\tU=(\bbtU_\bullet)_{\kappa_\bullet}$ from \eqref{eq:doubles} and the coalgebra isomorphism $\jmath: \tU \rightarrow  \bbtU_\bullet$ from \eqref{eq:carrier}. Denote $\intform{\bbtU}_\bullet:=\jmath (\intform{\tU})$.

\begin{proposition}
    (1) The comultiplication $\Delta$ and antipode $S$ on $\tU$ preserve the integral form $\intform{\tU}$. Therefore $\intform{\tU}$ is a Hopf $\calA$-algebra.

    (2) $\kappa_\bullet^{\pm 1} (\intform{\tU}, \intform{\tU}) \subseteq \calA$.

    (3) $\intform{\bbtU}_\bullet$ is also a Hopf $\calA$-algebra, and there is a triangular decomposition
    \begin{align}
        \intform{\bbtU}_\bullet \cong \intform{\bbU}_\bullet^+ \otimes \intform{\bbtU}_\bullet^0 \otimes \intform{\bbU}^-_\bullet,
        \label{eq:intcaltUtriangular}
    \end{align}
    where $\intform{\bbU}_\bullet^\pm = \intform{\bbtU}_\bullet \cap \bbU_\bullet^\pm=\jmath(\intform{\U}^\pm), \intform{\bbtU}_\bullet^0= \intform{\bbtU}_\bullet \cap \bbtU_\bullet^0=\jmath(\intform{\tU}^0)$.
    \label{prop:inttUcaltU}
\end{proposition}

\begin{proof}
    (1) Since $(\cdot)^\pm$ defined by \eqref{eq:Borelembedding} are comultiplicative and anti-comultiplicative respectively, \eqref{eq:intBroelDCB} shows that for any $b,c \in \bfC$,
    \[ 
    \Delta(b^+)=\sum_{b',b'' \in \bfC} f^b_{b_1,b_2} b_1^+ K_{\wt(b_2)} \otimes b_2^+, \quad
    \Delta(c^-)= \sum_{c_1,c_2 \in \bfC} f^c_{c_1,c_2} c_2^-  \otimes c_1^- K'_{\wt(c_2)} . 
    \] 
    Then the decomposition \eqref{eq:intQGtriangular} shows that the comultiplication $\Delta$ preserves the integral form $\intform{\tU}$, since $\intform{\tU}$ is an $\calA$-algebra. Recall the anti-involution $\sigma$ defined by Lemma \ref{lem:QG bar-involution def}. One checks that for any $\mu=\sum_{i \in I} n_i \alpha_i \in Q^+ $ and $x \in \U^+_{\mu}, y \in \U^-_{-\mu}$,
    \begin{align*}
        S(x)=(-1)^{\sum_{i \in \I} n_i } v^{\mathrm{N}(\mu)} K_{\mu}^{-1} \sigma(x), \quad
        S(y)=(-1)^{\sum_{i \in \I} n_i } v^{-\mathrm{N}(\mu)} \sigma(y)(K'_{\mu})^{-1}.
    \end{align*}
    Thanks to \cite[Corollary 5.9]{CLPRW26}, we have $\sigma(\bfC^{\dbl})=\bfC^{\dbl}$. Therefore $S(\intform{\U}^\pm) \subseteq \intform{\tU}$ and $S(\intform{\tU}) \subseteq \intform{\tU}$.

    (2) Let $\intform{\tB}$ be the free $\calA$-submodule of $\tB$ generated by $\{ b t_\lambda \mid b \in \bfC, \lambda \in Q \}$. 
    Then $(\intform{\tB})^+ \subseteq \intform{\U}^+\! \intform{\tU}^0$ and $S_B, S_B^{-1}$ preserve $\intform{\tB}$. Since the Hopf projection $p_\bullet^\flat: \tB \rightarrow \tB_\bullet^\flat$ from \eqref{proj:flat} is actually a weight projection, we have $p_\bullet^\flat(\intform{\tB}) \subseteq \intform{\tB}$. Therefore by \eqref{eq:intBroelDCB} we have 
    $\varphi_B(\intform{\tB},\intform{\tB}) \subseteq \calA$ and $\varphi_\bullet(\intform{\tB},\intform{\tB}) \subseteq \calA.$
    The desired result follows from \eqref{eq:kappaexplicit}--\eqref{eq:invkappaexplicit} and the equality $\intform{\tU}=\intform{\tB}\otimes\intform{\tB}$.
    
    (3) It is clear that $\Delta_\bullet$ preserves the integral form $\intform{\bbtU}_\bullet$, since $\jmath$ is a coalgebra isomorphism. Recall that $\bbtU_\bullet=\tU_{\kappa_\bullet^{-1}}$. We have (by omitting $\jmath$ and $\jmath^{-1}$ for the sake of simplicity)
    \begin{align*}
        & x \cdot_\bullet y=\sum \kappa_\bullet^{-1} (x_{(1)},y_{(1)}) x_{(2)} y_{(2)} \kappa_\bullet(x_{(3)},y_{(3)}),\\
        & S_\bullet(x)=\sum \kappa_\bullet^{-1}(x_{(1)},S(x_{(2)})) S(x_{(3)}) \kappa_\bullet(S(x_{(4)}),x_{(5)}).
    \end{align*}
    Thus $\intform{\bbtU}_\bullet$ is a Hopf algebra over $\calA$ by (1) and (2).
\end{proof}

\subsection{Integral form on $\tUi$}
\label{subsec:iqgintform}

Recall that the subalgebra $P_\bullet^-$ from \eqref{eq:parabolics} and the $\N$-graded algebra $\Br=P_\bullet^- \otimes \Q(v^{\frac{1}{2}})[t_i^{\pm 1} \mid i \in \wI]$ from \eqref{eq:rawsource}. Let $\intform{P}_\bullet^-= \intform{\tU} \cap P_\bullet^-$ and $\ABr=\sum_{\lambda \in Q_\circ} \intform{P}_\bullet^- t_\lambda $. Then
\[ 
\ABr=\bigoplus_{\substack{\lambda \in Q_\circ, \\b \in P_\bullet^- \cap \bfC^\dbl } } \calA b t_\lambda. 
\]
Clearly $\ABr=\oplus_{n\in\N} \intform{\check{\mathbb P}}^-_{\bullet,n}$ is an $\N$-graded $\calA$-algebra with $\intform{\check{\mathbb P}}^-_{\bullet,n}:=\ABr \cap \check{\mathbb P}^-_{\bullet,n}$, and $\check{\iota}(\ABr)=\intform{\calcP}_\bullet^-:= \intform{\bbtU}_\bullet \cap \calcP_\bullet^-$. We define integral forms $\intform{\check{\calL}}_\bullet, \intform{\calR}^-_\bullet$ similarly. Then by \eqref{eq:intcaltUtriangular} we have
\[ 
\intform{\calcP}_\bullet^- \cong \intform{\check{\calL}}_\bullet \otimes \intform{\calR}_\bullet^-. 
\]

Recall the homomorphisms $\eta: \calcP_\bullet^- \rightarrow \caltP_\bullet^+$ from Proposition \ref{prop:eta} and $\check{\jmath}:\Br \rightarrow \bbtU_\bullet$ from Proposition \ref{prop:j}.
\begin{lemma}
    \label{lem:intsec3maps}
    The homomorphisms $\eta$ and $\check{\jmath}$ preserve the integral forms, i.e., 
    \[ \eta(\intform{\calcP}_\bullet^-) \subseteq \intform{\bbtU}_\bullet, \qquad \check{\jmath}(\ABr) = \intform{\bbtU}_\bullet \cap \check{\jmath}(\Br).  \]
\end{lemma}

\begin{proof}
    Recall that $\tT_{w_\bullet}(\bfC^\dbl)=\bfC^\dbl=\omega(\bfC^\dbl)$ from \cite[Corollaries 5.7, 5.8]{CLPRW26}. Then by \eqref{eq:Theta}, \eqref{eq:etadef} and Proposition \ref{prop:inttUcaltU} we have that $\eta(\intform{\calcP}_\bullet^-) \subseteq \intform{\bbtU}_\bullet$.
    
    For the second statement, we first prove $\check{\jmath}(\ABr) \subseteq \intform{\bbtU}_\bullet$. By the definition of $\check{\jmath}$, it remains to prove that the comultiplication $\underline{\Delta}_{\calR_\bullet^-}$ preserves the integral form $\intform{\calR}_\bullet^-$. Indeed, because $\pi_\bullet^-:\caltP_\bullet^- \rightarrow \widetilde{\calL}_\bullet$ is actually a weight projection, the map $\Pi_{\calR_\bullet^-}$ from \eqref{eq:negaradPi} sends $\intform{\bbtU}_\bullet \cap \caltP_\bullet^-$ to $\intform{\calR}_\bullet^-$. Then it follows from \eqref{eq:braidcoproduct of A_bullet} that $\check{\jmath}(\ABr) \subseteq \intform{\bbtU}_\bullet$, since $\calR_\bullet^-$ is a right coideal of $\bbtU^0_\bullet \bbU_\bullet^-$.

    Conversely, suppose $y=\check{\jmath}(x) \in \intform{\bbtU}_\bullet$ for $x \in \Br$. It remains to show $x \in \ABr$. To that end, recalling that $\tilde{r} \check{\jmath}=\check{\iota}$, we have that $\check{\iota}(x)=\tilde{r}(y) \in \intform{\bbtU}_\bullet$ by the decomposition \eqref{eq:intcaltUtriangular}. Thanks to $\check{\iota}(\ABr)=\intform{\bbtU}_\bullet \cap \check{\iota}(\Br)$, we have $x \in \ABr$.
\end{proof}

\begin{proposition}
    \label{prop:Biintform}
    \quad
    \begin{enumerate}
        \item We have $\delt (\ABr) \subset \ABr \otimes \intform{\bbtU}_\bullet.$  
    \item $\ABi:=(\ABr,\star)$ is an $\calA$-subalgebra of $\Bi$.
    \end{enumerate}
\end{proposition}

\begin{proof}
    (1) follows from the definition of $\delt$, Proposition \ref{prop:inttUcaltU}(3), and Lemma \ref{lem:intsec3maps}. (2) is a direct result of (1) by \eqref{eq:star} and Proposition \ref{prop:inttUcaltU}(2).
\end{proof}

We refer to $\ABi$ as the integral form of $\Bi$, and $\intform{\tUi}:=\xi_\bullet^\imath (\ABi)$ the integral form of $\tUi$. 

\begin{corollary}
    \label{coro:intcoprod}
    We have
    \begin{align}
        \Delta(\intform{\tUi}) \subseteq \intform{\tUi} \otimes \intform{\tU}.
    \end{align}
\end{corollary}

\begin{proof}
    By \eqref{eq:deformedcoaction} and \eqref{eq:xicomodule}, there is
    \[ \Delta(\intform{\tUi})=\Delta \xi_\bullet^\imath(\ABi)=(\xi_\bullet^\imath \otimes \jmath^{-1}) \check{\delta}(\ABi). \]
    Hence the desired result follows from Proposition \ref{prop:Biintform}.
\end{proof}

Let $w_0$ be the longest element of the Weyl group $W$. For any $i \in \wI$, let $\I_{\bullet,i}=\bI \cup \{ i,\tau i \}$ and $W_{\bullet,i}$ be the parabolic group of $W$ generated by $s_k,$ for $k \in \I_{\bullet,i}$. Following the constructions in \cite{Lus76}, let $w_{\bullet,i}$ be the longest element of $W_{\bullet,i}$ and define $\bfr_i \in W_{\bullet,i}$ such that $w_{\bullet,i}=w_\bullet \bfr_i=\bfr_i w_\bullet$. By definition $\I_{\bullet,i}=\I_{\bullet,\tau i}, W_{\bullet,i}=W_{\bullet,\tau i}$ and $\bfr_i=\bfr_{\tau i}$. Explicit formulas of $\bfr_i$ are illustrated in Table \ref{table:localSatake}; see \cite[Table 1]{WZ23}. 

\begin{table}[htbp]
\caption{Rank 1 Satake diagrams and local datum}
\label{table:localSatake}
\noindent\makebox[\textwidth][c]{%
\resizebox{4.5 in}{!}{%
\begin{tabular}{| c | c | c |}
\hline
Type & Satake diagram & $\mathbf{r}_i$
\\
\hline
\begin{tikzpicture}[baseline=0]
\node at (0, -0.15) {AI$_1$};
\end{tikzpicture}

&	
    \begin{tikzpicture}[baseline=0]
		\node  at (0,0) {$\circ$};
		\node  at (0,-.3) {\small 1};
	\end{tikzpicture}
& $\mathbf{r}_1=s_1$
\\
\hline
\begin{tikzpicture}[baseline=0]
\node at (0, -0.15) {AII$_3$};
\end{tikzpicture}
&
   \begin{tikzpicture}[baseline=0]
		\node at (0,0) {$\bullet$};
		\draw (0.1, 0) to (0.4,0);
		\node  at (0.5,0) {$\circ$};
		\draw (0.6, 0) to (0.9,0);
		\node at (1,0) {$\bullet$};
		\node at (0,-.3) {\small 1};
		\node  at (0.5,-.3) {\small 2};
		\node at (1,-.3) {\small 3};
	\end{tikzpicture}
& $\mathbf{r}_2=s_{2132}$
\\
\hline
\begin{tikzpicture}[baseline=0]
\node at (0, -0.2) {AIII$_{11}$};
\end{tikzpicture}
 &
\begin{tikzpicture}[baseline = 6] 
		\node at (-0.5,0) {$\circ$};
		\node at (0.5,0) {$\circ$};
		\draw[bend left, <->] (-0.5, 0.2) to (0.5, 0.2);
		\node at (-0.5,-0.3) {\small 1};
		\node at (0.5,-0.3) {\small 2};
	\end{tikzpicture}
& $\mathbf{r}_1=s_1 s_2$
\\
\hline
\begin{tikzpicture}[baseline=0]
\node at (0, -0.2) {AIV, n$\geq$2};
\end{tikzpicture}
&
\begin{tikzpicture}	[baseline=6]
		\node at (-0.5,0) {$\circ$};
		\draw[-] (-0.4,0) to (-0.1, 0);
		\node  at (0,0) {$\bullet$};
		\node at (2,0) {$\bullet$};
		\node at (2.5,0) {$\circ$};
		\draw[-] (0.1, 0) to (0.5,0);
		\draw[dashed] (0.5,0) to (1.4,0);
		\draw[-] (1.6,0)  to (1.9,0);
		\draw[-] (2.1,0) to (2.4,0);
		\draw[bend left, <->] (-0.5, 0.2) to (2.5, 0.2);
		\node at (-0.5,-.3) {\small 1};
		\node  at (0,-.3) {\small 2};
		\node at (2.5,-.3) {\small n};
	\end{tikzpicture}
& $\mathbf{r}_1=s_{1 \cdots  n \cdots 1} $
\\
\hline
\begin{tikzpicture}[baseline=0]
\node at (0, -0.2) {BII, n$\ge$ 2};
\end{tikzpicture} &
    	\begin{tikzpicture}[baseline=0, scale=1.5]
		\node at (1.05,0) {$\circ$};
		\node at (1.5,0) {$\bullet$};
		\draw[-] (1.1,0)  to (1.4,0);
		\draw[-] (1.4,0) to (1.9, 0);
		\draw[dashed] (1.9,0) to (2.7,0);
		\draw[-] (2.7,0) to (2.9, 0);
		\node at (3,0) {$\bullet$};
		\draw[-implies, double equal sign distance]  (3.05, 0) to (3.55, 0);
		\node at (3.6,0) {$\bullet$};
		\node at (1,-.2) {\small 1};
		\node at (1.5,-.2) {\small 2};
		\node at (3.6,-.2) {\small n};
	\end{tikzpicture}	
& $ \mathbf{r}_1=s_{1\cdots n \cdots 1}$
\\
\hline
\begin{tikzpicture}[baseline=0]
\node at (0, -0.15) {CII, n$\ge$3};
\end{tikzpicture}
&
		\begin{tikzpicture}[baseline=6]
		\draw (0.6, 0.15) to (0.9, 0.15);
		\node  at (0.5,0.15) {$\bullet$};
		\node at (1,0.15) {$\circ$};
		\node at (1.5,0.15) {$\bullet$};
		\draw[-] (1.1,0.15)  to (1.4,0.15);
		\draw[-] (1.4,0.15) to (1.9, 0.15);
		\draw (1.9, 0.15) to (2.1, 0.15);
		\draw[dashed] (2.1,0.15) to (2.7,0.15);
		\draw[-] (2.7,0.15) to (2.9, 0.15);
		\node at (3,0.15) {$\bullet$};
		\draw[implies-, double equal sign distance]  (3.1, 0.15) to (3.7, 0.15);
		\node at (3.8,0.15) {$\bullet$};
		\node  at (0.5,-0.15) {\small 1};
		\node at (1,-0.15) {\small 2};
		\node at (3.8,-0.15) {\small n};
	\end{tikzpicture}
&	$\mathbf{r}_2=s_{2\cdots n\cdots 2 1 2\cdots n\cdots 2} $	
\\
\hline
\begin{tikzpicture}[baseline=0]
\node at (0, -0.05) {DII, n$\ge$4};
\end{tikzpicture}&
	\begin{tikzpicture}[baseline=0]
		\node at (1,0) {$\circ$};
		\node at (1.5,0) {$\bullet$};
		\draw[-] (1.1,0)  to (1.4,0);
		\draw[-] (1.4,0) to (1.9, 0);
		\draw[dashed] (1.9,0) to (2.7,0);
		\draw[-] (2.7,0) to (2.9, 0);
		\node at (3,0) {$\bullet$};
		\node at (3.5, 0.4) {$\bullet$};
		\node at (3.5, -0.4) {$\bullet$};
		\draw (3.05, 0.05) to (3.4, 0.39);
		\draw (3.05, -0.05) to (3.4, -0.39);
		\node at (1,-.3) {\small 1};
		\node at (1.5,-.3) {\small 2};
		\node at (3.6, 0.25) {\small n-1};
		\node at (3.5, -0.6) {\small n};
	\end{tikzpicture}		
&
\begin{tikzpicture}[baseline=0]
\node at (0, 0.15) { $\mathbf{r}_1=$};
\node at (0, -0.35) { $ s_{1 \cdots n-2 \cdot n-1 \cdot n \cdot n-2  \cdots 1}$};
\end{tikzpicture}
\\
\hline
\begin{tikzpicture}[baseline=0]
\node at (0, -0.2) {FII};
\end{tikzpicture}
&
\begin{tikzpicture}[baseline=0][scale=1.5]
	\node at (0,0) {$\bullet$};
	\draw (0.1, 0) to (0.4,0);
	\node at (0.5,0) {$\bullet$};
	\draw[-implies, double equal sign distance]  (0.6, 0) to (1.2,0);
	\node at (1.3,0) {$\bullet$};
	\draw (1.4, 0) to (1.7,0);
	\node at (1.8,0) {$\circ$};
	\node at (0,-.3) {\small 1};
	\node at (0.5,-.3) {\small 2};
	\node at (1.3,-.3) {\small 3};
	\node at (1.8,-.3) {\small 4};
\end{tikzpicture}
& $\mathbf{r}_4=s_{432312343231234}$
\\
\hline
\end{tabular}%
}%
}%
\end{table}

The relative Weyl group associated to the Satake data $(\I=\bI \sqcup \wI,\tau )$ is the subgroup $W^\circ$ of $W$ generated by $\bfr_i, i \in \wI$. This is a Coxeter group. Recall the involution $\theta:=-w_\bullet\tau=-\tau w_\bullet$ of $Q$, and denote $W^\theta=\{ w \in W  \mid w \theta=\theta w \}$. It is well known that both $W_\bullet$ and $W^\circ$ are subgroups of $W^\theta$, and
\[ 
W_\bullet \rtimes W^\circ = W^\theta. 
\]
Denote by $w_{\circ}$ the longest element of $W^\circ$, then $w_0=w_\bullet w_\circ =w_\circ w_\bullet$. Take reduced expressions
\[ 
w_\bullet=s_{j_1} \cdots s_{j_{N_\bullet}}, 
\quad w_\circ=\bfr_{l_1} \cdots \bfr_{l_{N_\circ}}. 
\]
Let $\bfi=(i_1,\dots,i_N)$ be the sequence constructed from $(j_1,\dots,j_{N_\bullet},l_1,\dots,l_{N_\circ})$ by replacing $l_t$ by $(z_1,\dots,z_p)$ if we have the reduced expressions $\bfr_{l_t}=s_{z_1} \cdots s_{z_p}$ for $1 \le t \le N_\circ$.  It is known that $w_0=s_{i_1} \cdots s_{i_N}$ is a reduced expression.

Define
\[ \beta_{\bfi,k}=s_{i_1} \cdots s_{i_{k-1}}(\alpha_{i_k}), \qquad F_{\bfi,k}:=\tT_{i_1} \cdots \tT_{i_{k-1}}(F_{i_k}), \quad \forall 1 \le k \le N. \]
Then $\{ \beta_{\bfi,1}\dots,\beta_{\bfi,N} \}$ is the set of positive roots. For any $\bfa=(a_1,\dots,a_N) \in \N^N$, we set
\begin{align} \label{PBW}
F_{\bfi,\bfa}:=\prod_{k=1}^N F_{\bfi,k}^{a_k}. 
\end{align}

\begin{lemma}
\label{lem:divposideg}
For every $\nu\in Q^+\setminus\{0\}$, we have
\begin{equation}
\varphi_B\bigl(
    \intform{\tB}_\nu, \intform{\tB}_\nu
\bigr)
\subseteq (v-v^{-1})\calA.
\label{eq:div_BB}
\end{equation}
Consequently, for every
$\gamma\in Q_\circ^+\setminus\{0\}$, we have
\begin{equation}
\kappa_\bullet^{-1}\bigl(
    (\intform{\bbtU}_\bullet)_{0,\gamma},
    (\intform{\bbtU}_\bullet)_{\gamma,0}
\bigr)
\subseteq (v-v^{-1})\calA.
\label{eq:div-kappa}
\end{equation}
\end{lemma}

\begin{proof}
Let $\intform{\ff}^{\mathrm{can}} 
=\operatorname{Span}_{\calA} \bfC^{\mathrm{can}}$ be Lusztig's divided-power integral form, with the standard
generators $\theta_i=(v_i-v_i^{-1})^{-1}\vartheta_i.$ Since $\intform{\ff}$ is spanned by unit multiples of the basis dual to $\bfC^{\mathrm{can}}$, we have
\begin{equation}
\varphi_B\bigl(
    \intform{\ff}, \intform{\ff}^{\mathrm{can}}
\bigr)\subseteq\calA.
\label{eq:ffA}
\end{equation}
A standard (dual) PBW basis argument shows that
\begin{equation}
\intform{\ff}_\nu
\subseteq
(v-v^{-1}) \intform{\ff}^{\mathrm{can}}_\nu,
\qquad \nu\in Q^+\setminus\{0\}.
\label{eq:div-ff}
\end{equation}
Indeed, up to units of $\calA$, the dual PBW basis consists of ordered monomials in $(v^{(\beta,\beta)/2}-v^{-(\beta,\beta)/2})e_\beta$, where $e_\beta$ are Lusztig's integral PBW root vectors, so every monomial of weight $\nu\ne0$ belongs to $(v-v^{-1})\intform{\ff}^{\mathrm{can}}_\nu$; see~\cite[\S4.2]{CLPRW26}.

Combining \eqref{eq:ffA} and \eqref{eq:div-ff}, we obtain $\varphi_B\bigl(  \intform{\ff}_\nu, \intform{\ff}_\nu
\bigr)\subseteq(v-v^{-1})\calA$, for $\nu\ne0.$ 
This implies \eqref{eq:div_BB} since adjoining toral factors only multiplies the Hopf pairing $\varphi_B$ by a unit of $\calA$. 

We now prove \eqref{eq:div-kappa}.
Using the ordered tensor realization of
$\intform{\bbtU}_\bullet$, it suffices to consider
$a\otimes b$ and $c\otimes d$, where
$a,b,c,d\in\intform{\tB}$ are homogeneous:
$p_\circ\deg(a)=p_\circ\deg(d)=0$ and $p_\circ\deg(b)=p_\circ\deg(c)=\gamma.$ By \eqref{eq:invkappaexplicit},
\[
\kappa_\bullet^{-1}(a\otimes b,c\otimes d)
=
\varepsilon_B(a)\varepsilon_B(d)
\sum
\varphi_\bullet(c_{(1)},S_B^{-1}(b_{(2)}))
\varphi_B(c_{(2)},b_{(1)}).
\]
Expand the coproducts into homogeneous integral tensors.
Since $\varphi_\bullet$ factors through the projection
$p_\bullet^\flat$ in both arguments, a nonzero summand
must satisfy $p_\circ\deg(c_{(1)})
=p_\circ\deg(b_{(2)})=0.$ Consequently,
$p_\circ\deg(c_{(2)})= p_\circ\deg(b_{(1)})=\gamma\ne0.$ If the second pairing is nonzero, its two arguments have the same nonzero root degree. Hence
it follows by \eqref{eq:div_BB} that $\varphi_B(c_{(2)},b_{(1)})
\in(v-v^{-1})\calA$, whence \eqref{eq:div-kappa}. 
\end{proof}

Recall the character $\Gamma_\bullet: \Bi \rightarrow \Q(v^{\frac{1}{2}})$ from Theorem \ref{thm:Serrevanish}.

\begin{proposition}
    \label{prop:intGamma}
    We have $\Gamma_\bullet(x) \in \calA$, for any $x \in \ABi$.
\end{proposition}

\begin{proof}
    Note that $\ABi$ is an $\N$-filtered $\calA$-algebra with $F_n \ABi=\ABi \cap F_n \Bi$. We shall proceed by induction on $n$ to prove that $\Gamma_\bullet(F_n \ABi) \subseteq \calA$, for $n\ge 0$. Clearly, $\Gamma_\bullet(F_0 \ABi) \subseteq \calA$. 

    Let $n\ge 1$. To that end, a main step is to prove the following
    \medskip
    
    Claim ($\star$). We have $\Gamma_\bullet(F_{\bfi,k}) \in \calA$ for any $F_{\bfi,k} \in \intform{\U^-} \cap F_n\ABi$.
    \medskip
    
    If $\Gamma_\bullet(F_{\bfi,k})=0$, there is nothing to prove. Now suppose $\Gamma_\bullet(F_{\bfi,k}) \neq 0$. Since $F_{\bfi,k} \in \U^-_{-\beta_{\bfi,k}}$, we have
    \[ K'_b \star F_{\bfi,k}=v^{(\alpha_b, \beta_{\bfi,k})} F_{\bfi,k} \star K'_b, \quad t_\lambda \star F_{\bfi,k} =v^{(\lambda-\tau \lambda,\beta_{\bfi,k})} F_{\bfi,k} \star t_\lambda. \]
    Hence $\Gamma_\bullet(F_{\bfi,k}) \neq 0$ requires that
    \begin{align}
        (\alpha_b,\beta_{\bfi,k})=(\alpha_j-\tau \alpha_j,\beta_{\bfi,k})=0, \quad \forall b \in \bI, j \in \wI.
        \label{eq:nonzeroGammaroot 1}
    \end{align}
    On the other hand, it is clear that $\Br$ is a $Q_\circ$-graded algebra with weights given by
    \[ \deg(F_i)=\alpha_i, \quad \deg(l)=\deg(t_i)=0, \quad \forall i \in \wI, l \in L_\bullet. \]
    Write $\Br=\oplus_{\nu \in Q_\circ^+}(\Br)_{\nu}$. 
    
    A $Q^+_\circ \oplus Q^+_\circ$-grading on $\intform{\bbtU}_\bullet$ is inherited from the one on $\bbtU_\bullet$ given by \eqref{eq:caltUwQwQgrading} with $(\intform{\bbtU}_\bullet)_{\lambda,\mu}=\intform{\bbtU}_\bullet \cap (\bbtU_\bullet)_{\lambda,\mu}$. Hence for $a \in (\intform{\bbtU}_\bullet)_{\lambda,\mu}$ and $b \in (\intform{\bbtU}_\bullet)_{\lambda',\mu'}$, 
    we have $\kappa_\bullet^{-1}\left( a,b\right) \neq 0$
    only if $\lambda=\mu'=0$ and $\mu=\lambda'$. Moreover, when $\lambda=\mu'=0$ and
$\mu=\lambda'\ne0$, by Lemma
\ref{lem:divposideg} we have $\kappa_\bullet^{-1}(a,b)\in(v-v^{-1})\calA.$ Thus every contribution to $x\star y$ with nonzero matched white degree has a coefficient divisible by $v-v^{-1}$. The contribution with matched white degree zero is $x\od y$, by Proposition \ref{prop:filtered}. Now by
    \eqref{eq:deltagen} and Proposition \ref{prop:Biintform} we have 
    \[ \delt((\ABr)_{\nu}) \subseteq \bigoplus_{\substack{\alpha,\beta,\gamma \in Q^+_\circ \\ \alpha+\tau \beta+\gamma=\nu}} (\ABr)_{\alpha} \otimes (\intform{\bbtU}_\bullet)_{\beta,\gamma}.\]
    Thus for $x \in (\ABr)_\nu$ and $y \in (\ABr)_{\nu'}$,
    \begin{align}
        x \star y \in x \od y+(v-v^{-1}) \bigoplus_{\substack{\alpha \neq 0 \in Q_\circ^+ \\ \nu-\alpha,\nu'-\tau \alpha \in Q_\circ^+ }} (\ABr)_{\nu+\nu'-\alpha-\tau \alpha}.
        \label{eq:topstarrefine}
    \end{align}
    This shows that $\Bi$ is a $\Lambda:=Q / Q_\tau$-graded algebra with weights given by
    \[ \wt_\Lambda(F_i)=[\alpha_i], \qquad \wt_{\Lambda}(l)=\wt_\Lambda(t_i)=0, \quad \forall i \in \wI, l \in L_\bullet, \]
    where $Q_\tau= Q_\bullet+ \sum_{i \in \wI} \Z (\alpha_i+\tau \alpha_i)$ and $[\nu]$ is the coset of $\nu \in Q$ in $\Lambda$. Denote $\Bi=\oplus_{[\nu] \in \Lambda} (\Bi)_{[\nu]}$. Then $\Gamma_\bullet((\Bi)_{[\nu]}) \neq 0$ only if $\nu \in Q_\tau$. In particular,
    \begin{align}
         \beta_{\bfi,k} \in Q_\tau.
        \label{eq:nonzeroGammaroot 2}
    \end{align}

    Since $\lambda+\tau \lambda=(\lambda+w_\bullet \tau \lambda)+(\tau \lambda - w_\bullet \tau \lambda)$ for any $\lambda \in Q_\circ$, we have $Q_\tau=Q_\bullet +(\id- \theta)Q_\circ$. Hence $\bfr_{i}(Q_\tau)=Q_\tau=w_\bullet(Q_\tau)$. We also have $\bfr_i(Q_\bullet)=Q_\bullet=w_\bullet(Q_\bullet)$. The construction of the sequence $\bfi=(i_1,\dots,i_N)$ shows that 
    \[ \beta_{\bfi,k}=w_\bullet \bfr_{l_1} \cdots \bfr_{l_{t-1}} s_{z_1} \cdots s_{z_{u-1}}(\alpha_{z_u}) \]
    for some $1 \le t \le N_\circ$ and $1 \le u \le p$, where $\bfr_{l_t}=s_{z_1} \cdots s_{z_p}$ is the reduced expression. Denote $\bfr=w_\bullet \bfr_{l_1} \cdots \bfr_{l_{t-1}}, \bfs=s_{z_1} \cdots s_{z_{u-1}}$ and $\beta_0= \bfs(\alpha_{z_u})$. Then \eqref{eq:nonzeroGammaroot 1} and \eqref{eq:nonzeroGammaroot 2} show that for any $b\in \bI$,
    \begin{align}
        (\alpha_b, \beta_0)=0, \quad \beta_0 \in Q_\tau.
        \label{eq:nonzeroGammaroot 3}
    \end{align}
    The formula \eqref{eq:nonzeroGammaroot 3} implies that the rank 1 Satake diagram of $\I_{\bullet,i_{l_t}}$ must be one of following three types listed in Table \ref{table:localSatake}.

    (i) \underline{Type AIV.} The only possible choice of $(\bfs,\alpha_{z_u},\beta_0)$ is
    \[ \bfs=s_{1 \cdots n-1}, \quad \alpha_{z_u}=\alpha_{n}, \quad \beta_0=\alpha_1+\cdots+\alpha_n. \]

    (ii) \underline{Type CII.} The only possible choice of $(\bfs,\alpha_{z_u},\beta_0)$ is
    \[ \bfs=s_{2 \cdots n \cdots 2}, \quad \alpha_{z_u}=\alpha_1, \quad \beta_0=\alpha_1+2\alpha_2+\cdots+2\alpha_{n-1}+\alpha_n. \]

    (iii) \underline{Type FII.} The only possible choice of $(\bfs,\alpha_{z_u},\beta_0)$ is
    \[ \bfs=s_{4323123}, \quad \alpha_{z_u}=\alpha_4, \quad \beta_0=\alpha_1+2\alpha_2+3\alpha_3+2\alpha_4. \]
    Let $a=z_{u-1}, b = z_u$ and $\bfs'=\bfs s_{a}$. In all the above three cases we have
    \[ 
    v_a=v_b=v, \quad c_{ab}=c_{ba}=-1, \quad \bfr_{l_t}=\bfs' s_a s_b s_a (\bfs')^{-1}, \quad \beta_0=\bfs'(\alpha_a+\alpha_b). 
    \]
    In all three cases one checks that the identity \eqref{eq:nonzeroGammaroot 3} is not satisfied when $\beta_0$ is replaced by $\beta_a=\bfs'(\alpha_a)$ or $\beta_b=\bfs'(\alpha_b)$. Therefore we have 
    \begin{align} \label{eq:GG}
    \Gamma_\bullet(\tT_{\bfr \bfs'}(F_a))=\Gamma_\bullet(\tT_{\bfr \bfs'}(F_b))=0. \end{align}
   By definition,
    \begin{align*}
        F_{\bfi,k}=&\tT_{\bfr \bfs'} \tT_{a}(F_b) 
        = v^{\frac{1}{2}} (v-v^{-1})^{-1} \left( \tT_{\bfr \bfs'}(F_a)\tT_{\bfr \bfs'}(F_b)-v^{-1}\tT_{\bfr \bfs'}(F_b)\tT_{\bfr \bfs'}(F_a) \right).
    \end{align*}

    Note that $\tT_{\bfr \bfs'} (F_a)\in F_{n_a}\ABi, \tT_{\bfr \bfs'}(F_b) \in F_{n_b}\ABi$ with $n_a<n,n_b<n$ and $n_a+n_b= n$. Then \eqref{eq:topstarrefine} implies that
    \begin{align*}
        & (v-v^{-1})^{-1} \left( \tT_{\bfr \bfs'}(F_a)\tT_{\bfr \bfs'}(F_b)-\tT_{\bfr \bfs'}(F_a) \star \tT_{\bfr \bfs'}(F_b) \right) \in F_{n-1} \ABi,\\
        & (v-v^{-1})^{-1}  \left( \tT_{\bfr \bfs'}(F_b)\tT_{\bfr \bfs'}(F_a)-\tT_{\bfr \bfs'}(F_b) \star \tT_{\bfr \bfs'}(F_a) \right) \in F_{n-1} \ABi.
    \end{align*}
    Therefore we have
    \[ F_{\bfi,k} - v^{\frac{1}{2}} (v-v^{-1})^{-1} \left( \tT_{\bfr \bfs'}(F_a) \star \tT_{\bfr \bfs'}(F_b)-v^{-1}\tT_{\bfr \bfs'}(F_b) \star \tT_{\bfr \bfs'}(F_a) \right) \in F_{n-1} \ABi, \]
    and thus $\Gamma_\bullet(F_{\bfi,k}) \in \calA$ by \eqref{eq:GG} and the induction hypothesis. This proves Claim ($\star$). 
    
    For any $F_{\bfi,\bfa} \in F_n\ABi$ as defined in \eqref{PBW} for $n\ge 1$, consider the corresponding $\star$-product 
    $F^\star_{\bfi,\bfa}:=F_{\bfi,1}^{\star a_1} \star \cdots \star F_{\bfi,N}^{\star a_N}.$
    It follows from Claim ($\star$) that $\Gamma_\bullet(F_{\bfi,\bfa}^\star) \in \calA$. Applying \eqref{eq:topstarrefine} repeatedly gives us
    \[ F_{\bfi,\bfa}^\star-F_{\bfi,\bfa} \in F_{n-1} \ABi. \]
    Then a simple induction on $n$ shows that $\Gamma_\bullet(F_{\bfi,\bfa}) \in \calA$. Since $ \{ F_{\bfi,\bfa} \mid \bfa \in \N^N \} $ is a $\calA$-basis of $\intform{\U^-}$, we have established that $\Gamma_\bullet(\intform{\U^-}\cap\ABi) \subseteq \calA$.

   Since any element of $\ABi$ is of the form $\sum_ia_i \star b_i$ for some $a_i \in F_0 \ABi$ and $b_i \in \intform{\U^-} \cap \ABi$, we conclude that $\Gamma_\bullet(\ABi) \subseteq \calA$.
\end{proof}

The $\N$-filtration on $\tU$ from \eqref{eq:filteredPBW} restricts to an $\N$-filtration on $\intform{\tU}$ with $F_n^- (\intform{\tU})= \intform{\tU} \cap F_n^- \tU.$ According to \cite[Proposition 2.4]{KY26}, $R_\bullet^-=\U^- \cap \tT_{w_\bullet}(\U^-)$. Then 
\[
\intform{R}_\bullet^-:=\intform{\tU} \cap R_\bullet^-=\bigoplus_{b \in R_\bullet^- \cap \bfC^\dbl} \calA b 
\]
is $\N$-filtered with 
\[
F_n^- \intform{R}_\bullet^-:= \intform{R}_\bullet^- \cap F_n^- \tU = \bigoplus_{r \le n} \bigoplus_{b \in (R_\bullet^-)_r \cap \bfC^\dbl } \calA b. \]
Similar results also hold for the integral forms $\intform{R}_\bullet^+:=\intform{\tU} \cap R_\bullet^+$ and $\intform{\widetilde{L}}_\bullet:=\intform{\tU} \cap \widetilde{L}_\bullet$. Therefore
\begin{align} \label{A:RLFR}
F_n^- (\intform{\tU})=\intform{R}_\bullet^+ \cdot \intform{\widetilde{L}}_\bullet \cdot F_n^- \intform{R}_\bullet^-. 
\end{align}

\begin{corollary}
    \label{coro:Ziqg=ZQG cap iqg}
    We have $\intform{\tUi} = \intform{\tU} \cap \tUi$. Moreover, the $\imath$bar involution preserves the integral form $\intform{\tUi}$.
\end{corollary}

\begin{proof}
 The second statement follows from the first one, the definition of the $\imath$bar involution, and the fact that the bar-involution $\ov{\phantom{x}}$ preserves $\intform{\tU}$.

   By Propositions \ref{prop:Biintform}--\ref{prop:intGamma} we have that $\intform{\tUi}=\xi_\bullet^\imath(\ABi) \subseteq \intform{\tU} \cap \tUi$. Conversely, take $y=\xi_\bullet^\imath(x) \in F_n^- (\intform{\tU})$. It remains to prove $x \in \ABi$. 
   
   To that end, since $\xi_\bullet^\imath$ is strictly filtered, we write
    \[ x=\sum_{\substack{b \in F_n P_\bullet^- \cap \bfC^\dbl\\ \lambda \in Q_\circ }} a_{b,\lambda} b t_\lambda, \quad a_{b,\lambda} \in \Q(v^{\frac{1}{2}}),\]
    where $F_n P_\bullet^-= \sum_{r \le n} L_\bullet (R_\bullet^-)_r =P_\bullet^- \cap F_n \Bi=P_\bullet^- \cap F_n^- \tU$. It remains to prove $a_{b,\lambda} \in \calA$. Denote
    $x_n=\sum_{\substack{b \in (F_n P_\bullet^- \backslash F_{n-1} P_\bullet^- ) \cap \bfC^\dbl\\ \lambda \in Q_\circ }} a_{b,\lambda} b t_\lambda.$ Then by Theorem \ref{thm:embedding} we have
    \begin{align} \label{eq:cong}
    y \equiv \aleph_\bullet (x) \equiv \aleph_\bullet (x_n) \pmod{F_{n-1}^- \tU}. 
    \end{align}
By \eqref{A:RLFR}, the projection
$\operatorname{pr}_n:F_n^-\tU
\rightarrow R_\bullet^+\widetilde{L}_\bullet R_{\bullet,n}^-$ onto the degree $n$ component in the $R_\bullet^-$-factor preserves $\intform{\tU}$. Since $\aleph_\bullet(x_n)$ belongs to this component, the congruence \eqref{eq:cong} gives
$\aleph_\bullet(x_n)=\operatorname{pr}_n(y)
\in\intform{\tU}.$ Moreover, by \eqref{eq:leadingiso} and Proposition~\ref{prop:QGDCB}, $\aleph_\bullet$ sends $bt_\lambda$ (in summands for $x_n$ above) to $\calA^\times$-multiples of distinct elements of $\bfC^\dbl$. Therefore all coefficients $a_{b,\lambda}$ occurring in $x_n$ belong to $\calA$, and hence $x_n\in\ABi$.
Thus we have $\xi_\bullet^\imath(x-x_n) \in F_{n-1}^- (\intform{\tU})$, and an induction on $n$ gives the desired result. 
\end{proof}

\subsection{Dual canonical basis on $\tUi$}
\label{subsec:iqgDCB}

Let $\varsigma_{\lambda,\diamond}=\prod_{i \in \I} \varsigma_{i,\diamond}^{n_i}$ for $\lambda=\sum_{i\in \I} n_i \alpha_i \in Q$, where $(\varsigma_{i,\diamond})_{i \in \I}$ are parameters defined by \eqref{eq:parameter c}.

\begin{lemma}
    \label{lem:ihopfibar}
    There exists a bar-involution $\iov{\phantom{x}}$ on $\Bi$, which is an anti-involution of $\Q$-algebra such that for any $i \in \wI, \lambda\in Q_\circ$ and $x \in L_\bullet$,
\[ \iov{v^{1/2}}=v^{-1/2}, \quad \iov{F_i}=F_i, \quad \iov{x}=\ov{x}, \quad \iov{t_\lambda}= d_\tau(\lambda)^{-2} \varsigma_{\lambda,\diamond}^{-2} t_\lambda. \]
Moreover, $\iov{\phantom{x}}$ preserves $\ABi$.
\end{lemma}

\begin{proof}
    By Lemma \ref{lem:bar-involution on iqg} and Theorem \ref{thm:embedding},  $(\xi_\bullet^\imath)^{-1} \circ \iov{\phantom{x}} \circ \xi_\bullet^\imath$ is the desired involution on $\ABi$.
\end{proof}

\begin{lemma}
    \label{lem:Bipartordergrading}
    (1) $\Bi$ is a $(Q \oplus Q_\bullet)$-graded algebra with weights given by
    \begin{gather*}
        \wt_\bullet''(F_i)=(\alpha_i,0), \quad \wt_\bullet''(t_i)=(\alpha_i+\alpha_{\tau i}, \theta \alpha_i+\alpha_{\tau i}), \quad \forall i \in \wI,\\
        \wt_\bullet''(F_j)=(\alpha_j,0), \quad \wt_\bullet''(E_j)=(0,\alpha_j), \quad \wt_\bullet''(K_j)=\wt_\bullet''(K'_j)=(\alpha_j,\alpha_j), \quad \forall j \in \bI.
    \end{gather*}
    We write
    \[ \Bi=\bigoplus_{\nu \in Q,\nu' \in Q_\bullet} (\Bi)_{\nu,\nu'}. \]
    
    (2) The $\imath$bar involution preserves $(\Bi)_{\nu,\nu'}$, for fixed $\nu,\nu'$.

    (3) For any $\alpha \in Q_\circ$ and $x \in (\Bi)_{\nu,\nu'}$, we have
    \[ t_\alpha \star x=v^{(\alpha-\tau \alpha,\nu-\nu')} x \star t_\alpha. \]
\end{lemma}

\begin{proof}
    (1) Denote $\gamma_i=\theta \alpha_i+\alpha_{\tau i}$, then $\gamma_i=\gamma_{\tau i}$. One can easily verify that there is a $(Q \oplus \frac{1}{2} Q_\bullet)$-grading $\wt_\bullet''$ on $\tU$ as follows:
    \begin{align*}
        \wt_\bullet''(F_i)=(\alpha_i,0), \quad \wt_\bullet''(E_i)=(0,\gamma_i/2), \quad \wt_\bullet''(K_i)=\wt_\bullet''(K'_i)=(\alpha_i,\gamma_i/2),\quad &\forall i \in \wI,\\
        \wt_\bullet''(F_j)=(\alpha_j,0), \quad \wt_\bullet''(E_j)=(0,\alpha_j), \quad \wt_\bullet''(K_j)=\wt_\bullet''(K'_j)=(\alpha_j,\alpha_j), \quad &\forall j \in \bI,
    \end{align*}
    Since
    \begin{align*}
    \wt_\bullet''(h_i)=&\wt_\bullet''(K_{\tau i})+\wt_\bullet''(K'_i)=(\alpha_i+\alpha_{\tau i}, \gamma_i), \\
        \wt_\bullet''(\tT_{w_\bullet}(E_{\tau i}) K'_i)=&(0,w_\bullet \alpha_{\tau i}-\alpha_{\tau i})+(0,\gamma_{\tau i}/2) +(\alpha_i,\gamma_i/2)=(\alpha_i,0)=\wt_\bullet''(F_i), 
    \end{align*}
    the standard generators of $\tUi$ are $\wt_\bullet''$-homogeneous. Therefore the restriction of $\wt_\bullet'' \mid_{\tUi}$ gives a $(Q \oplus Q_\bullet)$-grading on $\tUi$. The desired result follows from the algebra isomorphism $\xi_\bullet^\imath$.

    (2) follows by (1) and the definition of $\imath$bar involution. Using the fact that $\alpha-\tau \alpha$ is fixed by $-w_\bullet \tau$, a routine computation verifies (3).
\end{proof}

Let 
\begin{align} \label{eq:Lambda_black}
\Lambda_\bullet &=\{ (\lambda,\lambda') \in Q \oplus Q \mid \lambda-\tau \lambda' \in Q_\bullet\}, 
\\
\Lambda_\bullet^+ &=\{ (\lambda,\lambda') \in \Lambda_\bullet \mid \lambda,\lambda' \in Q^+ \}.
\end{align}
For any $(\lambda, \lambda') \in\Lambda_\bullet$, set
\begin{align*}
   \bbK_{\lambda,\lambda'}&= d_\tau(p_\circ \lambda')^{-1} \varsigma_{p_\circ \lambda',\diamond}^{-1} K_{p_\bullet \lambda} K'_{p_\bullet \lambda'} t_{p_\circ \lambda'} \in \Bi,
\\
L_\bullet^0
&=\mathbb Q(v^{1/2})[K_b^{\pm1},(K_b')^{\pm1}\mid b\in\mathbb I_\bullet].
\end{align*}
Then $L_\bullet^0 \otimes \Q(v^{\frac{1}{2}})[t_i^{\pm 1} \mid i \in \wI]$ is spanned by $\{ \bbK_{\lambda,\lambda'} \mid (\lambda,\lambda')\in \Lambda_\bullet \}$. A routine check shows that
\begin{align}
\iov{\bbK_{\lambda,\lambda'}}=\bbK_{\lambda,\lambda'}, \quad
    \bbK_{\lambda_1,\lambda_1'} \star \bbK_{\lambda_2,\lambda_2'}=\bbK_{\lambda_1+\lambda_2,\lambda_1'+\lambda_2'}.
    \label{eq:bfKstar}
\end{align}
Denote by $\calT_\star$ the subalgebra $(L_\bullet^0 \otimes \Q(v^{\frac{1}{2}})[t_i^{\pm 1} \mid i \in \wI],\star)$ of $\Bi$. We define a $\diamond$-action of $\calT_\star$ on $\Bi$ by letting, for any $(\lambda, \lambda') \in \Lambda_\bullet$ and $x \in  (\Bi)_{\nu,\nu'}$, 
\begin{align}
    \bbK_{\lambda,\lambda'} \diamond x:=&v^{\frac{1}{2}(\lambda-\lambda',\nu-\nu')} \bbK_{\lambda,\lambda'} \star x, \quad \text{ for } (\lambda, \lambda') \in \Lambda_\bullet,x \in  (\Bi)_{\nu,\nu'},
    \label{eq:diamonddef}
\end{align}
and extending by linearity to all $x \in \Bi$. It follows by \eqref{eq:bfKstar} that the $\diamond$-action is associative. For $\lambda,\lambda'\in Q_\bullet$, we have $\bbK_{\lambda,\lambda'}=K_\lambda K'_{\lambda'}$ by definition. By \eqref{eq:topproduct} and \eqref{eq:support}, we have $\bbK_{\lambda,\lambda'}\star x=K_\lambda K'_{\lambda'}x$ for any $x\in P_\bullet^-$. Hence the two $\diamond$-actions in \eqref{eq:QGdiamond} and \eqref{eq:diamonddef} coincide on $P_\bullet^-$ for $\lambda,\lambda'\in Q_\bullet$, that is,
\[  
\bbK_{\lambda,\lambda'} \diamond x= (K_\lambda K'_{\lambda'}) \diamond x, \quad \forall \alpha,\beta \in Q_\bullet, x \in P_\bullet^-. 
\]
Then by \eqref{eq:pminvtPhi} and Proposition \ref{prop:QGDCB} we have that
\[ P_\bullet^- \cap \bfC^\dbl=\{ \bbK_{\alpha,\beta} \diamond C_{b_1,b_2} \mid \alpha,\beta \in Q_\bullet, b_1 \in \bfC_\bullet,b_2 \in \bfC \}. \]
Therefore both
\[\{ \bbK_{\lambda,\lambda'} \diamond C_{b_1,b_2} \mid (\lambda,\lambda') \in \Lambda_\bullet, b_1 \in \bfC_\bullet,b_2 \in \bfC \}\]
and
\[\{ \bbK_{\lambda,\lambda'} \diamond \tPhi^{-1}(b_1 \otimes b_2) \mid (\lambda,\lambda') \in \Lambda_\bullet, b_1 \in \bfC_\bullet,b_2 \in \bfC \}\]
are $\calA$-bases of $\ABi$.

\begin{lemma}
    \label{lem:bardiamond}
    For $(\lambda,\lambda') \in \Lambda_\bullet$ and $u \in \Bi$, we have $\iov{\bbK_{\lambda,\lambda'} \diamond u}= \bbK_{\lambda,\lambda'} \diamond \iov{u}$.
\end{lemma}

\begin{proof}
    Without loss of generality, suppose $u \in (\Bi)_{\nu,\nu'}$. By \eqref{eq:diamonddef} we have 
    \begin{align*}
    \iov{\bbK_{\lambda,\lambda'} \diamond u} =v^{\frac{1}{2}(\lambda'-\lambda, \nu-\nu')} \iov{u} \star \bbK_{\lambda,\lambda'}
    = v^{\frac{1}{2}(\lambda-\lambda', \nu-\nu')} \bbK_{\lambda,\lambda'} \star \iov{u} 
    = \bbK_{\lambda,\lambda'} \diamond \iov{u},
\end{align*}
which is the desired result.
\end{proof}

Recall the isomorphism $\aleph_\bullet:(\Br, \od) \rightarrow \cP_\bullet^-$ defined by Lemma \ref{lem:leadingiso}. We also need the $Q \oplus Q$-grading $\wt^2$ on $\tU$ given in \cite[\S 5.1]{CLPRW26}, such that
\[ \wt^2(E_i)=(\alpha_i,0), \quad \wt^2(F_i)=(0,\alpha_i), \quad \wt^2(K_i)=\wt^2(K'_i)=(\alpha_i,\alpha_i). \]
For any $x \in P_\bullet^-$ with $\wt^2(x)=(\nu,\nu')$, $x=\aleph_\bullet^{-1}(x) \in \Br$ is also $\wt_\bullet''$-homogeneous, such that $\wt_\bullet''(x)=(\nu',\nu)$. In particular, elements in $ P_\bullet^- \cap \bfC^\dbl$ are $\wt_\bullet''$-homogeneous. Therefore $(\ABi,\wt_\bullet'')$ is a $Q \oplus Q_\bullet$-graded $\calA$-algebra, with decomposition
\[ (\ABi)_{\nu,\nu'}:= \bigoplus_{\substack{ \lambda \in Q_\circ, b \in P_\bullet^- \cap \bfC^\dbl \\ \wt_\bullet''(bt_\lambda)=(\nu,\nu') }} \calA bt_\lambda. \]
Recall from Section \ref{subsec:gr(Bi)} that $\Br$ is an $\N$-graded algebra and elements in $ P_\bullet^- \cap \bfC^\dbl$ are also homogeneous for this $\N$-grading.
For $b \in \bfC$ with $\wt(b)=\nu$, let $\wht(b)=\sum_{i \in \wI} m_i$ if $p_\circ \nu=\sum_{i \in \wI} m_i \alpha_i$.

We define a partial order $\preceq$ on the set $\Lambda_\bullet^+ \times \bfC_\bullet \times \bfC$ by declaring that $(\lambda_1,\lambda_2,b_1,b_2) \prec (\lambda_1',\lambda_2',b_1',b_2')$ if and only if
$\wt_\bullet''(\bbK_{\lambda_1,\lambda_2} \diamond C_{b_1,b_2})=\wt_\bullet''(\bbK_{\lambda_1',\lambda_2'} \diamond C_{b_1',b'_2})$ and $\wht(b_2) > \wht(b_2')$.

Let $\hBi=\EuFo{E_j,F_j,K_j,K'_j, F_i, t_i \mid i \in \wI, j\in \bI }$ and $\AhBi=\ABi \cap \hBi$. We emphasize that elements $K_j,K'_j,t_i$ do not admit an inverse in $\hBi$. 
One can check that
\begin{align} \label{eq:AhPi}
{}_{\mathcal A}\widehat{\mathbf P}_\bullet^\imath
=
\bigoplus_{\substack{(\lambda,\lambda')\in\Lambda_\bullet^+\\
b_1\in\mathbf C_\bullet,\ b_2\in\mathbf C}}
\mathcal A\,
\mathbb K_{\lambda,\lambda'}\diamond C_{b_1,b_2}.
\end{align}

\begin{proposition}
    \label{prop:ibarQGDCB}
    For any $(\lambda_1,\lambda_2) \in \Lambda_\bullet^+, b_1 \in \bfC_\bullet, b_2 \in \bfC$, we have
    \begin{align}
        \iov{\bbK_{\lambda_1,\lambda_2} \diamond C_{b_1,b_2}} \in \bbK_{\lambda_1,\lambda_2} \diamond C_{b_1,b_2}+ \sum_{ (\lambda_1,\lambda_2,b_1,b_2) \prec (\lambda_1',\lambda_2',b_1',b_2')} \calA \cdot \bbK_{\lambda'_1,\lambda'_2} \diamond C_{b'_1,b'_2}.
        \label{eq:ibarQGDCB}
    \end{align}
\end{proposition}

\begin{proof}
    For convenience, denote $b=C_{b_1,b_2}$. Since $\Bi$ is an $\N$-filtered algebra with $F_n \Bi= \oplus_{m \le n} (\Br)_m$, $\hBi$ is an $\N$-filtered subalgebra of $\Bi$. In addition, $\wt_\bullet''$ makes $\hBi$ a $Q \oplus Q_\bullet$-graded algebra. We claim that
    \begin{align}
        \iov{b}-b \in F_{\wht(b_2)-1} \hBi.
        \label{eq:ibarDCBtop}
    \end{align}
    Suppose \eqref{eq:ibarDCBtop} holds. Note that $\iov{\phantom{x}}$ preserves $\AhBi$, and ${}_\calA\check{\mathbb P}^-_{\bullet,n}$ has an $\calA$-basis
    \[ \{ \bbK_{\lambda,\lambda'} \diamond C_{b_1,b_2} \mid (\lambda,\lambda')\in \Lambda_\bullet, b_1 \in \bfC_\bullet, b_2 \in \bfC \text{ with } \wht(b_2)=n \}. \] 
    Therefore \eqref{eq:ibarQGDCB} follows from Lemmas \ref{lem:Bipartordergrading}, \ref{lem:bardiamond} and \eqref{eq:ibarDCBtop}.

    Now we prove \eqref{eq:ibarDCBtop}. Denote $n=\wht(b_2)$. Note that $\iov{b} \in F_n \Bi$. Recall from Section~ \ref{subsec:gr(Bi)} that $\gr(\Bi)=(\Br,\od)$. Since $\iov{\phantom{x}}$ preserves the filtration on $\Bi$, it suffices to prove that  $\gr(\iov{b})=b$, where $b$ is viewed as an element in $\check{\mathbb P}^-_{\bullet,n} \subseteq \gr(\Bi)$. On one hand, Theorem \ref{thm:embedding} shows that $\gr \xi_\bullet^\imath=\iota_{\gr} \aleph_\bullet$. Then $\gr \xi_\bullet^\imath (b)=\iota_{\gr} \aleph_\bullet(b)=b+F_{n-1}^- \tU.$ On the other hand, recall that the $\imath$bar-involution $\iov{\phantom{x}}$ on $\tUi$ from Lemma~ \ref{lem:bar-involution on iqg} is the restriction of $\Psi_{\varsigma_\diamond} \circ \ov{\phantom{x}}$. Therefore
    \begin{align*}
        \gr \xi_\bullet^\imath( \gr(\iov{b}) ) =&\xi_\bullet^\imath(\iov{b}) + F_{n-1}^- \tU 
        = \iov{\xi_\bullet^\imath(b)}+F_{n-1}^- \tU 
        = \Psi_{\varsigma_\diamond}(\ov{b})+F_{n-1}^- \tU
        = b+ F_{n-1}^- \tU,
    \end{align*}
    where the last equality holds because $\Psi_{\varsigma_\diamond} \circ \ov{\phantom{x}}$ coincides with $\ov{\phantom{x}}$ on $P_\bullet^- \subseteq \tU$.  The desired result follows from the injectivity of $\gr \xi_\bullet^\imath$.
\end{proof}

For a given tuple $(\lambda_1,\lambda_2, b_1,b_2)$, there are only finitely many tuples $(\lambda_1',\lambda'_2, b_1',b_2')$ such that $ (\lambda_1,\lambda_2, b_1,b_2) \prec (\lambda_1',\lambda'_2, b_1',b_2')$. 
Indeed, writing $(\nu,\nu')$ for the common
$\wt_\bullet''$-degree, we have
$\nu=\lambda_1'+\lambda_2'+\wt(b_2').$ All three summands lie in $Q^+$, so there are only finitely
many possibilities for them. Once $\lambda_1',\lambda_2'$
are fixed, the second degree determines $\wt(b_1')$.
The finiteness follows because the weight spaces of
$\ff$ and $\ff_\bullet$ are finite dimensional.
Hence Lusztig’s Lemma is applicable, leading to the following.

\begin{theorem}
    \label{thm:iqgLusLem}
    For any $(\lambda_1,\lambda_2) \in \Lambda_\bullet^+, b_1 \in \bfC_\bullet, b_2 \in \bfC$, there exists a unique element $C^\imath_{\lambda_1,\lambda_2,b_1,b_2} \in \hBi$ such that $\iov{C^\imath_{\lambda_1,\lambda_2,b_1,b_2}}=C^\imath_{\lambda_1,\lambda_2,b_1,b_2}$, and
    \[ C^\imath_{\lambda_1,\lambda_2,b_1,b_2} \in \bbK_{\lambda_1,\lambda_2} \diamond C_{b_1,b_2}
    +\sum_{(\lambda_1,\lambda_2, b_1,b_2) \prec (\lambda_1',\lambda'_2, b_1',b_2')} v^{-\frac{1}{2}} \Z[v^{-\frac{1}{2}}] \cdot 
    \bbK_{\lambda_1',\lambda'_2} \diamond C_{b_1',b_2'}. \]
    Then $\{ C^\imath_{\lambda_1,\lambda_2,b_1,b_2} \mid (\lambda_1,\lambda_2) \in \Lambda_\bullet^+, b_1 \in \bfC_\bullet, b_2 \in \bfC \}$ forms a $\Q(v^{1/2})$-basis for $\hBi$. In particular, we have $C^\imath_{\lambda_1,\lambda_2,b_1,b_2}=\bbK_{\lambda_1,\lambda_2} \diamond C^\imath_{0,0,b_1,b_2}$.
\end{theorem}

For simplicity, we write $C^\imath_{b_1,b_2}=C^\imath_{0,0,b_1,b_2}$. Then

\begin{corollary}
    \label{coro:iqgDCB}
    $\{ \bbK_{\lambda_1,\lambda_2} \diamond C^\imath_{b_1,b_2} \mid (\lambda_1,\lambda_2) \in \Lambda_\bullet^+, b_1 \in \bfC_\bullet, b_2 \in \bfC \}$ forms an $\calA$-basis for $\AhBi$, and $\{ \bbK_{\lambda_1,\lambda_2} \diamond C^\imath_{b_1,b_2} \mid (\lambda_1,\lambda_2) \in \Lambda_\bullet, b_1 \in \bfC_\bullet, b_2 \in \bfC \}$ forms an $\calA$-basis for $\ABi$.
\end{corollary}

\begin{remark}
\label{rem:DCBdegecases}
    (1) Suppose $\wI=\varnothing$. Then $\Bi=\tU=P_\bullet^-$, $\ABi=\intform{\tU}$, and the bar involution $\iov{\phantom{x}}$ on $\Bi$ is exactly the bar involution $\ov{\phantom{x}}$ on $\tU$. For any $b \in \bfC^\dbl$, it is clear that $C^\imath_b=b$ by the uniqueness property in Theorem \ref{thm:iqgLusLem}.

    (2) Suppose $\bI=\varnothing$. Then $\Bi$ reduces to the $\imath$Hopf algebra $\tB_\tau^\imath$ in \cite{CLPRW} and the bar involution $\iov{\phantom{x}}$ on $\Bi$ reduces to the bar involution $\ov{\phantom{x}}$ on $\tB_\tau^\imath$ in \cite[Lemma 2.15]{CLPRW26}. Moreover, $\bfC_\bullet=\{1\}$ and $\Lambda_\bullet$ (resp. $\Lambda_\bullet^+$) can be identified with $Q$ (resp. $Q^+$) by $(\lambda,\lambda') \leftrightarrow \lambda'$ thanks to $\lambda=\tau \lambda'$. We write $C^\imath_{\alpha,b}:=C^\imath_{\tau \alpha,\alpha,1,b}$ for short. As the partial order $\preceq$ given in \cite[\S 4.3]{CLPRW26} is stronger than the partial order used here, the dual canonical basis $\{ C_{\alpha,b}\}$ given in \cite[Theorem 4.7]{CLPRW26} coincides with $\{C^\imath_{\alpha,b} \}$ here.
\end{remark}
Define 
\[
\hUi:=\xi_\bullet^\imath(\widehat{\mathbf P}_\bullet^\imath)
=
\big\langle E_j,F_j,K_j,K'_j,B_i,h_i
\mid j\in\mathbb I_\bullet,\ i\in\mathbb I_\circ\big\rangle,
\]
and $\intform{\hUi}:=\xi_\bullet^\imath(\AhBi)
.$
These dual canonical bases on $\AhBi$ and $\ABi$ can be transferred to those of integral forms $\intform{\hUi}$ and $\intform{\tUi}$ of iquantum groups via the isomorphism $\xi_\bullet^\imath$.


\newcommand{\etalchar}[1]{$^{#1}$}

\end{document}